\documentclass[11pt,reqno]{amsart}
\usepackage[T1]{fontenc}
\usepackage{lmodern}
\usepackage[letterpaper,hmargin=1.02in,vmargin=1in,headheight=14pt,headsep=19pt]{geometry}
\usepackage{amsmath,amssymb,amsthm,xcolor}
\numberwithin{equation}{section}
\definecolor{ink}{RGB}{18,74,96}
\usepackage[colorlinks=true,linkcolor=ink,citecolor=ink,urlcolor=ink]{hyperref}
\hypersetup{pdftitle={Dynamical regularization and the local geometry of bifurcation measures},
  pdfauthor={Fabrizio Bianchi and Yan Mary He}}
\newtheorem{theorem}{Theorem}[section]
\newtheorem{proposition}[theorem]{Proposition}
\newtheorem{lemma}[theorem]{Lemma}
\newtheorem{corollary}[theorem]{Corollary}
\theoremstyle{remark}
\newtheorem{remark}[theorem]{Remark}
\makeatletter
\renewcommand{\section}{\@startsection{section}{1}%
  \z@{2\baselineskip}{.5\linespacing}{\normalfont\scshape\centering}}
\renewcommand{\subsection}{\@startsection{subsection}{2}%
  \z@{2\baselineskip}{-.5em}{\normalfont\bfseries}}
\makeatother
\newcommand{\PP}{\mathbb P}
\newcommand{\CC}{\mathbb C}
\newcommand{\R}{\mathbb R}
\newcommand{\E}{\mathbb E}
\newcommand{\ddc}{dd^c}
\newcommand{\A}{\mathcal A}
\newcommand{\supp}{\operatorname{supp}}
\newcommand{\Crit}{\operatorname{Crit}}
\newcommand{\arx}[1]{\href{https://arxiv.org/abs/#1}{arXiv:#1}}
\newcommand{\step}[1]{\smallskip\noindent\emph{#1}\enspace}
\newcommand{\norm}[1]{\lVert #1\rVert}
\title[Dynamical regularization and bifurcation measures]{Dynamical regularization and\\ the local geometry of bifurcation measures}
\author{Fabrizio Bianchi}
\address{Dipartimento di Matematica, Universit\`a di Pisa, Largo Bruno Pontecorvo 5, 56127 Pisa, Italy}
\email{fabrizio.bianchi@unipi.it}

\author{Yan Mary He}
\address{Department of Mathematics, University of Oklahoma, Norman, OK 73019, USA}
\email{he@ou.edu}
\date{\today}

\subjclass[2020]{Primary 37F46; Secondary 37F12, 37F35, 37D25}
\keywords{Bifurcation measures, rational maps, critical orbits,
joint equidistribution, Lyapunov exponents, pointwise dimension,
dynamical regularization}

\begin{document}
\begin{abstract}
Let $\mu_{\rm bif}$ be the bifurcation measure on the moduli space
of rational maps $f$ of degree $d\geq 2$, and let $m_f$ be the measure
of maximal entropy of $f$.
We prove that for $\mu_{\rm bif}$-almost every $[f]$, the orbits
of the critical values of $f$ equidistribute jointly with respect
to $m_f^{\otimes(2d-2)}$, and each critical value has the same
Lyapunov exponent as $m_f$.
Moreover, the pointwise dimension of $\mu_{\rm bif}$ at $[f]$
is \mbox{$(2d-2)\dim_H m_f$}.
The measure $\mu_{\rm bif}$ is singular with respect to the Lebesgue
measure yet has full Hausdorff dimension.

In arbitrary holomorphic families, we establish joint equidistribution
and transversality of marked orbits and prove a functional central
limit theorem for the logarithmic mass of shrinking parameter balls
with respect to the associated activity measure.
Finally, we show that the existence of a density of this measure with respect to
Hausdorff measure on a set of positive mass forces every map in
the family to be exceptional.
\end{abstract}
\maketitle

\section{Introduction}
Let $f\colon\PP^1\to\PP^1$ be a rational map of degree $d\ge2$ and let
$m_f$ be its unique measure of maximal entropy $\log d$
\cite{FLM83,Lyu83a,Man83}. Let $\mathcal M_d$ be the moduli space of rational
maps of degree $d$ up to M\"obius conjugacy. The Lyapunov function
$L\colon\mathcal M_d\to\R$, given by
$L(f):=\int_{\PP^1}\log|f'|\,dm_f$ with respect to the spherical metric,
is locally H\"older continuous and plurisubharmonic.
DeMarco \cite{DeM03} identified $\ddc L$ with the \emph{bifurcation current}, whose support is the bifurcation
locus in the sense of \cite{Lyu83b,MSS83}.
Its top exterior power $\mu_{\rm bif}:=(\ddc L)^{2d-2}$ is the
\emph{bifurcation measure} \cite{BB07}.
A fundamental question is to understand the dynamics of a typical rational map for $\mu_{\rm bif}$, see for example the discussion in \cite[p.~3470]{Duj23}.
In this paper, we study the dynamics of its critical orbits and relate their expansion
to the local geometry of $\mu_{\rm bif}$.

A first indication of this relation comes from the quadratic family
$f_c(z)=z^2+c$, $c\in\CC$. In this case, the bifurcation measure is proportional to the
harmonic measure $\eta$ on the boundary of the Mandelbrot set $M$. This boundary has Hausdorff dimension two \cite{Shi98},
whereas $\eta$ is exact-dimensional of dimension one \cite{Mak85}.
Graczyk and \'Swi\k{a}tek \cite{GS11,GS15} showed that for
$\eta$-almost every $c$, the orbit of the critical value $c$ equidistributes
with respect to $m_{f_c}$ and
has Lyapunov exponent $\log 2$.
Thus the dimension of harmonic measure agrees with the dimension of
$m_{f_c}$, given by the ratio of entropy to Lyapunov exponent \cite{Man88}, and hence equal to one.

\smallskip

In this paper, we prove that for $\mu_{\rm bif}$-almost every $[f]$,
the critical value orbits equidistribute jointly with respect to
$m_f^{\otimes(2d-2)}$ and each has Lyapunov exponent $L(f)$.
Moreover, each critical orbit contributes $\dim_H m_f$ to the pointwise dimension
of $\mu_{\rm bif}$ at $[f]$. In particular, $\mu_{\rm bif}$ is singular
with respect to the Lebesgue measure, but has full Hausdorff dimension.
More generally, in arbitrary holomorphic families with marked points we prove
a functional central limit theorem for the logarithmic mass of shrinking
parameter balls. The resulting fluctuations lead to a rigidity theorem
for families whose activity measures admit Hausdorff densities.

Our proofs use a method of \emph{dynamical regularization},
which builds on our earlier work on adapting ideas from
the dynamics of flows to holomorphic dynamics
\cite{BHJoin26,BH26}.
In \cite{BH26}, inspired by the heat regularization of
F. Rodriguez Hertz, J. Rodriguez Hertz and W. Wu \cite{RHRHW26}
in the setting of geodesic flows, we used inverse branches
to regularize measures at scales determined by the dynamics.
This allowed us to prove that ergodic measures of large entropy
for holomorphic endomorphisms of $\PP^q$ have H\"older continuous
super-potentials after restriction to compact sets
of measure arbitrarily close to one, and in particular give
zero mass to pluripolar sets.

In the present paper, we extend the method of dynamical
regularization to parameter space. Drawing on the wave
regularization developed by the second author, Wang and Yang
\cite[Appendix A.2]{HWY26}, we separate the time of observation
from the time of regularization. This allows us to obtain
quantitative estimates for the statistics of marked orbits
and for the transversality of their parameter derivatives.

\subsection{Typical rational maps}\label{sec:typicalmaps}
Let $c_1,\ldots,c_{2d-2}$ be the critical points of $f$, listed in any
order and counted with multiplicity. Set $v_i:=f(c_i)$.
Motivated by the result of Graczyk and \'Swi\k{a}tek \cite{GS15} for the unicritical family, de Th\'elin, Gauthier and Vigny \cite[p.~218]{DGV20} proposed that for
$\mu_{\rm bif}$-almost every $[f]$ the Lyapunov exponent at each critical
value exists and equals $L(f)$.

Our first theorem answers this question and gives a dimension formula
both on $\mathcal M_d$ and on the moduli space $\mathcal P_d$ of degree
$d$ polynomials up to affine conjugacy. Set
$\mu_{\rm poly}:=(\ddc L)^{d-1}$ on $\mathcal P_d$. On both moduli spaces
we use Euclidean balls in local holomorphic coordinates, which exist
almost everywhere with respect to the corresponding bifurcation measure.

For a locally finite positive Borel measure $\nu$ on a metric space $X$,
let $\dim_H\nu$ be the infimum of $\dim_H E$ over Borel sets $E\subset X$
of full $\nu$-measure. Recall that, for $x\in\supp\nu$, the lower and upper pointwise
dimensions of $\nu$ at $x$ are defined as
\[
 \underline{\dim}_{\rm loc}\nu(x):=\liminf_{r\to0}\frac{\log\nu(B(x,r))}{\log r}
 \qquad\text{and}\qquad
 \overline{\dim}_{\rm loc}\nu(x):=\limsup_{r\to0}\frac{\log\nu(B(x,r))}{\log r}.
\]
When they coincide, we denote their common value by $\dim_{\rm loc}\nu(x)$.
We call $\nu$ \emph{exact-dimensional} if the pointwise dimension exists
and is constant $\nu$-almost everywhere.

\begin{theorem}\label{th:moduli}
The following hold.
\begin{enumerate}
\item[\textup{(a)}] For $\mu_{\rm bif}$-almost every $[f]\in\mathcal M_d$,
the sequence $(f^n(v_1),\ldots,f^n(v_{2d-2}))_{n\ge0}$ is
equidistributed with respect to $m_f^{\otimes(2d-2)}$ on
$(\PP^1)^{2d-2}$, we have $\lim_{n\to\infty}\frac1n\log|(f^n)'(v_i)|=L(f)$ \mbox{for every $i$, and}
\[
 \dim_{\rm loc}\mu_{\rm bif}([f])
 =(2d-2)\dim_H m_f
 =\frac{(2d-2)\log d}{L(f)}.
\]

\item[\textup{(b)}] The measure $\mu_{\rm bif}$ is singular with respect to
the Lebesgue measure and is not exact-dimensional. Every Borel set of full
$\mu_{\rm bif}$-measure has Hausdorff dimension $4d-4$.

\item[\textup{(c)}] On $\mathcal P_d$, the measure $\mu_{\rm poly}$ is
exact-dimensional of dimension $d-1$.
\end{enumerate}
\end{theorem}

The dimension formula in Theorem \ref{th:moduli}~\textup{(a)} can be seen as an
analogue of the Manning--Ma\~n\'e formula $\dim_H m_f=\log d/L(f)$ \cite{Mann84,Man88}
in parameter space: the pointwise dimension of $\mu_{\rm bif}$ is almost
surely the ratio of its metric bifurcation entropy $(2d-2)\log d$
(see \cite[Definition 1.2 and Theorem B]{DGV20}) to $L(f)$.
Gauthier \cite[Theorem 7.2]{Ga12} obtained a lower bound for the upper
pointwise dimension at nonsingular $(2d-2)$-Misiurewicz classes.
For certain Misiurewicz classes, de Th\'elin, Gauthier and Vigny
\cite[\S3.5, (4)]{DGV20} obtained the inequality
\begin{equation}\label{eq:dgv-bound}
 \overline{\dim}_{\rm loc}\mu_{\rm bif}([f])\,
 \max_i\limsup_{n\to\infty}\frac1n\log|(f^n)'(v_i)|
 \ \ge\ (2d-2)\log d .
\end{equation}
The same bound, with the upper pointwise dimension replaced by the lower pointwise dimension, follows from their Bowen ball estimate
\cite[Theorem 3.6]{DGV20} and the orbit-displacement argument of Lemma
\ref{lem:motion} at classes in $\supp\mu_{\rm bif}$ outside the flexible
Latt\`es locus with trivial automorphism group, simple critical points,
Collet--Eckmann expansion at every critical value and polynomial recurrence
to the critical set. Our formula gives equality in this expression at
$\mu_{\rm bif}$-almost every parameter, see Remark \ref{rem:equality}.

Gauthier \cite{Ga12} proved that the \emph{support} of $\mu_{\rm bif}$
has full local Hausdorff dimension. Theorem \ref{th:moduli}~\textup{(b)} gives
full dimension for the \emph{measure} itself. Indeed, $L$ attains its minimum
$\tfrac12\log d$ precisely on the Latt\`es locus, which has
zero $\mu_{\rm bif}$-mass but is contained in $\supp\mu_{\rm bif}$
\cite{BE09,BG13,BB07}. Thus the pointwise dimension is strictly below
$4d-4$ almost everywhere, yet by continuity of $L$ its essential supremum
in every neighborhood of a Latt\`es class is equal to $4d-4$.

On $\mathcal P_d$, joint equidistribution of the finite critical values
already follows from the landing construction of Dujardin and Favre
\cite{DF08}, see Remark \ref{rem:criticalangles}. Since $L=\log d$ on
$\supp\mu_{\rm poly}$, each finite critical orbit contributes one to the
pointwise dimension. Thus $\dim_H\mu_{\rm poly}=d-1$, whereas both the
topological boundary \cite{Tan98} and the Shilov boundary
$\supp\mu_{\rm poly}$ \cite{DF08,Ga12,Ga14} of the connectedness locus have
Hausdorff dimension $2d-2$.

\subsection{Marked orbits in holomorphic families}
\label{sec:marked}
Let now $(f_\lambda)_{\lambda\in\Lambda}$ be an arbitrary holomorphic family of degree
$d$ rational maps over a connected complex manifold $\Lambda$ of dimension
$m$. Fix $1\le k\le m$ holomorphic marked points $a_i\colon\Lambda\to\PP^1$
and set
\[
 X_{i,n}(\lambda):=f_\lambda^n(a_i(\lambda))
 \qquad\text{and}\qquad \A_n:=(X_{1,n},\ldots,X_{k,n}).
\]
Write $m_\lambda:=m_{f_\lambda}$ and $L(\lambda):=L(f_\lambda)$.
Let $T_i:=\lim_{n\to\infty}d^{-n}X_{i,n}^*\omega$ be the \emph{activity current}
of $a_i$, where $\omega$ is the normalized Fubini--Study form on $\PP^1$. On a coordinate
ball $U\subset\Lambda$ with Euclidean K\"ahler form $\beta$, assume that
\[
 \mu:=T_1\wedge\cdots\wedge T_k\wedge\beta^{m-k}\ne0.
\]
The currents $T_i$ have continuous local potentials, so this product
is well-defined and $\mu$ gives zero mass to pluripolar sets, see Section \ref{sec:comparison}. For the critical values on local parametrizations
of $\mathcal M_d$, we have $m=k=2d-2$ and $\mu$ is proportional to
$\mu_{\rm bif}$, see Section \ref{sec:moduliproof}.

If necessary, we replace each $a_i$ by an iterate $X_{i,q_i}$ so that,
for every $i$ and $j\ge0$, the parameters $\lambda$ at which
$X_{i,j}(\lambda)\in\Crit(f_\lambda)$ form a proper analytic subset of
$\Lambda$, see Section \ref{sec:stronglaw}.
The replacement multiplies $T_i$ by $d^{q_i}$ and $\mu$ by $d^{\sum_i q_i}$,
preserving their null sets. For $\mu$-almost
every $\lambda$ the resulting marked orbits avoid the critical set.
Set
\[
 P_{i,n}:=D_z f_\lambda^n(a_i(\lambda))
 \qquad\text{and}\qquad S_{i,n}:=\log\|P_{i,n}\|,
\]
where the norm is computed in the spherical metric.

\begin{theorem}\label{th:typical}
For $\mu$-almost every $\lambda\in U$, the following hold.
\begin{enumerate}
\item[\textup{(a)}] The marked orbits equidistribute jointly. More precisely, we have
\[
 \frac1N\sum_{j=0}^{N-1}\delta_{\A_j(\lambda)}\to  m_\lambda^{\otimes k}
 \qquad\text{and}\qquad
 \frac{S_{i,N}}{N}\to  L(\lambda)
\]
as $N\to\infty$, for every $1\le i\le k$.
\item[\textup{(b)}] The normalized parameter derivatives
$P_{i,n}^{-1}\circ D_\lambda X_{i,n}$ converge to linear maps
$V_i\colon T_\lambda\Lambda\to T_{a_i(\lambda)}\PP^1$, and
$(V_1,\ldots,V_k)$ has rank $k$. In particular, the singular values
$s_1\ge\cdots\ge s_k$ of $D_\lambda\A_n$ satisfy
\[
 \lim_{n\to\infty}\frac1n\log s_i(D_\lambda\A_n)=L(\lambda),
 \qquad 1\le i\le k.
\]
\end{enumerate}
\end{theorem}

Joint equidistribution also holds for the original marked points,
before the replacement, see Lemma \ref{lem:lln}. Observe that equidistribution alone
does not determine the Lyapunov exponents, since $\log|f_\lambda'|$
is unbounded below near the critical set. For a single rationally marked point
in an algebraic family, de Th\'elin, Gauthier and Vigny
\cite[Main Theorem]{DGV21} proved that
$\liminf_{n\to\infty}S_{1,n}/n\ge\tfrac12\log d$ almost everywhere with
respect to the corresponding activity measure if the orbit avoids the
critical set at some parameter. When $k>1$, the individual activity measures
$T_i\wedge\beta^{m-1}$ need not dominate $\mu$.

In the case of critical orbits, related transversality results have been established
in the Misiurewicz and postcritically finite settings, see for instance van Strien
\cite{vS00}, Epstein's result in \cite[Proposition 1]{BE09}, and
\cite{Ga12,LSvS19}. For summable critical orbits, Levin
\cite[Theorem 1]{Lev14} and Astorg \cite[Theorem B]{Ast22}, the latter
using Epstein's deformation theory, obtained full rank of the
corresponding normalized derivatives under additional assumptions.

For critical values on $\mathcal M_d$, part~\textup{(b)} gives the transversality condition
\textup{(T)} of Astorg, Gauthier, Mihalache and Vigny \cite[\S5.4]{AGMV19}, which plays a central role in their proof of the large scale condition.
In this particular setting, part (b) can also be deduced from Theorem \ref{th:moduli}~\textup{(a)} and the existing transversality results, see Remark \ref{rem:alternative-transversality} below.
For one marked point on a curve, Ji and Xie \cite[Lemma 4.5]{JX23b}
proved $V_1\ne0$ under parametric Collet--Eckmann expansion and avoidance
of the critical set. Here we obtain transversality for arbitrary marked
points in holomorphic families, almost everywhere with respect to the
corresponding activity measure.

Transversality persists at different sufficiently large observation
times $n_1,\ldots,n_k$, see Corollary \ref{cor:asynchronous} below. This allows us
to stop each orbit separately when its dynamical derivative first reaches
size $r^{-1}$, in order to estimate the mass of a parameter ball of radius $r$.

\subsection{Pointwise dimension and fluctuations}\label{sec:fluctuations}
Previous work on the local geometry of bifurcation loci and measures
has often focused on rescaling limits. Tan Lei \cite{Tan90} proved
asymptotic similarity of $M$ and $J(f_c)$ at Misiurewicz parameters.
Graczyk and \'Swi\k{a}tek studied similarity \cite{GS11,GS17,GS23}
and accessibility \cite{GS22} at typical parameters for harmonic measure.
For measures, Berteloot \cite{Ber23} recovered quadratic equilibrium
measures by renormalizing $\eta$. Gauthier \cite[Proposition 3.2]{Ga23}
obtained rescaling limits at transverse prerepelling parameters, and Ji and
Xie \cite[Theorem 5.2 and Proposition 7.1]{JX23b} along sequences of radii
in one-parameter families.

The relation between statistical fluctuations of dynamical
observables and the fine geometry of measures has been studied
extensively in the dynamical plane. In particular,
Przytycki, Urba\'nski and Zdunik \cite{PUZ89,PUZ90}
used laws of the iterated logarithm to study the relation between
harmonic and Gibbs measures and Hausdorff measures.
In parameter space, invariance principles for Birkhoff sums along
marked orbits were obtained by Schnellmann \cite{Sch15} for
transversal one-parameter families of piecewise expanding interval maps.

Here we study the mass of a parameter ball as its radius varies.
For $\eta$-almost every $c\in\partial M$, the ratio
$\eta(B(c,r))/r$ has lower and upper limits equal to zero and
infinity, respectively \cite{GS11,Cho04,Pom86}.
Our next result determines the fluctuations of its logarithm on the
scale $\sqrt{\log(1/r)}$, simultaneously at different radii,
in the more general setting of activity measures.
The proof is based on a functional central limit theorem for the
logarithmic derivatives along marked orbits in parameter space, see
Proposition \ref{prop:wip}.
For the measure
$\mu=T_1\wedge\cdots\wedge T_k\wedge\beta^{m-k}$, set
\begin{equation}\label{eq:dimension-function}
 D(\lambda):=2(m-k)+k\dim_H m_\lambda=2(m-k)+\frac{k\log d}{L(\lambda)}.
\end{equation}
The asymptotic variance
\[
 \sigma^2(\lambda):=\lim_{n\to\infty}\frac1n
 \int_{\PP^1}\big(\log|(f_\lambda^n)'(z)|-nL(\lambda)\big)^2\,dm_\lambda(z)
\]
exists and both $\sigma^2$ and $\sigma:=\sqrt{\sigma^2}$ are locally
H\"older continuous, see Lemma \ref{lem:covariance}. Fix $0<a<b<\infty$.
For $\lambda\in\supp\mu$ and $B(\lambda,e^{-ta})\Subset U$, set
\[
 Z_t(s):=\frac{\log\mu(B(\lambda,e^{-ts}))+tsD(\lambda)}{\sqrt t},
 \qquad a\le s\le b.
\]

\begin{theorem}\label{th:mass}
The following hold.
\begin{enumerate}
\item[\textup{(a)}] For $\mu$-almost every $\lambda$ we have
$\dim_{\rm loc}\mu(\lambda)=D(\lambda)$.

\item[\textup{(b)}] If $\lambda$ has a compactly supported probability law
$\nu\ll\mu$ on $U$, then $Z_t$ has continuous paths almost surely for all
sufficiently large $t$. As $t\to\infty$ we have
\begin{equation}\label{eq:massclt}
 (\lambda,Z_t)\mathrel{\to}
 \left(\lambda,\frac{\sqrt{k}\log d\,\sigma(\lambda)}
 {L(\lambda)^{3/2}}\,\mathcal B\right)
 \quad\text{in law, in }U\times C([a,b]),
\end{equation}
where $\lambda$ on the right has law $\nu$, $\mathcal B$ is a standard
Brownian motion independent of $\lambda$, and $C([a,b])$ carries the
uniform norm.
\end{enumerate}
\end{theorem}

The limiting process is Gaussian conditionally on $\lambda$. For $c$
sampled according to $\eta$, the limit is
$\sigma(c)\mathcal B/\sqrt{\log 2}$, see Section \ref{sec:unicritical}.
In particular, the fluctuations at radii $r$ and $r^2$, after division
by $\sqrt{\log(1/r)}$, correspond to times $1$ and $2$ of the same
Brownian motion.

Varying the sampling law $\nu$ gives an almost sure consequence, see Proposition \ref{prop:osc}. For $\mu$-almost every $\lambda$ with
$\sigma(\lambda)>0$ and every $0<a<b<\infty$, each function in $C([a,b])$
is a uniform subsequential limit of $Z_n$. In particular, the ratio
$\mu(B(\lambda,r))/r^{D(\lambda)}$ has lower and upper limits equal to zero and infinity, respectively, as $r\to0$.

For the quadratic family, we also express the lower and upper pointwise
dimensions of $\eta$ at every boundary point in terms of the earliest escape
time of critical value orbits for parameters in a ball centered there.
In Section \ref{sec:escape}, we show that the pointwise dimension of $\eta$
is infinite at Lebesgue-almost every point of $\partial M$ and relate
the fluctuations of escape times at $\eta$-typical parameters to Theorem
\ref{th:mass}~\textup{(b)}.

\subsection{Hausdorff densities and rigidity}
The fluctuations of ball masses lead to a rigidity theorem for
holomorphic families of rational maps. Gauthier \cite[Question 4.4]{Ga23}
considered an unstable dynamical pair $(f,a)$ over the unit disk
$\mathbb D$ whose activity measure satisfies $\mu=h\,\mathcal H^\alpha$,
where $\mathcal H^\alpha$ is $\alpha$-dimensional Hausdorff measure for some
$\alpha>0$ and $h$ is non-negative and measurable. The question concerns
the classification of such families as Latt\`es families ($\alpha=2$)
or isotrivial families of power maps $z^{\pm d}$ or signed Chebyshev
polynomials $\pm T_d$ ($\alpha=1$).
Isotriviality means holomorphic conjugacy to a fixed map after a finite
cover of $\Lambda$, with no restriction on the marked points.
The polynomial $T_d$ is defined by $T_d(z+z^{-1})=z^d+z^{-d}$. In odd degree the two signs give distinct
classes, since $T_d$ fixes both endpoints of its Julia interval and
$-T_d$ interchanges them.

For $\alpha=2$, Gauthier proved that the family consists of Latt\`es maps
under the additional assumptions that $\supp\mu=\mathbb D$ and $h$ is
continuous outside a discrete set \cite[Theorem C]{Ga23}.
We answer this question for $k$ marked points over a complex manifold
of dimension $m\ge k$, requiring a density only on a set of positive
$\mu$-measure. In fact, we establish rigidity under a weaker condition on the upper density.

\begin{theorem}\label{th:rigidity}
Suppose there are a Borel set $E\subset U$ with $\mu(E)>0$ and a number $\alpha>0$ such that
\begin{equation}\label{eq:upperdensity}
 0<\limsup_{r\to0}\frac{\mu(B(\lambda,r))}{r^\alpha}<\infty
\end{equation}
for $\mu$-almost every $\lambda\in E$. Then one of the following holds.
\begin{enumerate}
\item[\textup{(i)}] $\alpha=2m$ and every $f_\lambda$ is a Latt\`es map.
\item[\textup{(ii)}] $\alpha=2m-k$ and the family is isotrivial,
with all maps conjugate to a fixed power map $z^{\pm d}$ or a fixed
signed Chebyshev polynomial $\pm T_d$.
\end{enumerate}
\end{theorem}

In particular, the theorem applies if
$\mu|_E=h\,\mathcal H^\alpha|_E$ for some non-negative
measurable function $h$, see Lemma \ref{lem:hausdorff-density}.
The example in Section \ref{sec:rigidexample} shows that
imposing \eqref{eq:upperdensity} at a single parameter does not suffice.

\subsection{Further consequences in moduli space}\label{sec:ce-density}
Finally, we describe here two further consequences of Theorems \ref{th:moduli} and \ref{th:mass}.

\medskip\noindent\textbf{Bifurcation measures on subvarieties.}
Let $X\subseteq\mathcal M_d$ be an irreducible algebraic subvariety of
complex dimension $r\ge1$. Since every proper algebraic subvariety has zero
$\mu_{\rm bif}$-measure, we study bifurcations within $X$ through the measure
$\mu_X:=(\ddc(L|_{X_{\rm reg}}))^r$, extended by zero across the singular
locus \cite{GOV20,DMY26}. The measure $\mu_X$ is non-zero whenever $X$ is not
contained in the flexible Latt\`es locus $\mathcal L_d$
\cite[Lemma 6.8]{GOV20}. We write $B_X(x,\rho)$ for the ball of radius $\rho$
about $x$ in local coordinates on $X_{\rm reg}$.

\begin{corollary}\label{cor:subvariety}
Suppose $X\not\subset\mathcal L_d$. The following hold.
\begin{enumerate}
\item[\textup{(a)}] The measure $\mu_X$ is singular with respect to
the Lebesgue measure on $X_{\rm reg}$ and, for $\mu_X$-almost every $[f]$, we have
\[
 \dim_{\rm loc}\mu_X([f])=r\dim_H m_f=\frac{r\log d}{L(f)}.
\]
\item[\textup{(b)}] For every $x=[f]\in X_{\rm reg}\cap\supp\mu_X$, we have
\[
 \lim_{\rho\to0}\dim_H\bigl(\mu_X|_{B_X(x,\rho)}\bigr)=r\dim_H m_f.
\]
\item[\textup{(c)}] Every rigid Latt\`es class $x\in X_{\rm reg}$ belongs to
$\supp\mu_X$. Moreover, $\dim_H(\mu_X|_U)=2r$ for every open neighborhood
$U$ of $x$ in $X$.
\end{enumerate}
\end{corollary}

The limit in part~\textup{(b)} need not agree with the pointwise dimension
at the center. The Hausdorff dimension of the restriction of $\mu_X$ to
an open ball is the essential supremum of the pointwise dimensions in
that ball, see Lemma \ref{lem:localhausdorff}. At the rigid Latt\`es class
in Proposition \ref{prop:rigiddensity}, the pointwise dimension of
$\mu_{\rm bif}$ is two, while its restriction to every neighborhood has
Hausdorff dimension four.

The formula in part~\textup{(b)} also holds for holomorphic families over a
disk, even when their image in moduli space is not contained in an
algebraic curve. If $\nu:=\ddc_\lambda L(f_\lambda)\ne0$, then
$\lim_{\rho\to0}\dim_H(\nu|_{B(\lambda,\rho)})=\dim_H m_{f_\lambda}$
at every $\lambda\in\supp\nu$, see Remark \ref{rem:localdim}.
For comparison, at Misiurewicz parameters, Berteloot and the first author
obtained $\dim_H m_{f_\lambda}$ as a lower bound for the local
Hausdorff dimension of the bifurcation \emph{locus} \cite{BB18}.

\medskip\noindent\textbf{Lebesgue density of Collet--Eckmann maps.}
Since the work of Rees \cite{Ree86}, several results have established the
existence of positive Lebesgue measure sets of non-hyperbolic rational
maps. In particular, Astorg, Gauthier, Mihalache and Vigny
\cite[Theorem A]{AGMV19} proved that in every open set meeting
$\supp\mu_{\rm bif}$, the Collet--Eckmann maps in the support have positive
Lebesgue measure. We determine the asymptotic proportion of
Collet--Eckmann maps in shrinking balls centered at typical classes.
We call $f$ \emph{Collet--Eckmann} if there are $C,\delta>0$ such that
$|(f^n)'(v)|\ge Ce^{\delta n}$ for every critical value $v$ and every $n\ge1$.
For the geometric and statistical properties of Collet--Eckmann maps and
related notions of non-uniform hyperbolicity, see for instance
\cite{GS98,PRS03,PR07,Byl22}.

\begin{corollary}\label{cor:density}
For $\mu_{\rm bif}$-almost every $[f]\in\mathcal M_d$, the class $[f]$
is a Lebesgue density point of the Collet--Eckmann locus.
\end{corollary}

The Collet--Eckmann condition at $\mu_{\rm bif}$-almost every $[f]$ follows
from Theorem \ref{th:moduli}~\textup{(a)} and $L(f)\ge\tfrac12\log d$.
Together with the recurrence estimate in
Lemma \ref{lem:tails}, the simplicity of the critical points and the fact
that $J(f)=\PP^1$ at such parameters, this allows us to apply Aspenberg's
density theorem \cite[Theorem B]{Asp24}.
Alternatively, since the Collet--Eckmann condition implies summability
and the topological Collet--Eckmann condition, one can use the density result
of Lef\`evre \cite[Theorem 6.1]{Lef23}.

\subsection{Proof strategy: a dynamical regularization}
\label{sec:method}
The proofs of our main results rely on a common regularization strategy.
More precisely, to study the marked positions $X_{i,n}$ at time $n$, we regularize each
activity current $T_i$ at a later time $n+r$, replacing it by
$T_{i,n+r}:=d^{-n-r}X_{i,n+r}^*\omega$.
The difference has a potential
of size $O(d^{-n-r})$, while integration by parts against smooth tests
of the marked positions costs $O(d^n)$ in mass estimates. This leaves an
error of order $d^{-r}$, uniformly in $n$.

\medskip\noindent\textbf{Orbit statistics (Theorem \ref{th:typical}~\textup{(a)}).}
Since $X_{i,n+r}(\lambda)=f_\lambda^r(X_{i,n}(\lambda))$, the regularized
currents can be expressed in terms of the smooth approximations
$d^{-r}(f_\lambda^r)^*\omega$ to $m_\lambda$. We exploit this relation to
compare the statistics of marked orbits with those of $k$ independent
equilibrium orbits, with an error decaying exponentially in the gap between
earlier and later observations, see Proposition \ref{prop:transfer}.
The proof uses a fiberwise Poisson decomposition, which can alternatively be obtained using the Green operator of Dinh and Sibony, see Remark \ref{rem:green-operator}.
Our comparison complements the mixing result of de Th\'elin \cite{DT25},
which is formulated using time-dependent normalized pullbacks. Working
with the fixed measure $\mu$, we obtain joint equidistribution and control
returns to the critical set, allowing us to prove the existence of the Lyapunov exponents and determine their value.

\medskip\noindent\textbf{Transversality (Theorem \ref{th:typical}~\textup{(b)}).}
To estimate the mass of parameter balls, we need to vary the $k$ marked positions
independently to first order. We apply regularization to 
a smooth function of
$D_\lambda\A_n$ that detects small values of its least singular value. The geometry of the
smooth pullbacks gives an exponential lower bound for this singular
value almost everywhere, see Proposition \ref{prop:rank}. This forces the
limiting normalized derivatives to have full rank.

\medskip\noindent\textbf{Pointwise dimension (Theorems \ref{th:moduli} and \ref{th:mass}~\textup{(a)}).}
The entropy formula in \cite[Theorem 3.8]{DGV20} concerns a common
observation time for all marked orbits. For a ball of radius $e^{-t}$,
let $\tau_i(t)$ be the first time at which $\|P_{i,n}\|\ge e^t$.
Transversality allows us to stop each orbit at its own passage time and
obtain expansion comparable to $e^t$ in all $k$ target directions.
By Proposition~\ref{prop:passage}, for $\mu$-almost every $\lambda$ we have
\[
 -\log\mu(B(\lambda,e^{-t}))
 =2(m-k)t+(\log d)\sum_{i=1}^k\tau_i(t)+O_\lambda(\log t).
\]
Since $\tau_i(t)/t\to1/L(\lambda)$, division by $t$ gives the pointwise
dimension. Applying these results to critical values gives Theorem
\ref{th:moduli} and Corollary \ref{cor:subvariety}. Corollary
\ref{cor:density} follows from expansion and slow recurrence.

\medskip\noindent\textbf{Fluctuations and rigidity (Theorems \ref{th:mass}~\textup{(b)} and \ref{th:rigidity}).}
The comparison in Proposition \ref{prop:transfer} extends to any fixed
number of future observations along the same equilibrium orbit, uniformly
in the gaps between them. This allows us to transfer higher moment
estimates from equilibrium orbits to marked orbits and establish a
functional central limit theorem jointly with the parameter, see Proposition \ref{prop:wip}. Evaluating the centered logarithmic derivatives at the
passage times gives the fluctuations of ball masses, since the error
$O_\lambda(\log t)$ is negligible on the scale $\sqrt t$. The resulting
oscillations force the asymptotic variance to vanish almost everywhere
on the set in Theorem \ref{th:rigidity}. Zdunik's classification
\cite{Zdu14} and the analyticity of the family then give rigidity.

\subsection*{Acknowledgments}
This work was supported by the ANR project TIGerS (ANR-24-CE40-3604)
and the MIUR Excellence Department Project awarded to the Department
of Mathematics of the University of Pisa (CUP I57G22000700001).
The first author is affiliated with the GNSAGA group of INdAM.
The second author is supported by the National Science Foundation
(DMS-2554272) and the Simons Foundation Travel Support for
Mathematicians program.

\subsection*{AI Declaration}
The mathematical ideas underlying this paper are due to the authors.
The work grew out of two earlier works of ours: the joint paper \cite{BH26},
where we adapted the heat regularization ideas of \cite{RHRHW26} to the
setting of holomorphic dynamics, and the subsequent work \cite{HWY26}
on wave regularization in the setting of  geodesic flows. In the present paper,
in the spirit of \cite{BH26}, we adapt to the parametric setting the
regularization ideas in \cite{HWY26}.
We used ChatGPT 6--6.3 to search the literature, explore and check mathematical arguments,
and draft, revise and reorganize the manuscript.

\subsection*{Note} 
In their recent preprint \cite{JX} on the dynamical Andr\'e--Oort
conjecture, Z. Ji and J. Xie also obtained the joint equidistribution
and Lyapunov exponent statements of Theorem \ref{th:moduli} \textup{(a)}.
More generally, \cite[Theorem 1.6 and Proposition 3.10]{JX} imply
Theorem \ref{th:typical} for algebraic families with algebraic marked
points when $m=k$,
and the case $k<m$
follows by a slicing argument.
Their transversality theorem
\cite[Proposition 4.6]{JX} also applies to holomorphic families with
$m=k$. While our approaches to equidistribution are different,
the proofs of transversality share several ideas.

We completed this work independently before \cite{JX} appeared
and shared our manuscript with Ji and Xie upon its appearance.
In private communication, they informed us that although not included in their preprint, they have also
obtained the pointwise dimension formula in
Theorem \ref{th:moduli}~\textup{(a)} and the singularity of the
bifurcation measure in Theorem \ref{th:moduli}~\textup{(b)},
both of which they had already presented at several conferences.
They further informed us that they have obtained
Theorem \ref{th:moduli}~\textup{(c)}, Corollary \ref{cor:subvariety}
and, for algebraic families with algebraic marked points,
Theorem \ref{th:mass}~\textup{(a)} and the case $\alpha=2m$
of Theorem \ref{th:rigidity}. 
We also thank them for drawing our attention to a recent
preprint by J. Liu \cite{Liu}, which appears to contain related results.

We had planned to post this paper together with its companion
paper \cite{DMY}, in which we apply the method of dynamical
regularization developed here to answer \cite[Question 1.9]{DMY26}
and \cite[Question 2.4]{DeM18}.

\section{Regularization and comparison of orbit statistics}\label{sec:transfer}
In this section, we collect preliminary estimates on Green functions
and currents and show that, after averaging over parameters against
the activity measure, future observations of marked orbits have the
same statistical behaviour as equilibrium orbits, up to an error that
decays exponentially with their separation from the past.

\subsection{Green and bifurcation currents}\label{sec:potentials}
Let $\Lambda$ be a connected complex manifold of dimension $m\ge1$.
Let $f\colon\Lambda\times\PP^1\to\Lambda\times\PP^1$ be a
holomorphic map of the form
$f(\lambda,z)=(\lambda,f_\lambda(z))$, where each $f_\lambda$
is a rational map of degree $d\ge2$.
Let $m_\lambda$ be the unique measure of maximal entropy of
$f_\lambda$ \cite{FLM83,Lyu83a,Man83}. We write $\omega$ for the normalized Fubini--Study form on $\PP^1$ and use
$d^c:=\frac{i}{2\pi}(\bar\partial-\partial)$.

We recall the standard construction of the Green current; see for
instance \cite[Section 4.2.3]{Ber13} and \cite[Proposition 2.9]{Duj14}.
Write $\operatorname{pr}_2$ for the projection from $\Lambda\times\PP^1$
onto $\PP^1$. The Green current of the family $f$ is defined as
\begin{equation}\label{eq:greencurrent}
 \mathcal T:=\lim_{r\to\infty}U_r,
 \qquad \text{where}\qquad U_r:=d^{-r}(f^r)^*\operatorname{pr}_2^*\omega.
\end{equation}
On a relatively compact coordinate ball $V\Subset\Lambda$ (with
coordinates defined near $\overline V$), choose a smooth function $g$
on a neighborhood of $\overline V\times\PP^1$ such that
$d^{-1}f^*\operatorname{pr}_2^*\omega=\operatorname{pr}_2^*\omega+\ddc g$.
Set
\begin{equation}\label{eq:greenpotentials}
 G_r:=\sum_{j=0}^{r-1}d^{-j}g\circ f^j
 \qquad\text{and}\qquad G:=\sum_{j=0}^{\infty}d^{-j}g\circ f^j.
\end{equation}
The latter series converges uniformly on $V\times\PP^1$, and we have
\[
 U_r=\operatorname{pr}_2^*\omega+\ddc G_r
 \quad\text{and}\quad \mathcal T=\operatorname{pr}_2^*\omega+\ddc G.
\]
Setting $\iota_\lambda(z):=(\lambda,z)$, for every $\lambda\in V$ we have
\[
 \iota_\lambda^*U_r=d^{-r}(f_\lambda^r)^*\omega=:m_{\lambda,r}
 \qquad\text{and}\qquad \iota_\lambda^*\mathcal T=m_\lambda.
\]

We will use the following estimates.
\begin{lemma}\label{lem:greenapprox}
Let $V\Subset\Lambda$ be a coordinate ball as above, and let $G_r,G$
be as in \eqref{eq:greenpotentials}. There are constants $C>0$ and
$0<\gamma<1$ such that for every $r\ge0$, on $V\times\PP^1$, we have
\[
 \|G-G_r\|_\infty\le Cd^{-r},\qquad
 \|G_r\|_{C^\gamma}+\|G\|_{C^\gamma}\le C,
 \qquad\text{and}\qquad \|U_r\|_{C^4}\le Ce^{Cr}.
\]
\end{lemma}

\begin{proof}
The first bound follows from the tail of the series defining $G$.
Let $A>1$ bound the Lipschitz constant of $f$ on $V\times\PP^1$.
Since $\|g\circ f^j\|_\infty\le C$ and
$\operatorname{Lip}(g\circ f^j)\le CA^j$, interpolation gives
$\|g\circ f^j\|_{C^\gamma}\le CA^{\gamma j}$ for $0<\gamma<1$.
Choose $\gamma$ so that $A^\gamma<d$. The second bound follows by
summing the resulting geometric series. The last bound follows from the chain rule, since the
$C^5$ norms of the iterates of $f$ grow at most exponentially.
\end{proof}

Recall that the Lyapunov function of the family $f$ is the function
on $\Lambda$ defined as
\begin{equation}\label{eq:lyapunovfunction}
 L(\lambda):=\int_{\PP^1}\log|f_\lambda'|_{\rm sph}\,dm_\lambda.
\end{equation}
It is locally H\"older continuous and plurisubharmonic.
The bifurcation current of the family $f$ is defined as
$T_{\rm bif}:=\ddc L$ \cite{DeM03}. Bedford--Taylor theory \cite{BT82} allows one to
define its powers
$T_{\rm bif}^q$ for $1\le q\le m$; the top power $T_{\rm bif}^m$
is the \emph{bifurcation measure} of this family.
Let $\mathcal M_d$ be the moduli space of degree $d$ rational maps
up to M\"obius conjugacy. The Lyapunov exponent is conjugacy
invariant, so \eqref{eq:lyapunovfunction} also defines a function $L$
on $\mathcal M_d$, which has dimension $2d-2$. The bifurcation
measure on $\mathcal M_d$ \cite{BB07} is
\[
 \mu_{\rm bif}:=(\ddc L)^{2d-2}.
\]

\subsection{Marked points and activity currents}\label{sec:comparison}
\leavevmode We refer to \cite{DF08,Ga12,Duj14,FG22} for more details on the material in this subsection.

A \emph{marked point} is a holomorphic map
$a\colon\Lambda\to\PP^1$. Fix $1\le k\le m$ and marked points
$a_1,\ldots,a_k$. For $1\le i\le k$ and $n\ge0$ define
$X_{i,n}(\lambda):=f_\lambda^n(a_i(\lambda))$. Their joint orbit in
$Y:=(\PP^1)^k$ is
\[
 \A_n(\lambda):=(X_{1,n}(\lambda),\ldots,X_{k,n}(\lambda)).
\]
Write $F_\lambda:=f_\lambda^{\times k}$ for the coordinatewise map on
$Y$ and $\pi_\lambda:=m_\lambda^{\otimes k}$ for its invariant
product measure.
We consider the normalized pullback currents
\[
 T_{i,n}:=d^{-n}X_{i,n}^*\omega,\qquad n\ge0.
\]
Writing $j_{a_i}(\lambda):=(\lambda,a_i(\lambda))$, the graph
restrictions of the Green current and its approximants $U_r$ as in
\eqref{eq:greencurrent} give
\[
 j_{a_i}^*U_r=T_{i,r}\qquad\text{and}\qquad
 T_i:=j_{a_i}^*\mathcal T=\lim_{r\to\infty}T_{i,r}.
\]
The limit is a positive closed current with continuous local
potentials, the \emph{activity current} of $a_i$.

{For any marked point $a$, we denote its activity current by $T_a$.
By the definition of these currents and the Bedford--Taylor theory, we have
\[
 T_{f(a)}=dT_a\qquad\text{and}\qquad T_a^2=0,
\]
where $f(a)(\lambda):=f_\lambda(a(\lambda))$. The second identity follows
from the vanishing of the squares of the smooth approximants of $T_a$.
For marked critical points, see also \cite[Proposition 6.9]{DF08} and \cite[Theorem 6.1]{Ga12}.
If all critical points $c_1,\ldots,c_{2d-2}$ are holomorphically marked,
counted with multiplicity, the formula of DeMarco \cite{DeM03} (see also \cite{DF08}) gives
$\ddc L=\sum_iT_{c_i}$. Thus, setting $v_i(\lambda):=f_\lambda(c_i(\lambda))$,
for $1\le r\le m$ we have (see also \cite[Section 2.2]{AGMV19})
\begin{equation}\label{eq:criticaldecomp}
 (\ddc L)^r
 =r!\sum_{|I|=r}\bigwedge_{i\in I}T_{c_i}
 =r!\,d^{-r}\sum_{|I|=r}\bigwedge_{i\in I}T_{v_i},
\end{equation}
where the sums are over subsets $I\subset\{1,\ldots,2d-2\}$.
For families of polynomials, we can omit the critical point at infinity,
whose activity current vanishes.}

On a coordinate ball $U\subset\Lambda$ with Euclidean K\"ahler
form $\beta:=\frac i2\sum_{j=1}^m d\lambda_j\wedge d\bar\lambda_j$,
we define the locally finite trace measure
\[
 \mu:=T_1\wedge\cdots\wedge T_k\wedge\beta^{m-k}.
\]
This measure gives zero mass to pluripolar sets. The smooth measures
\[
 \mu_l:=T_{1,l}\wedge\cdots\wedge T_{k,l}\wedge\beta^{m-k}
\]
converge weakly to $\mu$ as $l\to\infty$, by local uniform
convergence of the potentials.

\smallskip

Let $\mathcal T_i$ and $U_{i,r}$ be the pullbacks of
$\mathcal T$ and $U_r$ to $U\times Y$ by the map
$(\lambda,y)\mapsto(\lambda,y_i)$. On a fiber over $\lambda$,
the wedge product of the $U_{i,r}$ restricts to
$m_{\lambda,r}^{\otimes k}$, which tends weakly to $\pi_\lambda$.
Denote by $j_n\colon U\to U\times Y$ the map defined by
$j_n(\lambda):=(\lambda,\A_n(\lambda))$.
Since $f_\lambda^r(X_{i,n}(\lambda))=X_{i,n+r}(\lambda)$,
we have $d^{-n}j_n^*U_{i,r}=T_{i,n+r}$. Passing to the limit as
$r\to\infty$ gives the first identity below, and comparing the local
potentials in \eqref{eq:greenpotentials} gives the second, on any
coordinate ball $V\Subset U$:
\begin{equation}\label{eq:potential}
 j_n^*\mathcal T_i=d^nT_i
 \qquad\text{and}\qquad
 T_{i,n+r}-T_i=\ddc\big[d^{-n}(G_r-G)(\lambda,X_{i,n})\big].
\end{equation}
By Lemma \ref{lem:greenapprox}, the potential in brackets has
sup-norm at most $Cd^{-n-r}$ on $V$.

\begin{lemma}\label{lem:holdermean}
For every coordinate ball $V\Subset U$, every $0<\eta\le1$ and every
$\phi\in C^\eta(V\times Y)$, we have, with $\gamma$ as in
Lemma \ref{lem:greenapprox},
\begin{equation}\label{eq:holdermean}
 \left\|\lambda\longmapsto\int_Y\phi(\lambda,y)\,d\pi_\lambda(y)
 \right\|_{C^{\gamma\eta/2}(V)}
 \le C\|\phi\|_{C^\eta(V\times Y)}.
\end{equation}
\end{lemma}

\begin{proof}
Normalize $\|\phi\|_{C^\eta}\le1$. For distinct $\lambda,\lambda'\in V$
with $|\lambda-\lambda'|\le1$, denote $\delta:=|\lambda-\lambda'|$. By Lemma \ref{lem:greenapprox}, the
potential $G(\lambda,\cdot)-G(\lambda',\cdot)$ of
$m_\lambda-m_{\lambda'}$ has supremum norm at most $C\delta^\gamma$.
Smoothing a $C^\eta$ function of one fiber coordinate at scale $\epsilon$ and integrating by parts gives
\[
 \left|\int_{\PP^1}h\,d(m_\lambda-m_{\lambda'})\right|
 \le C(\epsilon^\eta+\delta^\gamma\epsilon^{\eta-2})
\]
for $\|h\|_{C^\eta}\le1$. In the telescoping expansion of
$\pi_\lambda-\pi_{\lambda'}$, integration over the other
coordinates preserves this bound on the test. The change from
$\phi(\lambda,\cdot)$ to $\phi(\lambda',\cdot)$ contributes at most
$C\delta^\eta$.
Choosing $\epsilon=\delta^{\gamma/2}$ proves the H\"older bound;
the supremum bound follows since $\pi_\lambda$ is a probability
measure.
\end{proof}

For the volume estimates on orbit graphs, let $\omega_i$ be the
pullback of $\omega$ to $Y$ by the $i$th projection. Set
$\omega_Y:=\sum_i\omega_i$ and
$v:=\omega_Y^k/k!=\omega_1\wedge\cdots\wedge\omega_k$.
Set $\Omega_l:=\beta+\A_l^*\omega_Y$.

\begin{lemma}\label{lem:mixed}
For every compact set $K\Subset U$, there exists a constant $C_K>0$
such that, for every integer $0\le a\le m$, every choice of non-negative
integers $l_1,\ldots,l_a$ and every wedge product $M_0$ of $m-a$
factors chosen from $\beta$, $T_i$ and $T_{i,l}$, $1\le i\le k$, $l\ge0$,
we have
\[
 \int_K\Omega_{l_1}\wedge\cdots\wedge\Omega_{l_a}\wedge M_0
 \le C_K d^{l_1+\cdots+l_a}.
\]
\end{lemma}

\begin{proof}
On a coordinate ball $V\Subset U$, choose a smooth potential $h_i$
of $a_i^*\omega$. By \eqref{eq:greenpotentials}, the currents $T_{i,l}$
and $T_i$ have local potentials $h_i+G_l\circ j_{a_i}$ and
$h_i+G\circ j_{a_i}$, respectively, whose sup-norms on relatively
compact subballs are uniformly bounded by Lemma \ref{lem:greenapprox}.
Since $d^{-l}\Omega_l=d^{-l}\beta+\sum_i T_{i,l}$, the same holds for
$d^{-l}\Omega_l$. Applying the Chern--Levine--Nirenberg inequalities
on a finite cover of $K$ by relatively compact subballs of such balls
$V$, we obtain
\[
 \int_K\bigwedge_{j=1}^a(d^{-l_j}\Omega_{l_j})\wedge M_0\le C_K,
\]
which gives the desired estimate.
\end{proof}

\subsection{Comparison of marked and equilibrium orbits}
For $p\ge0$ and $0<\eta\le1$, we will consider real-valued $C^\eta$
functions on $U\times Y^p$, endowed with the product of the Euclidean
metric on $U$ and the metric induced by $\omega_Y$ on each copy of $Y$.
For $\eta=1$, we use the Lipschitz norm.

Given non-negative integers $t_1,\ldots,t_p$ and a function $\Psi$ on
$U\times Y^p$, we define the function $P$ on $U$ by
\[
 P(\lambda):=\Psi(\lambda,\A_{t_1}(\lambda),\ldots,\A_{t_p}(\lambda)),
\]
with $P=\Psi$ if $p=0$.

For $s\ge1$, non-negative integers $n_1\le\cdots\le n_s$ and
continuous functions $\phi_1,\ldots,\phi_s$ on $U\times Y$, set
\[
 Q(\lambda):=\prod_{j=1}^s\phi_j(\lambda,\A_{n_j}(\lambda))
 \quad\text{and}\quad
 \overline Q(\lambda):=\int_Y\prod_{j=1}^s
   \phi_j(\lambda,F_\lambda^{n_j-n_1}y)\,d\pi_\lambda(y).
\]
Observe that in the definition of $\overline Q$ the observations at
times $n_j-n_1$ are made along the same equilibrium orbit, rather
than at independent points distributed according to $\pi_\lambda$.
For a continuous function $\phi$ on $U\times Y$, we write
$\pi_\lambda\phi:=\int_Y\phi(\lambda,y)\,d\pi_\lambda(y)$;
we use the same notation for functions depending only on $y$.

\begin{proposition}\label{prop:transfer}
For every compact set $K\Subset U$, all integers $p\ge0$ and $s\ge1$,
and every $0<\eta\le1$, there exist constants $C,c>0$ such that, for
all non-negative integers
\[
 0\le t_1\le\cdots\le t_p\le b<n_1\le\cdots\le n_s
\]
(with $b=0$ if $p=0$), every $\Psi\in C^\eta(U\times Y^p)$ supported
in $K\times Y^p$, and all $\phi_1,\ldots,\phi_s\in C^\eta(U\times Y)$,
we have
\begin{equation}\label{eq:transfer}
 \left|\int P(Q-\overline Q)\,d\mu\right|
 \le C e^{-c(n_1-b)}\norm{\Psi}_{C^\eta(U\times Y^p)}
             \prod_{j=1}^s\norm{\phi_j}_{C^\eta(U\times Y)} .
\end{equation}
\end{proposition}

We refer to $t_1,\ldots,t_p$ and $n_1,\ldots,n_s$ as the
\emph{earlier times} and \emph{later times}, respectively.
Observe that the estimate is uniform in the gaps $n_{j+1}-n_j$
between consecutive later times.

We prove Proposition \ref{prop:transfer} for $s=1$ in Section
\ref{sec:singletime} and for general $s$ by induction in Section
\ref{sec:blocks}. Since $K$ is compact, we can work locally on
relatively compact coordinate balls $V\Subset U$, using a partition
of unity if necessary.

\subsection{Proof of Proposition \ref*{prop:transfer} for $s=1$}\label{sec:singletime}
For $s=1$, writing $n:=n_1$ and $\phi:=\phi_1$, we can rewrite
\eqref{eq:transfer} as
\[
 \left|\int P\cdot(\phi\circ j_n)\,d\mu
       -\int P\cdot(\pi_\lambda\phi)\,d\mu\right|
 \le Ce^{-c(n-b)}\|\Psi\|_{C^\eta}\|\phi\|_{C^\eta}.
\]

First suppose that $\Psi$ and $\phi$ are smooth with $C^4$ norms
at most one. Write $\Xi_b:=\beta+\sum_{j=1}^p\A_{t_j}^*\omega_Y$.
Since the orbit maps are holomorphic, the $C^2$ bounds on $\Psi$
and $\phi$ give
\begin{equation}\label{eq:ddc-bounds}
 -C\Xi_b\le\ddc P\le C\Xi_b
 \quad\text{and}\quad
 -C(\Xi_b+\Omega_n)\le\ddc\big(P\cdot(\phi\circ j_n)\big)
                    \le C(\Xi_b+\Omega_n).
\end{equation}

\medskip\noindent\textbf{Step 1. Regularization at time $n+r$.}\enspace
We first consider the integral
\[
 \int P\cdot(\phi\circ j_n)\,d\mu
 =\int P\cdot(\phi\circ j_n)\,T_1\wedge\cdots\wedge T_k\wedge\beta^{m-k}.
\]
For an integer $r\ge0$ to be chosen later, set
$h_i:=d^{-n}(G_r-G)(\lambda,X_{i,n})$.
By \eqref{eq:potential} and Lemma \ref{lem:greenapprox}, we have
$T_{i,n+r}-T_i=\ddc h_i$ and $\|h_i\|_\infty\le Cd^{-n-r}$ on $V$.
Hence,
\[
 \int P\cdot(\phi\circ j_n)\,d\mu_{n+r}-\int P\cdot(\phi\circ j_n)\,d\mu
 =\sum_{i=1}^k\int P\cdot(\phi\circ j_n)\,\ddc h_i
 \wedge\bigwedge_{j<i}T_{j,n+r}\wedge\bigwedge_{j>i}T_j\wedge\beta^{m-k}.
\]
Integrating by parts and using \eqref{eq:ddc-bounds} and Lemma \ref{lem:mixed},
we obtain
\[
 \begin{aligned}
 \left|\int P\cdot(\phi\circ j_n)\,d\mu_{n+r}-\int P\cdot(\phi\circ j_n)\,d\mu\right|
 &\le Cd^{-n-r}\sum_{i=1}^k\int_K(\Xi_b+\Omega_n)
 \wedge\bigwedge_{j<i}T_{j,n+r}\wedge\bigwedge_{j>i}T_j\wedge\beta^{m-k}\\
 &\le Cd^{-n-r}(d^b+d^n)\le Cd^{-r}.
 \end{aligned}
\]
Set $\Phi_r:=\phi\,U_{1,r}\wedge\cdots\wedge U_{k,r}$.
Since $d^{-n}j_n^*U_{i,r}=T_{i,n+r}$, we have
\begin{equation}\label{eq:regularization}
 \int P\cdot(\phi\circ j_n)\,d\mu
 =\int P\cdot(\phi\circ j_n)\,d\mu_{n+r}+O(d^{-r})
 =d^{-kn}\int P\cdot j_n^*\Phi_r\wedge\beta^{m-k}+O(d^{-r}).
\end{equation}

\medskip\noindent\textbf{Step 2. Fiberwise Poisson decomposition.}\enspace
We now study the integral on the right hand side of \eqref{eq:regularization}.
Recall that $v=\omega_Y^k/k!$ is the volume form of mass one on $Y$.
Write $\Phi_r|_{\{\lambda\}\times Y}=B_r(\lambda,y)v$. By the definition of
$\Phi_r$, we have
\[
 \overline B_r(\lambda):=\int_Y B_r(\lambda,y)v
 =\int_Y\phi(\lambda,y)\,d m_{\lambda,r}^{\otimes k}(y).
\]
Since $B_r-\overline B_r$ has zero mean on each fiber, there is a unique
smooth function $u$ on $V\times Y$ satisfying, for every $\lambda\in V$,
\[
 \ddc_y u\wedge\omega_Y^{k-1}=(B_r-\overline B_r)v
 \quad\text{and}\quad \int_Y u\,v=0,
\]
where $\ddc_y$ acts only in the fiber variables. By the $C^4$ bound on
$\phi$ and Lemma \ref{lem:greenapprox}, we have
$\|B_r\|_{C^4}+\|\overline B_r\|_{C^4}\le Ce^{Cr}$.
The Poisson operator on $Y$ is independent of $\lambda$, so its inverse
on functions of mean zero commutes with differentiation in the real
parameter coordinates. For a fixed $0<\theta<1$ and every multiindex
$\alpha$ with $|\alpha|\le2$, standard elliptic estimates for the
Poisson equation on $Y$ (see, e.g., \cite[Theorem 6.2]{GT01}) give
\[
 \|\partial_\lambda^\alpha u\|_{C_y^{2,\theta}}
 \le C\|\partial_\lambda^\alpha(B_r-\overline B_r)\|_{C_y^{0,\theta}}
 \le Ce^{Cr},
\]
where the norms in $y$ are taken uniformly in $\lambda\in V$.
In particular, $\|u\|_{C^2(V\times Y)}+\|\overline B_r\|_{C^2(V)}\le Ce^{Cr}$.
Using the full operator $\ddc$ on $V\times Y$, we write
\begin{equation}\label{eq:poisson-decomposition}
 \Phi_r=\overline B_r v+\ddc u\wedge\omega_Y^{k-1}+\Gamma,
\end{equation}
where $\Gamma$ restricts to zero on every fiber by the Poisson equation
and satisfies $\|\Gamma\|_{C^0(V\times Y)}\le Ce^{Cr}$ by the above bounds.
We observe that a similar decomposition can be obtained using the Green operator of Dinh and Sibony and can be used instead in the proof below, see Remark \ref{rem:green-operator}.

\medskip\noindent\textbf{Step 3. Estimates for the Poisson and horizontal terms.}\enspace
By \eqref{eq:poisson-decomposition}, we have
\begin{equation}\label{eq:integral-decomposition}
\begin{aligned}
 d^{-kn}\int P\cdot j_n^*\Phi_r\wedge\beta^{m-k}
 &=d^{-kn}\int P\cdot\overline B_r\,\A_n^*v\wedge\beta^{m-k}\\
 &\quad+d^{-kn}\int P\,\ddc(u\circ j_n)\wedge
       (\A_n^*\omega_Y)^{k-1}\wedge\beta^{m-k}\\
 &\quad+d^{-kn}\int P\cdot j_n^\ast\Gamma\wedge\beta^{m-k}.
\end{aligned}
\end{equation}

We will now estimate the last two terms. For the last one, we use the
following lemma.

\begin{lemma}
\label{lem:horizontal}
For every compact set $K\Subset V$, there exists a constant $C_K>0$
such that, for every $n\ge0$ and every smooth $(k,k)$-form $\Gamma$ on
$V\times Y$ whose restriction to every fiber is zero, we have
\[
 d^{-kn}\int_K\big|j_n^*\Gamma\wedge\beta^{m-k}\big|
       \le C_K d^{-n/2}\|\Gamma\|_{C^0(V\times Y)}.
\]
\end{lemma}

\begin{proof}
At each point choose unitary coframes in the parameter and fiber
cotangent spaces adapted to a singular value decomposition of $D\A_n$.
Since the vertical restriction of $\Gamma$ vanishes, each term of
$\Gamma$ is a coefficient bounded by $C\|\Gamma\|_{C^0}$ times
$\alpha\wedge\overline\delta$, where $\alpha$ and $\delta$ are monomials
in these coframes and at least one contains a parameter covector.
Suppose $\alpha$ contains such a factor.
Then $|j_n^*\alpha|_\beta^2$, if non-zero, is a product of at most
$k-1$ squared singular values of $D\A_n$, while $|j_n^*\delta|_\beta^2$
may involve all $k$. Expanding the powers of
$\Omega_n=\beta+\A_n^*\omega_Y$ in these frames gives
\[
 |j_n^*\alpha|_\beta^2\,\beta^m
 \le C\Omega_n^{k-1}\wedge\beta^{m-k+1}\quad\text{and}\quad
 |j_n^*\delta|_\beta^2\,\beta^m
 \le C\Omega_n^k\wedge\beta^{m-k}.
\]
By the Cauchy--Schwarz inequality and Lemma \ref{lem:mixed}, summing over the finitely
many monomials gives
\[
 d^{-kn}\int_K|j_n^*\Gamma\wedge\beta^{m-k}|
 \le C_K\|\Gamma\|_{C^0}d^{-kn}d^{(k-1)n/2}d^{kn/2}
 =C_K\|\Gamma\|_{C^0}d^{-n/2}.
\]
This completes the proof.
\end{proof}

By Lemma \ref{lem:horizontal} and the bound on $\Gamma$ in Step 2, we have
\[
 \left|d^{-kn}\int P\cdot j_n^*\Gamma\wedge\beta^{m-k}\right|
 \le Ce^{Cr}d^{-n/2}.
\]
Since $\omega_Y$ is closed and $P$ has compact support, integration by
parts, \eqref{eq:ddc-bounds} and Lemma \ref{lem:mixed} give
\begin{equation}\label{eq:poisson-estimate}
\begin{aligned}
 \left|d^{-kn}\int P\,\ddc(u\circ j_n)\wedge
       (\A_n^*\omega_Y)^{k-1}\wedge\beta^{m-k}\right|
 &=\left|d^{-kn}\int (u\circ j_n)\,\ddc P\wedge
       (\A_n^*\omega_Y)^{k-1}\wedge\beta^{m-k}\right|\\
 &\le Ce^{Cr}d^{-kn}\int_K \Xi_b\wedge\Omega_n^{k-1}\wedge\beta^{m-k}
 \le Ce^{Cr}d^{b-n}.
\end{aligned}
\end{equation}

\medskip\noindent\textbf{Step 4. Comparison with the activity and equilibrium measures.}\enspace
We now consider the first integral on the right hand side of
\eqref{eq:integral-decomposition}. Since $v=\omega_1\wedge\cdots\wedge\omega_k$
and $d^{-n}\A_n^*\omega_i=T_{i,n}$, we have
\[
 d^{-kn}\int P\cdot\overline B_r\,\A_n^*v\wedge\beta^{m-k}
 =\int P\cdot\overline B_r\,d\mu_n.
\]
We first compare this integral with that with respect to $\mu$.
By \eqref{eq:potential} with $r=0$ and Lemma \ref{lem:greenapprox},
the currents $T_{i,n}-T_i$ have potentials of sup-norm at most
$Cd^{-n}$ on $V$. Moreover, since $\|\overline B_r\|_{C^2(V)}\le Ce^{Cr}$,
we have
\[
 -Ce^{Cr}\Xi_b\le\ddc(P\cdot\overline B_r)\le Ce^{Cr}\Xi_b.
\]
Proceeding as in Step 1 and applying Lemma \ref{lem:mixed}, we obtain
\[
 \left|\int P\cdot\overline B_r\,d\mu_n-\int P\cdot\overline B_r\,d\mu\right|
 \le Ce^{Cr}d^{-n}\sum_{i=1}^k\int_K\Xi_b
 \wedge\bigwedge_{j<i}T_{j,n}\wedge\bigwedge_{j>i}T_j\wedge\beta^{m-k}
 \le Ce^{Cr}d^{b-n}.
\]
We next compare $\overline B_r(\lambda)$ and $\pi_\lambda\phi$.
By Lemma \ref{lem:greenapprox}, the potential
$G_r(\lambda,\cdot)-G(\lambda,\cdot)$ of $m_{\lambda,r}-m_\lambda$
has sup-norm at most $Cd^{-r}$, uniformly in $\lambda\in V$.
Expanding the difference of the product measures and integrating by
parts in each coordinate, we obtain
\[
 |\overline B_r(\lambda)-\pi_\lambda\phi|
 =\left|\int_Y\phi(\lambda,\cdot)\,d(m_{\lambda,r}^{\otimes k}-m_\lambda^{\otimes k})\right|
 \le Cd^{-r}\|\phi\|_{C^2}\le Cd^{-r},
\]
since all the other coordinate measures have mass one. Hence, we obtain
\[
 \left|\int P\cdot\overline B_r\,d\mu-\int P\cdot(\pi_\lambda\phi)\,d\mu\right|
 \le Cd^{-r}.
\]

\medskip\noindent\textbf{Step 5. Choice of scales and conclusion.}\enspace
Combining the estimates obtained in Steps 1--4, we obtain
\[
 \left|\int P\cdot(\phi\circ j_n)\,d\mu-\int P\cdot(\pi_\lambda\phi)\,d\mu\right|
 \le C\big[d^{-r}+e^{Cr}(d^{-n/2}+d^{b-n})\big].
\]
Set $q:=n-b$. Since $q\le n$, choosing $r=\lfloor\delta q\rfloor$ for a
sufficiently small $\delta>0$, we obtain, for some $c_0>0$,
\begin{equation}\label{eq:smooth-transfer}
 \left|\int P\cdot(\phi\circ j_n)\,d\mu-\int P\cdot(\pi_\lambda\phi)\,d\mu\right|
 \le Ce^{-c_0q}.
\end{equation}

We now consider functions $\Psi$ and $\phi$ with $C^\eta$ norms at most one.
Fix a compact set $K'\Subset V$ containing $K$ in its interior.
For every sufficiently small $\epsilon>0$, regularization at scale $\epsilon$
(with a parameter cutoff equal to one on a neighborhood of $K'$ for $\phi$ if needed)
gives smooth functions $\Psi_\epsilon$ and $\phi_\epsilon$, with $\Psi_\epsilon$
supported in $K'\times Y^p$, satisfying
\[
 \|\Psi-\Psi_\epsilon\|_{C^0}+\|\phi-\phi_\epsilon\|_{C^0}\le C\epsilon^\eta
 \qquad\text{and}\qquad
 \|\Psi_\epsilon\|_{C^4}+\|\phi_\epsilon\|_{C^4}\le C\epsilon^{-4},
\]
where the $C^0$ norms are taken over the respective product domains above $K'$.
Applying \eqref{eq:smooth-transfer} to the regularized functions (with support over $K'$) and using bilinearity, we obtain
\[
 \left|\int P\cdot(\phi\circ j_n)\,d\mu-\int P\cdot(\pi_\lambda\phi)\,d\mu\right|
 \le C\big(\epsilon^\eta+\epsilon^{-8}e^{-c_0q}\big).
\]
Choosing $\epsilon=\epsilon_*e^{-\epsilon_0q}$, with $\epsilon_*>0$ sufficiently
small and $0<\epsilon_0<c_0/8$, gives the desired estimate.
This completes the proof of Proposition \ref{prop:transfer} for $s=1$.

\begin{remark}
\label{rem:green-operator}
Alternatively, the decomposition in Step 2 can be obtained using the
Green operator $\mathcal L$ of Dinh and Sibony
\cite[Propositions 2.3.2 and 2.4.7]{DS10a}.
Averaging its conjugates over the group $\mathrm{PSU}(2)^k$ of holomorphic isometries of
$Y$, we may assume that $\mathcal L$ commutes with the pullbacks by this group
and hence, by transitivity, preserves smoothness.
Setting $H_\lambda:=\mathcal L((B_r(\lambda,\cdot)-\overline B_r(\lambda))v)$
and denoting by $H$ the corresponding vertical form on $V\times Y$, we have
\[
 \Phi_r=\overline B_r v+\ddc H+\Gamma,
\]
where $\Gamma$ restricts to zero on every fiber, since
$\ddc_yH_\lambda=(B_r-\overline B_r)v$. By linearity and the
$L^\infty$-to-$C^1$ estimate for $\mathcal L$ in \cite[Proposition 2.3.2]{DS10a}, the $C^1(Y)$ norms of
$H_\lambda$ and of its parameter derivatives of order at most two are
bounded by $Ce^{Cr}$, uniformly in $\lambda\in V$. The mixed and horizontal components of $\ddc H$ involve at most one
fiber derivative and two parameter derivatives. Hence
$\|H\|_{C^0(V\times Y)}+\|\Gamma\|_{C^0(V\times Y)}\le Ce^{Cr}$.
The estimate \eqref{eq:poisson-estimate} is then replaced by
\[
\begin{aligned}
 \left|d^{-kn}\int P\cdot j_n^*(\ddc H)\wedge\beta^{m-k}\right|
 &=\left|d^{-kn}\int \ddc P\wedge j_n^*H\wedge\beta^{m-k}\right|\\
 &\le Ce^{Cr}d^{-kn}\int_K\Xi_b\wedge\Omega_n^{k-1}\wedge\beta^{m-k}
 \le Ce^{Cr}d^{b-n}.
\end{aligned}
\]
The proof can then be completed as above.
\end{remark}

\subsection{Proof of Proposition \ref*{prop:transfer} for general $s$}
\label{sec:blocks}
We first deduce from the case $s=1$ of Proposition \ref{prop:transfer}
an estimate for equilibrium orbits.

\begin{lemma}\label{lem:equilibrium-mixing}
For every compact set $K\Subset U$, every integer $j\ge1$ and every
$0<\eta\le1$, there exist constants $C,c>0$ such that, for every
$\lambda\in K$, all non-negative integers $0\le h_1\le\cdots\le h_j<h$,
and all $\Theta\in C^\eta(Y^j)$ and $\varphi\in C^\eta(Y)$, we have
\[
 \left|\int_Y\Theta(F_\lambda^{h_1}y,\ldots,F_\lambda^{h_j}y)
 \big[\varphi(F_\lambda^h y)-\pi_\lambda\varphi\big]\,d\pi_\lambda(y)\right|
 \le Ce^{-c(h-h_j)}\|\Theta\|_{C^\eta}\|\varphi\|_{C^\eta}.
\]
\end{lemma}

\begin{proof}
For a fixed $\lambda\in K$, consider the constant family with map
$f_\lambda$ over the auxiliary parameter space $Y$, with the coordinate
projections as marked points. The joint orbit at $y$ is
$(F_\lambda^n y)_{n\ge0}$ and the activity currents
$\operatorname{pr}_i^*m_\lambda$ have product $\pi_\lambda$.
Since the auxiliary parameter space has dimension $k$, this product
is the measure $\mu$ in Proposition \ref{prop:transfer} for this family.
Applying the case $s=1$ of Proposition \ref{prop:transfer} in finitely many fixed coordinate charts of $Y$ and using a partition of unity gives the desired estimate. The constants are uniform for $\lambda\in K$ by Lemma \ref{lem:greenapprox}, since the Green potentials of the constant families are the fiber restrictions of $G_r$ and $G$.
\end{proof}

We now prove Proposition \ref{prop:transfer} by induction on $s$.
Assume that $s\ge2$ and that the proposition holds for $s-1$, every
$p\ge0$ and every H\"older exponent in $(0,1]$. By a partition of unity, we
may assume that $K\Subset V\Subset U$ for a coordinate ball $V$.
Normalize the $C^\eta$ norms of
$\Psi,\phi_1,\ldots,\phi_s$ to be at most one. Set $q:=n_1-b$ and
$l:=n_s-n_{s-1}$, and fix a sufficiently small $\delta>0$ to be chosen below.

\medskip\noindent\textbf{Case 1. Nearby times: $l\le\delta q$.}\enspace
Define the function $\widetilde\phi_{s-1}$ on $V\times Y$ by
\[
 \widetilde\phi_{s-1}(\lambda,y):=
 \phi_{s-1}(\lambda,y)\cdot\phi_s(\lambda,F_\lambda^l y).
\]
Replacing the last two tests by $\widetilde\phi_{s-1}$ at time
$n_{s-1}$ leaves both $Q$ and $\overline Q$ unchanged.
Since $(\lambda,y)\mapsto(\lambda,F_\lambda y)$ is Lipschitz on
$V\times Y$, we have $\|\widetilde\phi_{s-1}\|_{C^\eta}\le Ce^{Cl}$.
By induction, for some $c_{s-1}>0$, we obtain
\[
 \left|\int P\cdot(Q-\overline Q)\,d\mu\right|
 \le Ce^{-c_{s-1}q+Cl}\le Ce^{-(c_{s-1}-C\delta)q}.
\]
Choosing $\delta$ so that $C\delta<c_{s-1}/2$ gives the desired estimate.

\medskip\noindent\textbf{Case 2. Separated times: $l>\delta q$.}\enspace
 Set $M_s(\lambda):=\pi_\lambda\phi_s$. We also define
\[
 Q_-(\lambda):=\prod_{j=1}^{s-1}\phi_j(\lambda,\A_{n_j}(\lambda))
 \quad\text{and}\quad
 \overline Q_-(\lambda):=\int_Y\prod_{j=1}^{s-1}
 \phi_j(\lambda,F_\lambda^{n_j-n_1}y)\,d\pi_\lambda(y).
\]
Define the earlier test  function $\widetilde\Psi$ on $V\times Y^{p+s-1}$ by
\[
 \widetilde\Psi(\lambda,x_1,\ldots,x_p,y_1,\ldots,y_{s-1})
 :=\Psi(\lambda,x_1,\ldots,x_p)\prod_{j=1}^{s-1}\phi_j(\lambda,y_j).
\]
Its $C^\eta$ norm is uniformly bounded and its support in the
parameter variable is contained in $K$.
Applying Proposition \ref{prop:transfer} for $s=1$ at time $n_s$,
with earlier times $t_1,\ldots,t_p,n_1,\ldots,n_{s-1}$ and
$b'=n_{s-1}$, we obtain
\[
 \left|\int P\cdot Q\,d\mu-\int P\cdot Q_-\cdot M_s\,d\mu\right|
 \le Ce^{-cl}.
\]
Applying Lemma \ref{lem:equilibrium-mixing} at fixed $\lambda$ with earlier
times $n_j-n_1$ for $1\le j<s$, last time $n_s-n_1$, and
$\Theta(y_1,\ldots,y_{s-1})=\prod_{j=1}^{s-1}\phi_j(\lambda,y_j)$,
we obtain $|\overline Q(\lambda)-\overline Q_-(\lambda)M_s(\lambda)|\le Ce^{-cl}$.
Since this estimate is uniform on $K$, $|P|\le1$ and $\mu(K)<\infty$, we have
\[
 \left|\int P\cdot\overline Q\,d\mu
       -\int P\cdot\overline Q_-\cdot M_s\,d\mu\right|\le Ce^{-cl}.
\]
Combining the two estimates gives
\[
 \left|\int P\cdot(Q-\overline Q)\,d\mu\right|
 \le \left|\int P\cdot M_s\cdot(Q_--\overline Q_-)\,d\mu\right|+Ce^{-cl}.
\]
By Lemma \ref{lem:holdermean}, the earlier test  function $\Psi\cdot M_s$
has uniformly bounded $C^{\gamma\eta/2}$ norm and the same support
constraint. The test  functions $\phi_1,\ldots,\phi_{s-1}$ also have uniformly
bounded $C^{\gamma\eta/2}$ norms. Applying the induction hypothesis
with this exponent and using $l>\delta q$, we obtain, for some $c',c''>0$,
\[
 \left|\int P\cdot(Q-\overline Q)\,d\mu\right|
 \le Ce^{-c'q}+Ce^{-cl}\le Ce^{-c''q}.
\]
This completes the proof of Proposition \ref{prop:transfer}.\hfill$\square$

\section{Typical marked orbits, transversality, \texorpdfstring{and proof of Theorem \ref*{th:typical}}{and proof of Theorem 1.2}}\label{sec:orbits}
In this section, we prove Theorem \ref{th:typical}. We first establish joint
equidistribution of the marked orbits and show that their Lyapunov exponents
coincide with $L(\lambda)$. We then obtain a quantitative lower bound for the
least singular value of the parameter derivative, which allows us to prove
the transversality assertion of the theorem.

\subsection{Equidistribution and Lyapunov exponents}\label{sec:stronglaw}
We use the notation of Section \ref{sec:comparison}. Recall that we set
$X_{i,n}(\lambda)=f_\lambda^n(a_i(\lambda))$,
$\A_n=(X_{1,n},\ldots,X_{k,n})$, $Y=(\PP^1)^k$, and
$\pi_\lambda=m_\lambda^{\otimes k}$. On a coordinate ball $U\subset\Lambda$,
with Euclidean K\"ahler form $\beta$, we assume that the measure
\[
\mu=T_1\wedge\cdots\wedge T_k\wedge\beta^{m-k}
\]
is non-zero, where $T_i$ is the activity current of $a_i$.

Replacing each marked point by a suitable iterate, we may assume that,
for every $i$ and $j\ge0$, the set of parameters $\lambda$ such that
$X_{i,j}(\lambda)\in\Crit(f_\lambda)$ is a proper analytic subset of
$\Lambda$. Indeed, if this relation holds on $\Lambda$ for more than
$2d-2$ indices $j$, at each parameter two of the corresponding images must
coincide. Since $\Lambda$ is connected, one of these finitely many
equalities holds on $\Lambda$, say $X_{i,j}=X_{i,l}$ with $j<l$. Their activity
currents are $d^jT_i$ and $d^lT_i$, respectively, by
\eqref{eq:potential}, so $T_i=0$, a contradiction.

For each $i$, choose $q_i\ge0$ so that no such relation holds on
$\Lambda$ for $j\ge q_i$, and replace $a_i$ by
$X_{i,q_i}$, retaining the notation $a_i,X_{i,n},\A_n,T_i,\mu$.
The activity current $T_i$ is multiplied by $d^{q_i}$ and the measure
$\mu$ by $d^{\sum_i q_i}$. This preserves null sets and changes logarithmic
ball masses by an additive constant. Since $\mu$ gives zero mass to
pluripolar sets, for $\mu$-almost every parameter none of the resulting
orbits meets the critical set.

Write $\ell_\lambda(z):=\log|f_\lambda'(z)|_{\rm sph}$, so that
$L(\lambda)=\int\ell_\lambda\,dm_\lambda$ by \eqref{eq:lyapunovfunction}.
Recall that $L$ is locally H\"older continuous on $\Lambda$.
By the chain rule, we have
\[
 S_{i,n}(\lambda):=\log\|D_z f_\lambda^n(a_i(\lambda))\|
 =\sum_{j=0}^{n-1}\ell_\lambda(X_{i,j}(\lambda)).
\]
To study these sums using Proposition \ref{prop:transfer}, we will
approximate $\ell_\lambda$ by Lipschitz functions. For every $u\ge0$, set
\[
 \ell_\lambda^{(u)}:=\max(\ell_\lambda,-u)
 \quad\text{and}\quad L^{(u)}(\lambda):=\int_{\PP^1}\ell_\lambda^{(u)}\,dm_\lambda.
\]
We also set $g_\lambda^{(u)}:=\ell_\lambda^{(u)}-L^{(u)}(\lambda)$ and
$g_\lambda:=\ell_\lambda-L(\lambda)$.

Fix a coordinate ball $V\Subset U$. We first recall some standard estimates.
By Lemma \ref{lem:greenapprox}, the measures $m_\lambda$ have local
potentials with uniformly bounded $C^\gamma$ norms on fixed fiber
charts. For $\lambda\in\overline V$, the functions $\ell_\lambda$ form
a compact family in $L^1(\omega)$ with a common lower bound for
$\ddc_z\ell_\lambda$, since they are locally logarithms of holomorphic
derivatives plus uniformly smooth terms. The classical Skoda-type estimates
\cite[Theorems A.22 and A.34]{DS10b}, in their uniform form (see for instance the proof
of Theorem 1.1 in \cite{DNS10}), therefore give constants
$a,C>0$ such that, for every $\lambda\in V$ and $u\ge0$, we have
\begin{equation}
\label{eq:tail}
 m_\lambda\{\ell_\lambda<-u\}\le Ce^{-au}.
\end{equation}
For every $1\le p<\infty$, integrating \eqref{eq:tail} gives
$\int|\ell_\lambda-\ell_\lambda^{(u)}|^p\,dm_\lambda\le C_pe^{-au}$.
Since $|L-L^{(u)}|\le\|\ell_\lambda-\ell_\lambda^{(u)}\|_{L^1(m_\lambda)}$,
there exist $a_p,C_p>0$ such that, for every $\lambda\in V$ and $u\ge0$, we have
\begin{equation}
\label{eq:trunc}
 \|\ell_\lambda-\ell_\lambda^{(u)}\|_{L^p(m_\lambda)}
 +\|g_\lambda-g_\lambda^{(u)}\|_{L^p(m_\lambda)}\le C_p e^{-a_pu}.
\end{equation}
In particular, $\|g_\lambda\|_{L^p(m_\lambda)}$ is uniformly bounded on $V$.
Since $|f_\lambda'|_{\rm sph}$ is Lipschitz on $V\times\PP^1$, we have
$\|\ell^{(u)}\|_{\rm Lip}\le Ce^u$. Applying Lemma \ref{lem:holdermean}
to $(\lambda,y)\mapsto\ell_\lambda^{(u)}(y_i)$, we obtain
$\|L^{(u)}\|_{C^{\gamma/2}(V)}\le Ce^u$ and hence
\begin{equation}\label{eq:trunc-holder}
 \|g^{(u)}\|_{C^{\gamma/2}(V\times\PP^1)}\le Ce^u.
\end{equation}

We now use Proposition \ref{prop:transfer} to control returns of the
marked orbits to the critical set.
\begin{lemma}\label{lem:tails}
For every compact set $K\Subset U$ there exists a constant $B>0$ such that, for
$\mu$-almost every $\lambda\in K$,
\begin{equation}
\label{eq:rec}
 |f_\lambda'(X_{i,j}(\lambda))|_{\rm sph}\ge(j+2)^{-B}
 \quad\text{for all $i$ and all sufficiently large $j$.}
\end{equation}
\end{lemma}

\begin{proof}
By a finite covering we may assume $K\Subset V\Subset U$ with $V$ a
coordinate ball. Fix $i$ and choose a non-negative function $\chi\in C_c^\infty(V)$
equal to one on $K$ and a Lipschitz function
$\rho\colon[0,\infty)\to[0,1]$ equal to one on $[0,1]$ and zero on
$[2,\infty)$. For every $u\ge0$, the function
$\phi_u(\lambda,y):=\rho(e^u|f_\lambda'(y_i)|_{\rm sph})$ satisfies
$\|\phi_u\|_{\rm Lip}\le Ce^u$ on $V\times Y$ and
$0\le\pi_\lambda\phi_u\le Ce^{-au}$ by \eqref{eq:tail}.
Applying Proposition \ref{prop:transfer} on $V$ with $p=0$, $s=1$,
$\Psi=\chi$ and $\phi_1=\phi_u$ at time $j\ge1$, we obtain
\[
 \begin{aligned}
 \mu\{\lambda\in K:\ell_\lambda(X_{i,j})<-u\}
 &\le\int\chi(\lambda)\cdot\phi_u(\lambda,\A_j(\lambda))\,d\mu(\lambda)\\
 &\le\int\chi\cdot(\pi_\lambda\phi_u)\,d\mu+Ce^{-cj+u}
 \le C(e^{-au}+e^{-cj+u}).
 \end{aligned}
\]
Taking $u=B\log(j+2)$ with $aB>1$, both terms are summable in $j$.
The Borel--Cantelli lemma gives \eqref{eq:rec} for every $i$.
\end{proof}

The following lemma establishes part (a) of Theorem \ref{th:typical}.

\begin{lemma}\label{lem:lln}
For $\mu$-almost every $\lambda\in U$, as $N\to\infty$, we have
\[
 \frac1N\sum_{j=0}^{N-1}\delta_{\A_j(\lambda)}\to \pi_\lambda
 \quad\text{and}\quad \frac{S_{i,N}(\lambda)}N\to  L(\lambda),
 \quad 1\le i\le k.
\]
\end{lemma}

The first assertion also holds for the marked points before the replacement
at the beginning of this subsection. Indeed, the proof of joint
equidistribution does not require the orbits to avoid the critical set,
and the replacement preserves the null sets of $\mu$.

\begin{proof}
Since $U$ can be covered by countably many relatively compact coordinate balls, it suffices to prove the lemma for the probability measure
$\chi\mu$, where $\chi\in C_c^\infty(V)$ is non-negative, $\int\chi\,d\mu=1$,
and $V\Subset U$ is a coordinate ball. We denote by $\E$ the corresponding
expectation.

\step{Step 1. Joint equidistribution.}
We prove that, for $\mu$-almost every $\lambda$ and every continuous function
$\psi$ on $Y$, we have
\begin{equation}\label{eq:joint-equidistribution}
 \lim_{N\to\infty}\frac1N\sum_{j=0}^{N-1}\psi(\A_j(\lambda))
 =\int_Y\psi\,d\pi_\lambda.
\end{equation}
For any real-valued function $\phi\in C^\eta(V\times Y)$ satisfying
$\pi_\lambda\phi=0$ for every $\lambda\in V$, set
$Z_j(\lambda):=\phi(\lambda,\A_j(\lambda))$.
Applying Proposition \ref{prop:transfer} on $V$ with $p=s=1$,
$\Psi=\chi\cdot\phi$ at time $j$ and $\phi_1=\phi$ at time $h>j$, we obtain
\begin{equation}\label{eq:two}
 |\E(Z_j Z_h)|=\left|\int\chi(\lambda)\cdot\phi(\lambda,\A_j(\lambda))
 \cdot\phi(\lambda,\A_h(\lambda))\,d\mu(\lambda)\right|
 \le C e^{-c(h-j)}\|\phi\|_{C^\eta(V\times Y)}^2.
\end{equation}

For a smooth real-valued function $\psi$ on $Y$, set
$\phi(\lambda,y):=\psi(y)-\pi_\lambda\psi$. By Lemma
\ref{lem:holdermean}, $\phi$ is $C^{\gamma/2}$. By \eqref{eq:two}, we have
\[
 \E\Big|\sum_{j=0}^{N-1}Z_j\Big|^2
 \le N\|\phi\|_\infty^2+2C\|\phi\|_{C^{\gamma/2}}^2
 \sum_{0\le j<h<N}e^{-c(h-j)}\le C_\psi N.
\]
By Chebyshev's inequality and the Borel--Cantelli lemma,
$N^{-1}\sum_{j=0}^{N-1}Z_j$ tends to zero almost surely along the subsequence
$N=l^2$.
Since the $Z_j$ are uniformly bounded and $(l+1)^2/l^2\to1$,
the convergence holds along all integers. Taking a countable dense
set of smooth functions in $C(Y)$, we obtain \eqref{eq:joint-equidistribution}
simultaneously for all continuous functions $\psi$ on $Y$.

\step{Step 2. Second moments of the truncated sums.}
Fix $i$ and take $B$ as in \eqref{eq:rec} for $K=\supp\chi$.
Choose $B'>B$, set $u_N:=B'\log(N+2)$, and define
$Z_{j,N}(\lambda):=g_\lambda^{(u_N)}(X_{i,j}(\lambda))$.
Set $\phi_N(\lambda,y):=g_\lambda^{(u_N)}(y_i)$, so that
$\pi_\lambda\phi_N=0$ for every $\lambda\in V$.
By \eqref{eq:trunc-holder} and since the functions $\ell_\lambda$ are
uniformly bounded above, we have
\[
 \|\phi_N\|_{C^{\gamma/2}(V\times Y)}\le Ce^{u_N}
 \qquad\text{and}\qquad \|\phi_N\|_\infty\le C(1+u_N).
\]
By \eqref{eq:two}, for $h>j$ we have
\[
 |\E(Z_{j,N}Z_{h,N})|\le C e^{-c(h-j)}(N+2)^{C B'}.
\]
Choose $D>0$ large enough that $cD>CB'+3$. For
$h-j\ge D\log(N+2)$ the last bound is at most $C(N+2)^{-3}$.
There are at most $CN\log(N+2)$ pairs with $|h-j|<D\log(N+2)$,
including the diagonal. For each such pair, we have
$|Z_{j,N}Z_{h,N}|\le C\log^2(N+2)$. Consequently, we obtain
\[
 \E\Big|\sum_{j<N} Z_{j,N}\Big|^2
 =\sum_{0\le j,h<N}\E(Z_{j,N}Z_{h,N})\le CN\log^3(N+2).
\]
Since $\sum_{l\ge1}l^{-2}\log^3(l+2)<\infty$, Chebyshev's inequality
and the Borel--Cantelli lemma give
\[
\frac1N\sum_{j=0}^{N-1}Z_{j,N}\to 0
 \quad\text{almost surely along the subsequence $N=l^2$.}
\]

\step{Step 3. Conclusion.}
By \eqref{eq:rec}, for almost every parameter there is $j_0$ such
that $\ell_\lambda(X_{i,j})\ge-B\log(j+2)\ge-u_N$ for $j_0\le j<N$.
Since the orbit avoids the critical set, all the first $j_0$
logarithms are finite. Thus for all sufficiently large $N$ we have
$\ell_\lambda(X_{i,j})=\ell_\lambda^{(u_N)}(X_{i,j})$ for every $j<N$.
It follows that
\[
 \frac{S_{i,N}}N-L(\lambda)
 =\frac1N\sum_{j<N}Z_{j,N}+L^{(u_N)}(\lambda)-L(\lambda).
\]
The difference $L^{(u_N)}-L$ tends to zero uniformly on $V$ by
\eqref{eq:trunc}.
Hence $S_{i,N}/N\to L(\lambda)$ along the squares. To obtain the full
limit, choose $C_0$ such that $\ell_\lambda\le C_0$ on $V\times\PP^1$.
The sequence $NC_0-S_{i,N}$ is non-decreasing. For $l^2\le N\le(l+1)^2$, we obtain
\[
 \frac{l^2 C_0-S_{i,l^2}}{(l+1)^2}\le C_0-\frac{S_{i,N}}N
 \le\frac{(l+1)^2 C_0-S_{i,(l+1)^2}}{l^2}.
\]
Both bounds tend to $C_0-L(\lambda)$, which completes the proof.
\end{proof}

\subsection{A lower bound for the least singular value}
We now study the parameter derivative
$D_\lambda\A_n\colon T_\lambda\Lambda\to T_{\A_n(\lambda)}Y$.
Denote its singular values relative to $\beta$ and $\omega_Y$ by
$s_1\ge\cdots\ge s_k\ge0$. Since $m\ge k$, we have
\begin{equation}\label{eq:least-singular}
 s_k=\min_{\substack{w\in T_{\A_n(\lambda)}Y\\\|w\|=1}}\|(D_\lambda\A_n)^*w\|.
\end{equation}
In particular, $s_k>0$ if and only if $D_\lambda\A_n$
is surjective.

\begin{proposition}
\label{prop:rank}
For every compact set $K\Subset U$, there exist constants $C,\alpha>0$ such that,
for every integer $n\ge1$ and every $1\le q\le d^n$, we have
\begin{equation}\label{eq:ranktail}
 \mu\{\lambda\in K:s_k(D_\lambda\A_n)^2\le q\}\le C(q/d^n)^\alpha.
\end{equation}
In particular, there exists a constant $B_K>0$ such that
$s_k(D_\lambda\A_n)\ge d^{n/2}n^{-B_K}$ for all sufficiently large $n$
at $\mu$-almost every $\lambda\in K$.
\end{proposition}

The proof uses the regularization of activity currents as in Section
\ref{sec:singletime}. Here the test function depends on the derivative of
$\A_n$ rather than on its values, so we first need to estimate the
$\ddc$ of this test function. The mixed volume estimate of Lemma
\ref{lem:mixed} then gives the scale $d^{n/2}$ in the proposition.

\begin{proof}
By a finite covering we may assume that $K\Subset V\Subset U$ for a
coordinate ball $V$. We write $s_i$ for $s_i(D_\lambda\A_n)$.

\step{Step 1. A smooth test function for small singular values.}
Since $s_k$ need not be smooth, we use the functions
\[
 H_{q,n}:=\log\det\nolimits_\beta(\beta+q^{-1}\A_n^*\omega_Y)
 \quad\text{and}\quad b_{q,n}:=k\log2+H_{2q,n}-H_{q,n},
\]
where $\beta$ is the Euclidean K\"ahler form on $U$ and
$\det_\beta(\theta):=\theta^m/\beta^m$.
The eigenvalues of $\A_n^*\omega_Y$ relative to $\beta$ are
$s_1^2,\ldots,s_k^2$ and $m-k$ zeros. Thus
\[
 b_{q,n}=\sum_{i=1}^k\log\left(1+\frac{q}{q+s_i^2}\right).
\]
In particular, for $q\ge1$, we have
\begin{equation}\label{eq:test}
 \log(3/2)\,\mathbf 1_{\{s_k^2\le q\}}\le b_{q,n}
 \le \min\left(k\log2,\frac{kq}{1+s_k^2}\right).
\end{equation}

\step{Step 2. Estimates for the derivatives of the test function.}
Set $b:=b_{q,n}$ and fix a non-negative function $\chi\in C_c^\infty(V)$
with $\chi=1$ on $K$. For every integer $r\ge0$, let $M$ be the wedge
product of $k-1$ factors chosen from $T_i,T_{i,n+r}$ and of $\beta^{m-k}$.
We prove that
\begin{equation}\label{eq:testcost}
 \|\ddc(\chi b)\wedge M\|_{\rm TV}\le C_\chi d^n,
\end{equation}
where $\|\cdot\|_{\rm TV}$ denotes the total variation norm of a signed
measure on $V$. The constant is independent of $n,q,r$ and the choice of $M$.

\medskip
\noindent {\bf Claim}. We have $\ddc H_{q,n}\ge-4\A_n^*\omega_Y$.

\begin{proof}[Proof of the Claim]
We work locally near a parameter $\lambda_0$, choosing Euclidean orthonormal coordinates on the base and affine coordinates on the factors of $Y$, induced by Fubini--Study isometries, in which the marked positions $X_{i,n}(\lambda_0)$ are finite. We write $w_i:=X_{i,n}$ in these coordinates. By the Cauchy--Binet formula,
$e^{H_{q,n}}$ is a sum over row and column sets $I,J$ of equal
size (including the empty sets) of terms of the form
\[
 (c/q)^{|I|}|\det D_J w_I|^2\prod_{i\in I}(1+|w_i|^2)^{-2},
\]
where $c>0$ depends only on the metric normalization. Multiplying
by $\prod_i(1+|w_i|^2)^2$ gives a sum of squared moduli of
holomorphic functions, since each factor $(1+|w_i|^2)^2$ is itself
such a sum. Consequently, the function $H_{q,n}+2\sum_i\log(1+|w_i|^2)$ is
plurisubharmonic. Since $\ddc\log(1+|w_i|^2)=2X_{i,n}^*\omega$,
we obtain the desired inequality.
\end{proof}

Set
\[
 R:=\ddc(H_{q,n}+H_{2q,n})+8\A_n^*\omega_Y.
\]
By the Claim, the form $R$ is positive closed and satisfies $-R\le\ddc b\le R$.
Fix a non-negative $\xi\in C_c^\infty(V)$ with $\xi=1$ on a neighborhood
of $\supp\chi$. On $V$ the chain rule gives $\|D_\lambda\A_n\|\le Ce^{Cn}$,
so $0\le H_{q,n}\le C(n+1)$ for every $q\ge1$.
Since $M$ is closed, integration by parts gives
\[
 \int\xi R\wedge M=\int(H_{q,n}+H_{2q,n})\ddc\xi\wedge M
 +8\int\xi\A_n^*\omega_Y\wedge M\le C_\chi d^n,
\]
where we used $\A_n^*\omega_Y\le\Omega_n$ and Lemma \ref{lem:mixed}.
Applying the identity $\ddc(b^2)=2b\ddc b+2db\wedge d^cb$, we also obtain
\[
 2\int\xi\,db\wedge d^cb\wedge M
 =\int b^2\ddc\xi\wedge M-2\int\xi b\,\ddc b\wedge M\le C_\chi d^n,
\]
by \eqref{eq:test} and the bound on $\int\xi R\wedge M$.

We have
\[
 \ddc(\chi b)=b\ddc\chi+\chi\ddc b+d\chi\wedge d^cb+db\wedge d^c\chi.
\]
By \eqref{eq:test}, the inequalities $-R\le\ddc b\le R$ and Lemma
\ref{lem:mixed}, we have
\[
 \|b\ddc\chi\wedge M\|_{\rm TV}\le C_\chi
 \qquad\text{and}\qquad
 \|\chi\ddc b\wedge M\|_{\rm TV}\le \|\chi\|_\infty\int\xi R\wedge M\le C_\chi d^n.
\]
By the positivity of $M$ and the Cauchy--Schwarz inequality, we also have
\[
 \|(d\chi\wedge d^cb+db\wedge d^c\chi)\wedge M\|_{\rm TV}
 \le 2\left(\int d\chi\wedge d^c\chi\wedge M\right)^{1/2}
 \left(\int\xi\,db\wedge d^cb\wedge M\right)^{1/2}
 \le C_\chi d^{n/2}.
\]
Here the first integral is bounded by Lemma \ref{lem:mixed}.
The integrations by parts involve smooth functions and closed
currents, and the Cauchy--Schwarz inequality applies to the positive
Hermitian form on $(1,0)$-forms induced by the positive $(m-1,m-1)$-current
$M$. This proves \eqref{eq:testcost}.

\step{Step 3. Regularization at time $n+r$.}
We prove that, for some constants $C,C_1>0$ independent of $n,q,r$,
for every integer $r\ge0$, we have
\begin{equation}\label{eq:rankregularization}
 \mu\{\lambda\in K:s_k^2\le q\}\le C(d^{-r}+e^{C_1r}qd^{-n}).
\end{equation}
Set $h_i:=d^{-n}(G_r-G)(\lambda,X_{i,n})$. By \eqref{eq:potential} and
Lemma \ref{lem:greenapprox}, we have $T_{i,n+r}-T_i=\ddc h_i$ and
$\|h_i\|_\infty\le Cd^{-n-r}$ on $V$. Hence
\[
 \int\chi b\,d\mu_{n+r}-\int\chi b\,d\mu
 =\sum_{i=1}^k\int\chi b\,\ddc h_i\wedge M_i,
 \quad\text{where}\quad
 M_i:=\bigwedge_{j<i}T_{j,n+r}\wedge\bigwedge_{j>i}T_j\wedge\beta^{m-k}.
\]
Integrating by parts and using \eqref{eq:testcost}, we obtain
\begin{equation}\label{eq:rank-reg-error}
 \left|\int\chi b\,d\mu_{n+r}-\int\chi b\,d\mu\right|
 \le Cd^{-n-r}\sum_{i=1}^k\|\ddc(\chi b)\wedge M_i\|_{\rm TV}\le Cd^{-r}.
\end{equation}
Recall that $U_{i,r}$ is the pullback of
$U_r:=d^{-r}(f^r)^*\operatorname{pr}_2^*\omega$ by the map
$(\lambda,y)\mapsto(\lambda,y_i)$. By Lemma \ref{lem:greenapprox}, we have
\[
 T_{i,n+r}=d^{-n}j_n^*U_{i,r}\le Ce^{Cr}d^{-n}\Omega_n.
\] Since $\chi b\ge0$, we have
\[
 \int\chi b\,d\mu_{n+r}\le Ce^{Cr}d^{-kn}\int\chi b\,\Omega_n^k\wedge\beta^{m-k}.
\]
The eigenvalues of $\Omega_n$ relative to $\beta$ are
$1+s_1^2,\ldots,1+s_k^2$ and $m-k$ copies of $1$. Thus, up to
constants depending only on the dimensions, the density of
$\Omega_n^k\wedge\beta^{m-k}$ relative to $\beta^m$ is at most
$\prod_{i=1}^k(1+s_i^2)$, whereas the density of
$\Omega_n^{k-1}\wedge\beta^{m-k+1}$ is at least
$\prod_{i=1}^{k-1}(1+s_i^2)$. The upper bound in \eqref{eq:test} gives
\[
 b\,\Omega_n^k\wedge\beta^{m-k}\le Cq\,\Omega_n^{k-1}\wedge\beta^{m-k+1}.
\]
By Lemma \ref{lem:mixed}, for some constant $C_1>0$, we have
\begin{equation}\label{eq:rank-reg-smooth}
 \int\chi b\,d\mu_{n+r}\le Ce^{C_1r}qd^{-kn}
 \int\chi\,\Omega_n^{k-1}\wedge\beta^{m-k+1}\le Ce^{C_1r}qd^{-n}.
\end{equation}
Combining \eqref{eq:rank-reg-error} and \eqref{eq:rank-reg-smooth} with
the lower bound in \eqref{eq:test}, we obtain
\[
 \mu\{\lambda\in K:s_k^2\le q\}\le\frac{1}{\log(3/2)}\int\chi b\,d\mu
 \le C(d^{-r}+e^{C_1r}qd^{-n}).
\]
This proves \eqref{eq:rankregularization}.

\step{Step 4. Choice of scale and conclusion.}
For $1\le q\le d^n$, set
$r:=\lfloor\log(d^n/q)/(C_1+\log d)\rfloor$ and
$\alpha:=\log d/(C_1+\log d)$. Then $d^{-r}\le d(q/d^n)^\alpha$
and $e^{C_1r}qd^{-n}\le(q/d^n)^\alpha$. By \eqref{eq:rankregularization},
we obtain \eqref{eq:ranktail}.
Choose $B_K>0$ with $2B_K\alpha>1$. For all sufficiently large $n$,
$q=d^nn^{-2B_K}$ belongs to $[1,d^n]$. By \eqref{eq:ranktail}, we have
\[
 \mu\{\lambda\in K:s_k^2\le d^nn^{-2B_K}\}\le Cn^{-2B_K\alpha}.
\]
The second assertion follows from the Borel--Cantelli lemma.
\end{proof}

\subsection{\texorpdfstring{Proof of Theorem \ref*{th:typical}~\textnormal{(b)}}{Proof of Theorem 1.2 (b)}}\label{sec:rank}
Part~\textup{(a)} of Theorem \ref{th:typical} has already been established in
Lemma \ref{lem:lln}. We now prove part~\textup{(b)}, using Proposition
\ref{prop:rank}.

\begin{proof}
For $\mu$-almost every $\lambda\in U$, Lemma \ref{lem:lln} and
Proposition \ref{prop:rank} hold (the latter on a compact neighborhood
of $\lambda$) and none of the marked orbits meets the critical set.
Fix such a parameter and write $L=L(\lambda)$.

\step{Step 1. Convergence of the normalized derivatives.}
We use a standard chain rule argument, see \cite[Theorem 1]{Lev14}
and \cite[Lemma 4.4]{AGMV19} for critical orbits.
For every $i$ and $n$, the dynamical derivative
$P_{i,n}:=D_z f_\lambda^n(a_i(\lambda))$ is an isomorphism from
$T_{a_i(\lambda)}\PP^1$ to $T_{X_{i,n}(\lambda)}\PP^1$.
Denote by $V_{i,n}$ the linear map
\[
 V_{i,n}:=P_{i,n}^{-1}\circ D_\lambda X_{i,n}\colon T_\lambda\Lambda\to T_{a_i(\lambda)}\PP^1.
\]
Note that the target space does not depend on $n$.
We prove that $V_{i,n}$ converges to a linear map $V_i$ and that
\begin{equation}\label{eq:normalized-derivative-rate}
 \|V_{i,n}-V_i\|\le e^{-nL+o(n)}.
\end{equation}
Differentiating $X_{i,n+1}(\lambda)=f_\lambda(X_{i,n}(\lambda))$
with respect to $\lambda$ and using
$P_{i,n+1}=D_z f_\lambda(X_{i,n})\circ P_{i,n}$, we obtain
\[
 V_{i,n+1}-V_{i,n}=P_{i,n+1}^{-1}\circ(\partial_\lambda f_\lambda)(X_{i,n})
 \qquad\text{and}\qquad V_{i,0}=D_\lambda a_i.
\]
Here $\partial_\lambda f_\lambda$ denotes the derivative with the
fiber variable fixed. Its operator norm is bounded on $\PP^1$.
Since $P_{i,n}$ is an isomorphism between Hermitian complex lines, we have
$\|P_{i,n}^{-1}\|=e^{-S_{i,n}}=e^{-nL+o(n)}$ by Lemma \ref{lem:lln}.
Since $L\ge\frac12\log d>0$, the increments of $V_{i,n}$ are absolutely
summable. Thus $V_i:=\lim_n V_{i,n}$ exists, and for every $0<\epsilon<L$,
we have
\[
 \|V_{i,n}-V_i\|\le C_{\lambda,\epsilon}\sum_{j\ge n}e^{-(j+1)(L-\epsilon)}
 \le C'_{\lambda,\epsilon}e^{-n(L-\epsilon)}.
\]
This proves \eqref{eq:normalized-derivative-rate}.

\step{Step 2. The rank of the limit.}
Set $V_n:=(V_{i,n})_{i=1}^k$, $V:=(V_i)_{i=1}^k$ and
$P_n:=\bigoplus_i P_{i,n}$. Since $D_\lambda\A_n=P_n\circ V_n$,
Lemma \ref{lem:lln} and \eqref{eq:normalized-derivative-rate} give
\[
 \|D_\lambda\A_n-P_n\circ V\|
 \le\left(\max_i e^{S_{i,n}}\right)\|V_n-V\|
 \le e^{nL+o(n)}e^{-nL+o(n)}=e^{o(n)}.
\]
If $\operatorname{rank}V<k$, take a unit vector $w_n\in T_{\A_n(\lambda)}Y$
which is orthogonal to the image of $P_n\circ V$. By the definition \eqref{eq:least-singular}
of the least singular value, we have
\[
 s_k(D_\lambda\A_n)\le\|(D_\lambda\A_n-P_n\circ V)^*w_n\|\le e^{o(n)}.
\]
This contradicts the lower bound in Proposition \ref{prop:rank}.
Hence, we have $\operatorname{rank}V=k$.

\step{Step 3. Growth of the singular values.}
Since $V_n\to V$ and $V$ has rank $k$, the singular values of $V_n$
are bounded above and bounded away from zero for all sufficiently large $n$.
Using $D_\lambda\A_n=P_n\circ V_n$, we obtain
\[
 s_k(P_n)s_k(V_n)\le s_k(D_\lambda\A_n)
 \le s_1(D_\lambda\A_n)\le s_1(P_n)s_1(V_n).
\]
Combining this with the identities $s_k(P_n)=\min_i e^{S_{i,n}}$ and
$s_1(P_n)=\max_i e^{S_{i,n}}$ and with Lemma \ref{lem:lln}, we obtain, for every $i$,
\[
 \lim_{n\to\infty}\frac1n\log s_i(D_\lambda\A_n)=L(\lambda).
\]
This concludes the proof.
\end{proof}

The following consequence of Theorem \ref{th:typical}~\textup{(b)} will be used in
Section \ref{sec:balls}. For every tuple $\mathbf n=(n_1,\ldots,n_k)$ of
non-negative integers, set
$\A_{\mathbf n}:=(X_{1,n_1},\ldots,X_{k,n_k})$.

\begin{corollary}\label{cor:asynchronous}
For $\mu$-almost every $\lambda\in U$, there exist constants
$c_\lambda,C_\lambda>0$ and an integer $N_\lambda\ge0$ such that,
for every $\mathbf n=(n_1,\ldots,n_k)$ with $\min_i n_i\ge N_\lambda$,
we have
\[
 c_\lambda\min_i e^{S_{i,n_i}(\lambda)}\le s_k(D_\lambda\A_{\mathbf n})
 \le s_1(D_\lambda\A_{\mathbf n})\le C_\lambda\max_i e^{S_{i,n_i}(\lambda)}.
\]
\end{corollary}

\begin{proof}
Fix a parameter $\lambda$ for which the conclusions of Theorem
\ref{th:typical}~\textup{(b)} hold and none of the marked orbits meets the critical set.
Set $P_{\mathbf n}:=\bigoplus_i P_{i,n_i}$ and
$V_{\mathbf n}:=P_{\mathbf n}^{-1}\circ D_\lambda\A_{\mathbf n}$.
By Theorem \ref{th:typical}~\textup{(b)}, we have $V_{\mathbf n}\to V:=(V_i)_{i=1}^k$ as
$\min_i n_i\to\infty$ and $\operatorname{rank}V=k$. Thus $s_k(V_{\mathbf n})\ge c_\lambda>0$ and
$s_1(V_{\mathbf n})\le C_\lambda$ for all sufficiently large $\min_i n_i$.
By definition, we have
\[
 D_\lambda\A_{\mathbf n}=P_{\mathbf n}\circ V_{\mathbf n},\qquad
 s_k(P_{\mathbf n})=\min_i e^{S_{i,n_i}(\lambda)},\qquad\text{and}\qquad
 s_1(P_{\mathbf n})=\max_i e^{S_{i,n_i}(\lambda)}.
\]
From the inequalities
\[
 s_k(D_\lambda\A_{\mathbf n})\ge s_k(P_{\mathbf n})s_k(V_{\mathbf n})
 \qquad\text{and}\qquad
 s_1(D_\lambda\A_{\mathbf n})\le s_1(P_{\mathbf n})s_1(V_{\mathbf n}),
\]
we obtain the desired estimates.
\end{proof}

\section{Pointwise dimension and proofs of Theorems \ref*{th:mass}~\textnormal{(a)} and \ref*{th:moduli}}\label{sec:balls}
In this section, we express the mass of a parameter ball with respect to
the activity measure $\mu$ in terms of the first passage times of the logarithmic derivatives along the marked orbits. This gives the pointwise dimension
formula in Theorem \ref{th:mass}~(a) and will also be used to study the
fluctuations of ball masses in Section \ref{sec:fluctproof}.
We then prove Theorem \ref{th:moduli} and derive further consequences
in moduli space.

\subsection{First passage times and motion of marked points}
We continue to use the notation of Section \ref{sec:orbits}. Recall that
we write $S_{i,n}(\lambda)=\log\|D_z f_\lambda^n(a_i(\lambda))\|$ and that
$S_{i,n}(\lambda)/n\to L(\lambda)>0$ for $\mu$-almost every $\lambda$,
by Lemma \ref{lem:lln}. For every $\lambda\in U$ and $t>0$, set
\begin{equation}\label{eq:passage-times}
 \tau_i(t)=\tau_i(\lambda,t):=\min\{j\ge0:S_{i,j}(\lambda)\ge t\}
 \qquad\text{and}\qquad
 \boldsymbol\tau(t):=(\tau_1(t),\ldots,\tau_k(t)),
\end{equation}
with the convention that $\tau_i(t)=0$ if the threshold is never reached.
For $\mu$-almost every $\lambda$, we have
\begin{equation}\label{eq:times}
 \lim_{t\to\infty}\frac{\tau_i(t)}t=\frac1{L(\lambda)}
 \qquad\text{and}\qquad
 0\le S_{i,\tau_i(t)}(\lambda)-t\le C,
\end{equation}
where $C$ can be chosen uniformly on compact parameter sets. Indeed,
$S_{i,\tau_i(t)-1}(\lambda)<t$ and the functions $\ell_\lambda$ are
uniformly bounded above on such sets. The first equality then follows
from Lemma \ref{lem:lln} and the fact that $\tau_i(t)\to\infty$.

By Corollary \ref{cor:asynchronous} and \eqref{eq:times}, for
$\mu$-almost every $\lambda$, there exist constants $c_\lambda,C_\lambda>0$
such that, for every sufficiently large $t$, we have
\begin{equation}\label{eq:passage-singular}
 c_\lambda e^t\le s_k(D_\lambda\A_{\boldsymbol\tau(t)})
 \le s_1(D_\lambda\A_{\boldsymbol\tau(t)})\le C_\lambda e^t.
\end{equation}
Here the times $\tau_i(t)$ are fixed at $\lambda$ when differentiating
$\A_{\boldsymbol\tau(t)}$.

The following proposition gives a quantitative parameter-space
analogue of the mass estimates underlying the classical
Manning--Ma\~n\'e dimension formula
\cite{Mann84,Man88}.
The logarithmic error is essential for the study of fluctuations
in Section \ref{sec:fluctproof}.

\begin{proposition}
\label{prop:passage}
For $\mu$-almost every $\lambda\in U$, we have
\[
 -\log\mu(B(\lambda,e^{-t}))
 =2(m-k)t+(\log d)\sum_{i=1}^k\tau_i(t)+O_\lambda(\log t)
 \qquad\text{as }t\to\infty.
\]
\end{proposition}

We prove Proposition \ref{prop:passage} in Section \ref{sec:ballestimates}.
Our first step is to control the motion of each marked orbit up to
its first passage time, using expansion and slow recurrence to
the critical set.
For related phase--parameter estimates in the setting of
Collet--Eckmann rational maps, see \cite[\S4]{Asp24}.
Here we work with parameter balls of radius comparable to
$e^{-t}t^{-A}$, for a suitable constant $A>0$.

Fix a coordinate ball $V\Subset U$ and a compact set $K\Subset V$.
Let $B>0$ be the constant given by Lemma \ref{lem:tails} applied to $K$,
and fix $A>B+1$.
For every integer $N\ge1$, set
\[
 r_N:=e^{-(N+1)}(N+1)^{-A}\qquad\text{and}\qquad R_N:=e^{-N}.
\]
For $t>1$, we set $N_t:=\lfloor t\rfloor$ and simply write $N$ when no
confusion is possible. We have $r_N\asymp e^{-t}t^{-A}$ and
$r_N\le e^{-t}\le R_N$. The use of radii depending only on $N$
will allow us to compare ball masses simultaneously for all sufficiently large $t$.

\begin{lemma}\label{lem:motion}
For $\mu$-almost every $\lambda\in K$, there exists a constant $C_\lambda>0$
such that, for every sufficiently large $t$,
every $1\le i\le k$, every $|h|\le2r_N$ and every $0\le j\le\tau_i(t)$,
we have
\begin{equation}\label{eq:motion}
 \operatorname{dist}_{\rm sph}(X_{i,j}(\lambda+h),X_{i,j}(\lambda))
 \le C_\lambda |h|e^{S_{i,j}(\lambda)}.
\end{equation}
\end{lemma}

\begin{proof}
Fix a parameter $\lambda\in K$ for which the marked orbits avoid the
critical set and the conclusions of Lemmas \ref{lem:tails} and
\ref{lem:lln} hold. Fix $i$ and omit it from the notation for simplicity.
Set $\tau:=\tau_i(t)$ and, for $j\ge0$, set
\[
 u_j:=\operatorname{dist}_{\rm sph}(X_j(\lambda+h),X_j(\lambda)),\quad
 a'_j:=|f'_\lambda(X_j(\lambda))|_{\rm sph},\quad\text{and}\quad
 p_j:=e^{S_j(\lambda)}.
\]
We prove that $u_j/p_j\le C_\lambda|h|$ for every $0\le j\le\tau$.

The parameter derivatives of $f_\lambda$ and of $a_i$ are uniformly
bounded on $V\times\PP^1$ and $V$, respectively. Moreover,
$|f'_\lambda|_{\rm sph}$ is uniformly Lipschitz on $V\times\PP^1$.
Applying $f_\lambda$ to a shortest geodesic between
$X_j(\lambda+h)$ and $X_j(\lambda)$, we obtain
\[
 u_{j+1}\le a'_j u_j+C(u_j^2+|h|)
 \qquad\text{and}\qquad u_0\le C|h|.
\]
Since $p_{j+1}=a'_j p_j$, dividing the first inequality by $p_{j+1}$
and summing over $j$, we obtain, for every $l\le\tau$,
\begin{equation}\label{eq:motion-sum}
 \frac{u_l}{p_l}\le C|h|\left(1+\sum_{j<l}p_{j+1}^{-1}\right)
 +C\sum_{j<l}\left(\frac{u_j}{p_j}\right)^2\frac{p_j}{a'_j}.
\end{equation}
By Lemma \ref{lem:lln}, $\lim_{j\to\infty}j^{-1}\log p_j=L(\lambda)>0$,
so $\sum_{j\ge0}p_{j+1}^{-1}<\infty$. By the definition of $\tau$,
we have $p_j<e^t$ for $j<\tau$. Since none of the orbit points is critical,
\eqref{eq:rec} gives $(a'_j)^{-1}\le C_\lambda(j+2)^B$ for every $j\ge0$.
Using also \eqref{eq:times}, we obtain
\[
 \sum_{j<\tau}\frac{p_j}{a'_j}\le C_\lambda e^t(\tau+2)^{B+1}
 \le C_\lambda e^t t^{B+1}.
\]

Choose $M>0$ larger than twice the constant bounding
$C(1+\sum_{j\ge0}p_{j+1}^{-1})$. Assume that $u_j/p_j\le M|h|$
for every $j<l\le\tau$. By \eqref{eq:motion-sum}, we have
\[
 \frac{u_l}{p_l}\le \frac M2|h|+C_\lambda M^2|h|^2 e^t t^{B+1}
 \le M|h|
\]
for every sufficiently large $t$, since $|h|e^tt^{B+1}=O(t^{B+1-A})\to0$
uniformly for $|h|\le2r_N$. As $p_0=1$, the desired estimate follows
by induction, increasing $M$ if necessary to account for $u_0$.
\end{proof}

\subsection{The mass of a parameter ball and proof of Theorem \ref*{th:mass}~(a)}\label{sec:ballestimates}
For a tuple $\mathbf n=(n_1,\ldots,n_k)$ of non-negative integers, write
$|\mathbf n|:=\sum_i n_i$ and set
\[
 \nu_{\mathbf n}:=d^{-|\mathbf n|}\A_{\mathbf n}^*v\wedge\beta^{m-k}
 =T_{1,n_1}\wedge\cdots\wedge T_{k,n_k}\wedge\beta^{m-k}.
\]
With $N=\lfloor t\rfloor$ as above, we will estimate $\mu(B(\lambda,r_N))$ from above using bounded
potentials and $\nu_{\boldsymbol\tau(t)}(B(\lambda,r_N))$ from below
using \eqref{eq:passage-singular}. To compare the two measures and
pass from radius $r_N$ to radius $e^{-t}$, we use the following
covering estimate.

\begin{lemma}\label{lem:ratio}
Let $\mu$ be a locally finite positive measure on $U$, let $K\Subset U$
be a compact set and let $K'\Subset U$ be a compact neighborhood of $K$.
Let $0<r_N\le R_N\to0$. For every $N\ge1$, let
$(\zeta_{N,j})_{j\in I_N}$ be a finite family of locally finite positive
measures on $U$. Assume that $\#I_N=O(N^q)$ for some $q\ge0$ and
$\sup_{N,j}\zeta_{N,j}(K')<\infty$. Then, for $\mu$-almost every $x\in K$,
for every sufficiently large $N$ and every $j\in I_N$, we have
\begin{equation}\label{eq:ratio-as}
 \zeta_{N,j}(B(x,R_N))\le N^{q+2}(R_N/r_N)^{2m}\mu(B(x,r_N)).
\end{equation}
\end{lemma}

\begin{proof}
We first prove that there exists a constant $C_m>0$ such that, for every
locally finite positive measure $\zeta$ on $U$ and every $0<r\le R$ with
$R$ sufficiently small, we have
\begin{equation}\label{eq:ratio-integral}
 \int_K\frac{\zeta(B(x,R))}{\mu(B(x,r))}\,d\mu(x)
 \le C_m(R/r)^{2m}\zeta(K').
\end{equation}
The ratio is set to zero outside $\supp\mu$.
For $R$ sufficiently small, $B(x,R)\subset K'$ for every $x\in K$.
By Fubini's theorem, we have
\[
 \int_K\frac{\zeta(B(x,R))}{\mu(B(x,r))}\,d\mu(x)
 =\int_{K'}\left(\int_{K\cap B(y,R)\cap\supp\mu}
 \frac{d\mu(x)}{\mu(B(x,r))}\right)d\zeta(y).
\]
Partition $K\cap B(y,R)\cap\supp\mu$ into at most $C_m(R/r)^{2m}$
Borel sets $E$ of diameter less than $r$. Since $E\subset B(x,r)$
for every $x\in E$, we have $\int_E\mu(B(x,r))^{-1}\,d\mu(x)\le1$.
This proves \eqref{eq:ratio-integral}.

By \eqref{eq:ratio-integral} and the Markov inequality, for every
$j\in I_N$ we have
\[
 \mu\left\{x\in K:\frac{\zeta_{N,j}(B(x,R_N))}{\mu(B(x,r_N))}
 >N^{q+2}(R_N/r_N)^{2m}\right\}\le C N^{-q-2}.
\]
Since $\#I_N=O(N^q)$, the measure of the union of these sets over
$j\in I_N$ is at most $CN^{-2}$. The assertion follows from
the Borel--Cantelli lemma.
\end{proof}

\begin{proof}[Proof of Proposition \ref{prop:passage}]
It suffices to prove the assertion on every compact set $K\Subset V$.
Fix a parameter $\lambda\in K$ for which \eqref{eq:times},
\eqref{eq:passage-singular} and the conclusion of Lemma \ref{lem:motion}
hold. For $t>1$, set $B_N:=B(\lambda,r_N)$ and
$\boldsymbol\tau:=\boldsymbol\tau(\lambda,t)$. We keep the times
$\tau_i$ fixed when varying the parameter in $2B_N:=B(\lambda,2r_N)$.

\step{Step 1. Upper bound for $\mu(B_N)$.}
We prove that, for every sufficiently large $t$, we have
\begin{equation}\label{eq:upper}
 \mu(B_N)\le C d^{-|\boldsymbol\tau|}r_N^{2(m-k)}.
\end{equation}
By \eqref{eq:motion} and \eqref{eq:times}, each $X_{i,\tau_i}$ maps
$2B_N$ into a spherical disk of radius $C_\lambda r_Ne^t$ centered at
$X_{i,\tau_i}(\lambda)$. Since $r_Ne^t\to0$, we may choose a spherical
isometry sending $X_{i,\tau_i}(\lambda)$ to zero and denote by $w_i$
the affine coordinate of $X_{i,\tau_i}$ after this change of coordinates.
We have $|w_i|\le1$ on $2B_N$ for all sufficiently large $t$.

Recall from \eqref{eq:potential} that $d^{\tau_i}T_i$ is the pullback of
the Green current by $z\mapsto(z,X_{i,\tau_i}(z))$. In particular,
$d^{\tau_i}T_i=\ddc u_i$ on $2B_N$, where
\[
 u_i(z):=\tfrac12\log(1+|w_i(z)|^2)+G(z,X_{i,\tau_i}(z)).
\]
Since $G$ is bounded on $V\times\PP^1$, the plurisubharmonic functions
$u_i$ have uniformly bounded sup-norms on $2B_N$. Set
$\widetilde u_i(x):=u_i(\lambda+r_N x)$. By the change of variables
$z=\lambda+r_Nx$ and the Chern--Levine--Nirenberg inequalities on the
balls of radii one and two, we have
\[
 \mu(B_N)=d^{-|\boldsymbol\tau|}r_N^{2(m-k)}
 \int_{B(0,1)}\ddc\widetilde u_1\wedge\cdots\wedge
 \ddc\widetilde u_k\wedge\beta^{m-k}
 \le C d^{-|\boldsymbol\tau|}r_N^{2(m-k)}.
\]
This proves \eqref{eq:upper}.

\step{Step 2. Lower bound for $\nu_{\boldsymbol\tau}(B_N)$.}
We prove that, for every sufficiently large $t$, we have
\begin{equation}\label{eq:lower}
 \nu_{\boldsymbol\tau}(B_N)
 \ge c_\lambda d^{-|\boldsymbol\tau|}e^{2kt}r_N^{2m}.
\end{equation}
Set $w:=(w_1,\ldots,w_k)$. In $\beta$-orthonormal coordinates, let
$D_Iw$ denote the $k\times k$ minor of $Dw$ with columns indexed by
$I\subset\{1,\ldots,m\}$, where $\#I=k$. Set
\[
 J(w):=\sum_{|I|=k}|\det D_Iw|^2=\det(Dw\,Dw^*).
\]
The density of $d^{|\boldsymbol\tau|}\nu_{\boldsymbol\tau}$ with respect
to $\beta^m$ is $c_{m,k}J(w)\prod_i(1+|w_i|^2)^{-2}$, where
$c_{m,k}>0$ is a constant. Since $|w_i|\le1$ on $B_N$, we have
\[
 \nu_{\boldsymbol\tau}(B_N)\ge c\,d^{-|\boldsymbol\tau|}
 \int_{B_N}J(w)\,\beta^m.
\]
At $\lambda$ the spherical coordinates and the Euclidean coordinates
of the target are uniformly comparable, so by \eqref{eq:passage-singular}
we have $s_k(Dw(\lambda))\ge c_\lambda e^t$. It follows that
$J(w)(\lambda)\ge c_\lambda e^{2kt}$. Since the minors of $Dw$ are
holomorphic, $J(w)$ is plurisubharmonic. By the submean inequality,
we obtain
\[
 \nu_{\boldsymbol\tau}(B_N)\ge c\,d^{-|\boldsymbol\tau|}r_N^{2m}
 J(w)(\lambda)\ge c_\lambda d^{-|\boldsymbol\tau|}e^{2kt}r_N^{2m},
\]
which gives \eqref{eq:lower}.

\step{Step 3. Comparison of the measures.}
Fix $C_0>2/\log d$ and set
\[
 \mathcal I_N:=\{\mathbf n\in\mathbb Z_{\ge0}^k:n_i\le C_0(N+1)
 \text{ for every }i\}.
\]
Since $L\ge\frac12\log d$, by \eqref{eq:times} we have
$\boldsymbol\tau(t)\in\mathcal I_N$ for every sufficiently large $N$
and every $N\le t<N+1$.

Fix a compact neighborhood $K'\Subset V$ of $K$. Applying Lemma
\ref{lem:ratio} to $\zeta=\mu$ (a family with one element, hence $q=0$),
with radii $r_N$ and $R_N$, and using $R_N/r_N=e(N+1)^A$, we obtain,
for $\mu$-almost every $\lambda\in K$ and every sufficiently large $N$,
\begin{equation}\label{eq:compare-radii}
 \mu(B(\lambda,R_N))\le C N^{2mA+2}\mu(B_N).
\end{equation}
Since $\#\mathcal I_N=O(N^k)$ and $\nu_{\mathbf n}(K')\le C_{K'}$
for all $\mathbf n$ by Lemma \ref{lem:mixed}, we can also apply
Lemma \ref{lem:ratio} to $(\nu_{\mathbf n})_{\mathbf n\in\mathcal I_N}$,
with $q=k$ and both radii equal to $r_N$. Thus, for $\mu$-almost
every $\lambda\in K$ and every sufficiently large $N$, we have
\begin{equation}\label{eq:compare-measures}
 \nu_{\mathbf n}(B_N)\le N^{k+2}\mu(B_N)
 \qquad\text{for every }\mathbf n\in\mathcal I_N.
\end{equation}
In particular, \eqref{eq:compare-measures} holds for
$\mathbf n=\boldsymbol\tau(t)$ simultaneously for all $N\le t<N+1$.

\step{Step 4. Conclusion.}
Since $B_N\subset B(\lambda,e^{-t})\subset B(\lambda,R_N)$, by
\eqref{eq:upper} and \eqref{eq:compare-radii} we have
\[
 \mu(B(\lambda,e^{-t}))\le C N^{2mA+2}\mu(B_N)
 \le C N^{2mA+2}d^{-|\boldsymbol\tau|}r_N^{2(m-k)}.
\]
By \eqref{eq:lower} and \eqref{eq:compare-measures}, we also have
\[
 \mu(B(\lambda,e^{-t}))\ge N^{-k-2}\nu_{\boldsymbol\tau}(B_N)
 \ge c_\lambda N^{-k-2}d^{-|\boldsymbol\tau|}e^{2kt}r_N^{2m}.
\]
Using $r_N\asymp e^{-t}t^{-A}$ and $N\asymp t$, we obtain
\[
 c_\lambda t^{-2mA-k-2}
 \le\frac{\mu(B(\lambda,e^{-t}))}{e^{-2(m-k)t}d^{-|\boldsymbol\tau|}}
 \le C t^{2kA+2}.
\]
Taking logarithms concludes the proof.
\end{proof}

\begin{proof}[Proof of Theorem \ref{th:mass}~\textup{(a)}]
By Proposition \ref{prop:passage} and \eqref{eq:times}, for $\mu$-almost every
$\lambda\in U$ we have
\[
 \dim_{\rm loc}\mu(\lambda)=\lim_{t\to\infty}
 \frac{-\log\mu(B(\lambda,e^{-t}))}{t}
 =2(m-k)+\frac{k\log d}{L(\lambda)}=D(\lambda).
\]
This completes the proof of the assertion.
\end{proof}

\subsection{Proof of Theorem \ref*{th:moduli}}
\label{sec:moduliproof}
We will use the following standard relation between pointwise and
Hausdorff dimensions.

\begin{lemma}
\label{lem:localhausdorff}
Let $\nu$ be a non-zero locally finite positive Borel measure on a
Riemannian manifold. If $\dim_{\rm loc}\nu(x)$ exists for
$\nu$-almost every $x$, then we have
\[
 \dim_H\nu=\operatorname{ess\,sup}_\nu\dim_{\rm loc}\nu.
\]
If, in addition, $\dim_{\rm loc}\nu(x)=D(x)$ for $\nu$-almost every $x$,
where $D$ is a continuous function on $\supp\nu$, then, for every open
set $B$ meeting $\supp\nu$, we have
\[
 \dim_H(\nu|_B)=\sup_{x\in B\cap\supp\nu}D(x).
\]
\end{lemma}

\begin{proof}
{The first assertion is classical (see for instance \cite[Proposition 3]{BW06};
the locally finite case follows by localization).
For the second assertion, we apply the first one to $\nu|_B$ and use the
continuity of $D$ on $\supp\nu$, which gives
$\operatorname{ess\,sup}_{\nu|_B}D=\sup_{x\in B\cap\supp\nu}D(x)$.}
\end{proof}

{We now prove Theorem \ref{th:moduli}. Set $k=2d-2$ on $\mathcal M_d$
and $k=d-1$ on $\mathcal P_d$, where we only consider finite critical
points in the polynomial case. The loci of maps with multiple critical
points (among the finite critical points in the polynomial case) or
non-trivial automorphisms are proper analytic subsets and hence have zero
mass for the respective bifurcation measures, which do not charge pluripolar
sets. We can therefore work locally
on a coordinate ball $U$ outside these loci, with holomorphic representatives
$f_\lambda$ and marked critical points $c_1,\ldots,c_k$.}

Set $v_i(\lambda):=f_\lambda(c_i(\lambda))$ for every $i$. {By \eqref{eq:criticaldecomp}, on $U$ we have}
\begin{equation}\label{eq:moduli-trace}
 (\ddc L)^k=k!\,d^{-k}T_{v_1}\wedge\cdots\wedge T_{v_k}
 =k!\,d^{-k}\mu,
\end{equation}
{where $\mu$ is the measure of Section \ref{sec:comparison} associated
with the marked points $v_1,\ldots,v_k$, with $m=k$.}

Assume that $\mu(U)>0$. For every $i,j$ and $q\ge1$, the analytic set
$\{\lambda\in U:f_\lambda^q(c_i(\lambda))=c_j(\lambda)\}$ is proper.
Indeed, if the equality holds on $U$, then $T_{c_j}=d^qT_{c_i}$.
If $i=j$, we obtain $T_{c_i}=0$; if $i\ne j$, we obtain
$T_{c_i}\wedge T_{c_j}=d^qT_{c_i}^2=0$. In both cases this contradicts
\eqref{eq:moduli-trace} and $\mu(U)>0$. In particular, the critical value
orbits avoid the critical set for $\mu$-almost every parameter, and no
shift of these marked orbits is needed in Section \ref{sec:orbits}.

\smallskip\noindent\textbf{Part (a).}\enspace
By Theorem \ref{th:typical}~\textup{(a)} applied to the critical values, for almost
every parameter with respect to the corresponding bifurcation measure,
we have
\[
 \frac1N\sum_{n=0}^{N-1}\delta_{(f^n(v_1),\ldots,f^n(v_k))}
 \to m_f^{\otimes k}
 \qquad\text{and}\qquad
 \lim_{n\to\infty}\frac1n\log|(f^n)'(v_i)|=L(f)
\]
for every $i$. By Theorem \ref{th:mass}~\textup{(a)} {applied} with $m=k$,
\eqref{eq:moduli-trace}, and Ma\~n\'e's formula \cite[Theorem A]{Man88},
we have
\[
 \dim_{\rm loc}(\ddc L)^k([f])=\frac{k\log d}{L(f)}=k\dim_H m_f.
\]

\smallskip\noindent\textbf{Part (b).}\enspace
{Recall that $L(f)\ge\frac12\log d$, with equality precisely for Latt\`es
maps. Since the Latt\`es locus is pluripolar (see \cite[Section 5]{Mil06}),
it has zero $\mu_{\rm bif}$-measure.} By part \textup{(a)}, for $\mu_{\rm bif}$-almost
every $[f]$ we have
\begin{equation}\label{eq:moduli-strict-dimension}
 \dim_{\rm loc}\mu_{\rm bif}([f])<4d-4.
\end{equation}
A non-zero absolutely continuous component of $\mu_{\rm bif}$ would,
by the Lebesgue differentiation theorem, give pointwise dimension
$4d-4$ on a set of positive $\mu_{\rm bif}$-measure, a contradiction.
Thus $\mu_{\rm bif}$ is singular with respect to the Lebesgue measure.

{On the other hand, every Latt\`es class belongs to $\supp\mu_{\rm bif}$
\cite{BE09,BG13}, see also \cite{BB07}.}
In fact, rigid Latt\`es maps exist in every degree: multiplication by $i\sqrt d$ on
$\CC/(\mathbb Z+i\sqrt d\,\mathbb Z)$ induces a Latt\`es map of degree $d$
on the quotient by sign. By continuity of $L$, in every neighborhood
of a Latt\`es class the function $(2d-2)\log d/L$ takes values arbitrarily
close to $4d-4$ on sets of positive $\mu_{\rm bif}$-measure. {By Lemma \ref{lem:localhausdorff}, we have}
\[
 \dim_H\mu_{\rm bif}
 =\operatorname{ess\,sup}_{\mu_{\rm bif}}\frac{(2d-2)\log d}{L(f)}=4d-4.
\]
Together with \eqref{eq:moduli-strict-dimension}, this also shows that
$\mu_{\rm bif}$ is not exact-dimensional.

\smallskip\noindent\textbf{Part (c).}\enspace
{Since $\supp\mu_{\rm poly}$ is contained in the connectedness locus
\cite[Proposition 6.14]{DF08}, Przytycki's formula \cite{Prz85} gives
$L(f)=\log d$ on $\supp\mu_{\rm poly}$.} By the proof of part (a) applied with $k=d-1$,
for $\mu_{\rm poly}$-almost every $[f]$ we have
$\dim_{\rm loc}\mu_{\rm poly}([f])=d-1$.

\begin{remark}\label{rem:alternative-transversality}
On $\mathcal M_d$, the transversality of the critical orbits
at $\mu_{\rm bif}$-almost every parameter can also be deduced from
part~\textup{(a)} of Theorem \ref{th:moduli} and the results of
\cite[Theorem B]{Ast22} and \cite[\S5.4]{AGMV19}. Indeed, by the same
argument as above, any relation $f_\lambda^q(v_i(\lambda))=v_j(\lambda)$
with $q\ge1$, or with $q=0$ and $i\ne j$, defines a proper analytic
subset of $U$. The critical values are thus distinct and have no such
relations almost everywhere. By Theorem \ref{th:moduli}~\textup{(a)}, these maps satisfy the Collet--Eckmann condition, see Section \ref{sec:ce-density}. In particular, their critical orbits are summable, and outside the Latt\`es locus there is no invariant line
field by \cite[Lemma 5.14]{AGMV19}. The argument in Section
\ref{sec:orbits} applies directly to arbitrary marked points and does
not rely on deformation theory.
\end{remark}

{\begin{remark}\label{rem:criticalangles}
\normalcolor
For polynomials, joint equidistribution of the finite critical values
also follows from Dujardin and Favre
\cite[proofs of Theorem 8 and Corollary 11]{DF08}. Under their combinatorial
measure, the joint law of the critical value angles is absolutely continuous
with respect to the Haar measure on $(\R/\mathbb Z)^{d-1}$, see \cite[proof of Theorem 7.20]{DF08}. By ergodicity of
multiplication by $d$ on this torus, almost every tuple of angles
equidistributes with respect to the Haar measure. For almost every polynomial obtained
by parameter ray landing, the continuous dynamical landing map
semiconjugates multiplication by $d$ to $f$ and sends the Lebesgue measure
to $m_f$. Applying this map coordinatewise gives the desired joint
equidistribution.
\end{remark}}

\subsection{Further consequences in moduli space}\label{sec:moduliconsequences}
{In this section, we apply the pointwise dimension formula in Theorem \ref{th:mass}~\textup{(a)} to algebraic
subvarieties of moduli space and the recurrence estimate of Lemma
\ref{lem:tails} to Collet--Eckmann maps, proving Corollaries
\ref{cor:subvariety} and \ref{cor:density}.}

\begin{proof}[Proof of Corollary \ref{cor:subvariety}]
By passing to a generically finite cover of $X$, we obtain a holomorphic
family with marked critical points $c_1,\ldots,c_{2d-2}$ counted with
multiplicity \cite[proof of Lemma 6.8]{GOV20}. The cover is locally
biholomorphic over a non-empty Zariski open subset
$X^\circ\subset X_{\rm reg}$. Since $L$ is continuous and
$X\setminus X^\circ$ is a proper analytic subset of $X$, we have
$\mu_X(X\setminus X^\circ)=0$.

\step{Part (a).}
On a coordinate ball $U\subset X^\circ$ admitting a local section of
the cover, set $v_i(\lambda):=f_\lambda(c_i(\lambda))$. {By \eqref{eq:criticaldecomp}, on $U$ we have}
\[
 \mu_X=\sum_{|I|=r}\nu_I
 \qquad\text{where}\qquad
 \nu_I:=r!\,d^{-r}\bigwedge_{i\in I}T_{v_i}.
\]
For every $I$ such that $\nu_I\ne0$, Theorem \ref{th:mass}~\textup{(a)}
{applied} with $m=k=r$ gives, for $\nu_I$-almost every $x=[f]\in U$,
\begin{equation}\label{eq:subvariety-summand}
 \dim_{\rm loc}\nu_I(x)=\frac{r\log d}{L(f)}.
\end{equation}
Since $\nu_I\le\mu_X$, the differentiation theorem for measures gives,
for $\nu_I$-almost every $x\in U$,
\[
 \lim_{\rho\to0}\frac{\nu_I(B_X(x,\rho))}{\mu_X(B_X(x,\rho))}
 =\frac{d\nu_I}{d\mu_X}(x)>0.
\]
In particular, $\dim_{\rm loc}\mu_X(x)=\dim_{\rm loc}\nu_I(x)$ at such
points. Since $\mu_X=\sum_{|I|=r}\nu_I$ and $\mu_X$ gives no mass to
$X\setminus X^\circ$, by \eqref{eq:subvariety-summand} we obtain, for
$\mu_X$-almost every $x=[f]$,
\begin{equation}\label{eq:subvariety-dimension}
 \dim_{\rm loc}\mu_X(x)=\frac{r\log d}{L(f)}=r\dim_H m_f.
\end{equation}
Since $X\not\subset\mathcal L_d$, the flexible Latt\`es locus intersects
$X$ in a proper analytic subset. Together with the countability of the
rigid Latt\`es classes, this gives zero $\mu_X$-mass to the Latt\`es locus.
Thus $\dim_{\rm loc}\mu_X(x)<2r$ almost everywhere, and $\mu_X$ is singular
{with respect to the Lebesgue measure on $X_{\rm reg}$} by the Lebesgue differentiation theorem.

\step{Part (b).}
By \eqref{eq:subvariety-dimension}, {the} continuity of $L$, and Lemma
\ref{lem:localhausdorff}, for every open coordinate ball $B\subset X_{\rm reg}$
intersecting $\supp\mu_X$, we have
\begin{equation}\label{eq:subvariety-local-hausdorff}
 \dim_H(\mu_X|_B)=\sup_{[g]\in B\cap\supp\mu_X}\frac{r\log d}{L(g)}.
\end{equation}
Taking $B=B_X(x,\rho)$ and letting $\rho\to0$, we obtain
\[
 \lim_{\rho\to0}\dim_H(\mu_X|_{B_X(x,\rho)})=\frac{r\log d}{L(f)}
 \qquad\text{for every }x=[f]\in X_{\rm reg}\cap\supp\mu_X.
\]

\step{Part (c).}
{Let $x\in X_{\rm reg}$ be a rigid Latt\`es class. Since the
flexible Latt\`es locus is closed and the rigid Latt\`es classes are countable,
there exist arbitrarily small coordinate balls $B$ centered at $x$ with
$\min_{\partial B} L>L(x)$. The comparison argument in
\cite[Proposition 118]{Ber13} thus gives $x\in\supp\mu_X$.
Since $L(x)=\frac12\log d$, by \eqref{eq:subvariety-local-hausdorff} we have
$\dim_H(\mu_X|_U)=2r$ for every open neighborhood $U$ of $x$ in $X$.}
\end{proof}

{\begin{remark}\label{rem:localdim}
\normalcolor
By Theorem \ref{th:mass}~\textup{(a)} and Lemma \ref{lem:localhausdorff},
{for the measure $\mu=T_1\wedge\cdots\wedge T_k\wedge\beta^{m-k}$ introduced in Section \ref{sec:comparison}, we have}
\[
 \lim_{\rho\to0}\dim_H(\mu|_{B(\lambda,\rho)})=D(\lambda)
 \qquad\text{for every }\lambda\in\supp\mu.
\]
Here we use the continuity of the function $D(\lambda)=2(m-k)+k\log d/L(\lambda)$.

For a holomorphic family over a disk with $\nu=\ddc L\ne0$, we can
locally mark the critical points counted with multiplicity outside a
discrete set of zero $\nu$-mass. {By \eqref{eq:criticaldecomp} applied with}
$r=1$ and the differentiation argument in the proof of Corollary
\ref{cor:subvariety}~\textup{(a)}, we have $\dim_{\rm loc}\nu(\lambda)=\dim_H m_\lambda$
for $\nu$-almost every $\lambda$. Applying Lemma \ref{lem:localhausdorff},
we obtain
\[
 \lim_{\rho\to0}\dim_H(\nu|_{B(\lambda,\rho)})=\dim_H m_\lambda
 \qquad\text{for every }\lambda\in\supp\nu.
\]
At a Misiurewicz parameter $\lambda$, Berteloot and the first author
\cite[Proposition 4.3 and Remark 4.5]{BB18} obtained $\dim_H m_\lambda$
as a lower bound for the local Hausdorff dimension of the \emph{bifurcation
locus}. The locus has dimension two in every disk it intersects
\cite[Corollary 1.8]{McM00}.
\end{remark}}

\begin{proof}[Proof of Corollary \ref{cor:density}]
{By the reductions at the beginning of Section \ref{sec:moduliproof}, for}
$\mu_{\rm bif}$-almost every $[f]$ the critical points are simple,
the automorphism group is trivial and the critical value orbits avoid
the critical set. We fix such a map $f$ for which the conclusions of
Theorem \ref{th:moduli}~\textup{(a)} and Lemma \ref{lem:tails} hold for
the critical values.

\step{Step 1. Expansion and slow recurrence.}
By Theorem \ref{th:moduli}~\textup{(a)}, the map $f$ satisfies the
Collet--Eckmann condition at every critical value, since $L(f)>0$.
{By Marty's criterion, all critical values, and hence all critical points,
lie in $J(f)$. This excludes attracting and parabolic basins, and
\cite[Theorem 1]{GS98} excludes rotation domains. Hence, by Sullivan's
non-wandering theorem, $J(f)=\PP^1$.}

Since $|f'(z)|_{\rm sph}\le C_f\operatorname{dist}_{\rm sph}(z,\Crit f)$
for a constant $C_f>0$, Lemma \ref{lem:tails} applied to the critical values
gives constants $C',B>0$ such that, for every $c\in\Crit f$ and $n\ge1$,
we have
\[
 \operatorname{dist}_{\rm sph}(f^n(c),\Crit f)\ge C'n^{-B}.
\]
Here we have adjusted $C'$ for the finitely many initial iterates.
In particular, for every $\epsilon>0$, there exists a constant
$C_\epsilon>0$ such that, for every $c\in\Crit f$ and $n\ge1$, we have
$\operatorname{dist}_{\rm sph}(f^n(c),\Crit f)\ge C_\epsilon e^{-\epsilon n}$.
This is the slow recurrence condition of Aspenberg \cite{Asp24}.
{Since the critical points are simple, by \cite[Theorem B]{Asp24} and
the observation following it,} the map $f$ is a Lebesgue
density point of the Collet--Eckmann locus in the space
$\operatorname{Rat}_d$ of degree $d$ rational maps.
{The expansion estimates in the proof of Theorem B hold simultaneously
at all critical values (see \cite[\S9]{Asp24}), as required by the
definition of the Collet--Eckmann condition.}
Alternatively, the Collet--Eckmann condition implies summability and
the topological Collet--Eckmann condition, see \cite{PRS03}.
Since the flexible Latt\`es locus has zero $\mu_{\rm bif}$-mass,
we may also apply \cite[Theorem 6.1]{Lef23} and integrate over complex
lines through $f$ to obtain the same density conclusion in
$\operatorname{Rat}_d$.

\step{Step 2. Passage to moduli space.}
Take a local transverse slice $S$ through $f$ in $\operatorname{Rat}_d$.
Since $\operatorname{Aut}(f)$ is trivial, the map
$(M,g)\mapsto M\circ g\circ M^{-1}$ is biholomorphic from a product
of neighborhoods of the identity in $\mathrm{PGL}_2(\CC)$ and of $f$
in $S$ onto a neighborhood of $f$ in $\operatorname{Rat}_d$.
Denote by $E$ the Collet--Eckmann locus in $S$. In these product
coordinates the Collet--Eckmann condition depends only on the second
coordinate. Since the coordinate change is locally bi-Lipschitz and
$f$ is a density point in $\operatorname{Rat}_d$, Fubini's theorem gives
\[
 \lim_{\rho\to0}
 \frac{\operatorname{Vol}(B(\mathrm{id},\rho)\times(E\cap B(f,\rho)))}
      {\operatorname{Vol}(B(\mathrm{id},\rho)\times B(f,\rho))}
 =\lim_{\rho\to0}\frac{\operatorname{Vol}(E\cap B(f,\rho))}
 {\operatorname{Vol}(B(f,\rho))}=1,
\]
where the balls and volumes are taken in local product coordinates.
The local biholomorphism $S\to\mathcal M_d$ preserves density points,
which concludes the proof.
\end{proof}

\begin{remark}\label{rem:equality}
We justify the extension of inequality \eqref{eq:dgv-bound} under the assumptions stated in Section \ref{sec:typicalmaps}. Fix a class $[f]$ satisfying these assumptions and set
$\chi:=\max_i\limsup_{n\to\infty}n^{-1}\log|(f^n)'(v_i)|$.
Fix $\epsilon>0$ and work in a local parametrization of
$\mathcal M_d$ centered at $[f]$, with all critical points marked.
By the definition of $\chi$, for all sufficiently large $n$ we have
$S_{i,j}(0)\le(\chi+\epsilon/2)n$ for every $i$ and $0\le j\le n$.
Moreover, Collet--Eckmann expansion gives
$\sum_{j\ge0}e^{-S_{i,j}(0)}<\infty$, and polynomial recurrence bounds
the inverse one-step derivatives along each critical value orbit
by a power of $n$ up to time $n$.

Set $r_n:=e^{-(\chi+\epsilon)n}$. The induction in the proof of
Lemma \ref{lem:motion}, applied up to time $n$, gives
\[
\operatorname{dist}_{\rm sph}
\bigl(X_{i,j}(\lambda),X_{i,j}(0)\bigr)
\le C|\lambda|e^{S_{i,j}(0)}
\le Ce^{-\epsilon n/2}
\]
for every $|\lambda|\le r_n$, every $i$ and every $0\le j\le n$.
Indeed, the quadratic error in \eqref{eq:motion-sum} is absorbed
since $r_ne^{(\chi+\epsilon/2)n}n^B\to0$ for every $B>0$.
Since the critical points vary holomorphically, $B(0,r_n)$ is
therefore contained in the Bowen ball for the marked critical
points of length $n$ and any fixed positive radius, for all
sufficiently large $n$.

By \cite[Theorem 3.6]{DGV20}, for every $\gamma>0$ and all
sufficiently large $n$, we obtain
\[
\mu_{\rm bif}(B(0,r_n))
\le \exp\bigl(-n((2d-2)\log d-\gamma)\bigr).
\]
Since the radii $r_n$ form a geometric sequence, taking logarithms and using monotonicity of the masses gives
\[
\underline{\dim}_{\rm loc}\mu_{\rm bif}([f])
\ge \frac{(2d-2)\log d-\gamma}{\chi+\epsilon}.
\]
Letting $\epsilon$ and $\gamma$ tend to zero gives the desired
inequality.

The hypotheses are satisfied for $\mu_{\rm bif}$-almost every $[f]$, see the proof of Corollary \ref{cor:density}. Equality then follows from Theorem \ref{th:moduli}~\textup{(a)}.
\end{remark}

\section{Fluctuations and proof of Theorem \ref*{th:mass} \textnormal{(b)}}\label{sec:fluctproof}
In this section, we prove Theorem \ref{th:mass} \textup{(b)} by evaluating the centered
logarithmic derivatives at the first passage times in Proposition \ref{prop:passage}
and then determine the almost sure cluster set of $Z_n$ on
$\{\sigma>0\}$.

\subsection{An invariance principle for marked orbits}
\label{sec:invariance}
We continue to use the notation of Section \ref{sec:stronglaw}, in particular
$g_\lambda=\ell_\lambda-L(\lambda)$, where
$\ell_\lambda=\log|f_\lambda'|_{\rm sph}$. Recall that the replacement
of the marked points in Section \ref{sec:stronglaw} multiplies $\mu$ by a positive
constant. This changes $Z_t$ by a constant of order $t^{-1/2}$ and
therefore does not affect the limit in Theorem \ref{th:mass}~\textup{(b)}.

Fix $T>0$. For every integer $N\ge1$, define the process $W_N=(W_{N,1},\ldots,W_{N,k})$
on $[0,T]$ by linear interpolation of the values
\begin{equation}\label{eq:marked-process}
 W_{N,i}(j/N):=\frac{S_{i,j}(\lambda)-jL(\lambda)}{\sqrt N}
 =\frac1{\sqrt N}\sum_{h=0}^{j-1}g_\lambda(X_{i,h}(\lambda)),
 \qquad 0\le j\le\lceil NT\rceil.
\end{equation}
We set $W_N=0$ on the $\mu$-null set of parameters for which one of
the marked orbits meets the critical set.

\begin{proposition}\label{prop:wip}
{Let $\nu\ll\mu$ be a compactly supported probability measure on $U$.
If $\lambda$ is distributed according to $\nu$, then we have
\[
 (\lambda,W_N)\mathrel{\to}(\lambda,\sigma(\lambda)W)
 \qquad\text{in law as }N\to\infty
\]
in $U\times C([0,T],\R^k)$, where $W$ is a standard $k$-dimensional
Brownian motion independent of $\lambda$ and $\sigma(\lambda)$ is the
non-negative square root of the asymptotic variance
\begin{equation}\label{eq:asymptotic-variance}
 \sigma^2(\lambda):=\lim_{n\to\infty}\frac1n
 \int_{\PP^1}\Big(\sum_{j=0}^{n-1}g_\lambda\circ f_\lambda^j\Big)^2\,dm_\lambda.
\end{equation}}
\end{proposition}

We keep the parameter in the joint limit since the time change in
the proof of Theorem \ref{th:mass} \textup{(b)} depends on $\lambda$.

For a fixed rational map, statistical limit laws for the logarithmic
derivative with respect to the measure of maximal entropy are known.
See \cite{DNS10} for the central limit theorem for d.s.h. observables
and \cite{Dup10} for an almost sure invariance principle in the
non-degenerate case.
For our purposes, we need moment estimates that are uniform with
respect to the parameter and can be transferred to the marked orbits.
We will first obtain these estimates for equilibrium orbits and then
use Proposition \ref{prop:transfer} to compare them with the
corresponding moments of the marked orbits.

For $\lambda\in U$ and $y=(y_1,\ldots,y_k)$ with law $\pi_\lambda$,
set
\[
 Y_{i,j}:=g_\lambda(f_\lambda^j(y_i))
 \qquad\text{and}\qquad H_{i,l}:=\sum_{j=0}^{l-1}Y_{i,j}.
\]
These variables have mean zero. We denote by $\E_{\pi_\lambda}$ the
expectation for this law and by $W_N^{\rm eq}$ the process obtained
by linear interpolation of the values $W_{N,i}^{\rm eq}(j/N):=H_{i,j}/\sqrt N$, for $0\le j\le\lceil NT\rceil$. As above, we set the process to zero on
the null set of initial points for which an orbit meets the critical set.
When $\lambda$ is sampled according to $\nu$, the joint law of
$(\lambda,y)$ is $d\nu(\lambda)\,d\pi_\lambda(y)$.

We use the method of cumulants to deduce Gaussian limit laws from
the quantitative decorrelation of blocks of observations.
For applications of this method to dynamical systems with exponential
mixing of all orders, see for instance \cite{BGo20}.

For random variables $Z_1,\ldots,Z_p$ with moments of all orders, recall
that the joint cumulant is given by
\[
 \operatorname{cum}(Z_1,\ldots,Z_p)
 =\sum_{\mathcal P}(-1)^{|\mathcal P|-1}(|\mathcal P|-1)!
        \prod_{I\in\mathcal P}\E\prod_{j\in I} Z_j,
\]
where $\mathcal P$ ranges over the partitions of $\{1,\ldots,p\}$.
Equivalently, it is the coefficient of $t_1\cdots t_p$ in the formal
logarithm of $\E\prod_{j=1}^p(1+t_jZ_j)$. In particular, it vanishes
when the variables split into two non-empty independent groups.

\begin{lemma}
\label{lem:cumulants}
For every compact set $K\Subset U$ and every integer $p\ge2$, there
exist constants $C_p,c_p>0$ such that, for every $\lambda\in K$,
all integers $0\le j_1\le\cdots\le j_p$ and all
$i_1,\ldots,i_p\in\{1,\ldots,k\}$, we have
\[
 \big|\operatorname{cum}_{\pi_\lambda}
    (Y_{i_1,j_1},\ldots,Y_{i_p,j_p})\big|
    \le C_p e^{-c_p\Delta},
 \qquad\text{where }\Delta:=\max_{h<p}(j_{h+1}-j_h).
\]
\end{lemma}

\begin{proof}
\step{Step 1. Mixing of two blocks of H\"older observables.}
For $\lambda\in K$, times $0\le t_1\le\cdots\le t_l<n_1\le\cdots\le n_s$
with $l,s\ge1$, and $C^\eta$ functions $\psi_i,\phi_j$ on $Y$ with
$0<\eta\le1$, set
\[
 A:=\prod_{i=1}^l\psi_i\circ F_\lambda^{t_i}
 \qquad\text{and}\qquad B:=\prod_{j=1}^s\phi_j\circ F_\lambda^{n_j}.
\]
We prove that, for some constants $C,c>0$ depending only on
$K,l,s,\eta$, we have
\begin{equation}\label{eq:stationary}
 \Big|\pi_\lambda(AB)-(\pi_\lambda A)(\pi_\lambda B)\Big|
 \le Ce^{-c(n_1-t_l)}\prod_{i=1}^l\|\psi_i\|_{C^\eta(Y)}
                         \prod_{j=1}^s\|\phi_j\|_{C^\eta(Y)}.
\end{equation}

For related multiple decorrelation estimates for equilibrium
states of endomorphisms of $\PP^k$, see
\cite[Theorem 5.2]{BD24}.
Here we obtain the estimate directly from our comparison
principle, with constants uniform on compact parameter sets.

As in the proof of Lemma \ref{lem:equilibrium-mixing}, apply
Proposition \ref{prop:transfer} to the constant family with map
$f_\lambda$ over $Y$ and with the coordinate projections as marked
points. The parameter measure is $\pi_\lambda$. Using a partition of
unity on $Y$, take $b=t_l$, $\Psi=\prod_{i=1}^l\psi_i$, and the later test functions
$\phi_1,\ldots,\phi_s$. By invariance of $\pi_\lambda$, the function
$\overline Q$ of Proposition \ref{prop:transfer} is the constant
$\pi_\lambda B$. The constants are uniform on $K$ for the same reason
as in Lemma \ref{lem:equilibrium-mixing}. This gives \eqref{eq:stationary}.

\step{Step 2. Estimate of the cumulant.}
If $\Delta=0$, the conclusion follows from H\"older's inequality and
the uniform $L^p$ bounds of Section \ref{sec:stronglaw}. Suppose now
that $\Delta>0$ and choose $h$ such that $j_{h+1}-j_h=\Delta$.
Write $Z_r=Y_{i_r,j_r}$ and, for $I\subset\{1,\ldots,p\}$, set
$I_-:=I\cap\{1,\ldots,h\}$ and $I_+:=I\cap\{h+1,\ldots,p\}$.
We prove that
\begin{equation}\label{eq:mixedmoments}
 \Big|\E_{\pi_\lambda}\prod_{r\in I}Z_r
 -\Big(\E_{\pi_\lambda}\prod_{r\in I_-}Z_r\Big)
  \Big(\E_{\pi_\lambda}\prod_{r\in I_+}Z_r\Big)\Big|
 \le C_pe^{-c_p\Delta},
\end{equation}
where a product over an empty set is understood to be equal to one. The difference is zero if one of the two sets is empty. Otherwise, for $u\ge0$, set
$Z_r^{(u)}:=g_\lambda^{(u)}(f_\lambda^{j_r}(y_{i_r}))$. By invariance
of $\pi_\lambda$ and \eqref{eq:trunc}, we have
\[
 \|Z_r-Z_r^{(u)}\|_{L^p(\pi_\lambda)}\le C_pe^{-a_pu}
 \quad\text{and}\quad
 \|Z_r\|_{L^p(\pi_\lambda)}+\|Z_r^{(u)}\|_{L^p(\pi_\lambda)}\le C_p.
\]
Expanding the difference of products as a telescopic sum and applying
H\"older's inequality, we obtain, for every $J\subset\{1,\ldots,p\}$,
\[
 \Big|\E_{\pi_\lambda}\prod_{r\in J}Z_r
           -\E_{\pi_\lambda}\prod_{r\in J}Z_r^{(u)}\Big|
 \le C_pe^{-a_pu}.
\]
On the other hand, by \eqref{eq:trunc-holder} and \eqref{eq:stationary},
we have
\[
 \Big|\E_{\pi_\lambda}\prod_{r\in I}Z_r^{(u)}
 -\Big(\E_{\pi_\lambda}\prod_{r\in I_-}Z_r^{(u)}\Big)
  \Big(\E_{\pi_\lambda}\prod_{r\in I_+}Z_r^{(u)}\Big)\Big|
 \le C_pe^{-c_p\Delta+C_pu}.
\]
Combining these estimates and choosing $u=\epsilon\Delta$ for a
sufficiently small constant $\epsilon>0$ gives \eqref{eq:mixedmoments}.

Consider the product of the laws of $(Z_1,\ldots,Z_h)$ and $(Z_{h+1},\ldots,Z_p)$. With respect to this product law, the two blocks are independent and hence their joint cumulant of order $p$ vanishes. By \eqref{eq:mixedmoments}, each
moment in the cumulant formula differs from its value for this law
by at most $C_pe^{-c_p\Delta}$. Since all the moments in the formula
are uniformly bounded, we obtain the desired estimate.
\end{proof}

{The existence of the asymptotic variance and the covariance estimate below
are standard consequences of the exponential decay of correlations.
We also establish the H\"older continuity of the variance with respect to the parameter.}

\begin{lemma}\label{lem:covariance}
{The asymptotic variance $\sigma^2(\lambda)$ in \eqref{eq:asymptotic-variance}
exists for every $\lambda\in U$, and the functions $\sigma^2$ and $\sigma$
are locally H\"older continuous. Moreover, for every compact set $K\Subset U$}
there exists a constant $C_K>0$ such that, for every $\lambda\in K$,
all $1\le i,j\le k$ and all integers $a,b\ge0$, we have
\begin{equation}\label{eq:cov}
 \Big|\E_{\pi_\lambda}(H_{i,a}H_{j,b})
 -\mathbf 1_{\{i=j\}}\min(a,b)\sigma^2(\lambda)\Big|\le C_K.
\end{equation}
\end{lemma}

\begin{proof}
{Fix a compact set $K\Subset U$ and set
$c_h(\lambda):=\int g_\lambda\cdot(g_\lambda\circ f_\lambda^h)\,dm_\lambda$
for $h\ge0$. By Lemma \ref{lem:cumulants} applied with $p=2$, we have
$|c_h(\lambda)|\le Ce^{-ch}$ for $h\ge1$ uniformly on $K$.

\step{Step 1. Existence of the variance and covariance estimate.}
By stationarity and summability of the correlations, the classical formula
for the asymptotic variance gives
\begin{equation}\label{eq:variance}
 \sigma^2(\lambda)=c_0(\lambda)+2\sum_{h\ge1}c_h(\lambda).
\end{equation}
Moreover, by stationarity of the process $(Y_{i,j})_{j\ge0}$, for $i=j$ we have
\[
 \Big|\E_{\pi_\lambda}(H_{i,a}H_{i,b})-\min(a,b)\sigma^2(\lambda)\Big|
 \le 2\sum_{h\ge1}h|c_h(\lambda)|.
\]
The right hand side is uniformly bounded on $K$ by Lemma \ref{lem:cumulants}.
For $i\ne j$, the covariance vanishes by independence and centering. This proves \eqref{eq:cov}.}

\step{Step 2. H\"older continuity.}
Fix a coordinate ball $V\Subset U$ and, for every $n\ge1$, set
\[
 v_n(\lambda):=\int (g_\lambda^{(n)})^2\,dm_\lambda
 +2\sum_{h=1}^n\int g_\lambda^{(n)}\cdot
                   (g_\lambda^{(n)}\circ f_\lambda^h)\,dm_\lambda.
\]
By \eqref{eq:trunc}, invariance of $m_\lambda$ and the Cauchy--Schwarz
inequality, for every $h\ge0$ we have
\[
 \Big|c_h(\lambda)-\int g_\lambda^{(n)}\cdot
                 (g_\lambda^{(n)}\circ f_\lambda^h)\,dm_\lambda\Big|
 \le Ce^{-a_2 n}
\]
uniformly on $V$. By the exponential decay of $c_h$ and
\eqref{eq:variance}, after decreasing the constant $c>0$ we obtain
\begin{equation}\label{eq:varianceapprox}
 \|\sigma^2-v_n\|_{C^0(V)}\le Ce^{-cn}.
\end{equation}
For $0\le h\le n$, the Lipschitz norm of
$(\lambda,z)\mapsto(\lambda,f_\lambda^h(z))$ is at most $M^n$ for some
constant $M>1$. Applying Lemma \ref{lem:holdermean} to the products
$g_\lambda^{(n)}(y_1)\cdot g_\lambda^{(n)}(f_\lambda^h(y_1))$, we obtain
from \eqref{eq:trunc-holder}, for $\alpha:=\gamma^2/4$,
$
 \|v_n\|_{C^\alpha(V)}\le Ce^{Cn}.
$
Together with \eqref{eq:varianceapprox}, this gives, for every
$\lambda,\lambda'\in V$ with $\delta:=|\lambda-\lambda'|>0$,
$
 |\sigma^2(\lambda)-\sigma^2(\lambda')|\le C(e^{-cn}+e^{Cn}\delta^\alpha).
$
Taking $n=\lfloor\epsilon\log(1/\delta)\rfloor$ for sufficiently small
$\delta$ and $0<\epsilon<\alpha/C$ gives the local H\"older continuity
of $\sigma^2$ and hence of $\sigma$.
\end{proof}

We next compare the moments of truncated observables along marked
orbits with those of the original observables along equilibrium orbits.

\begin{lemma}\label{lem:truncatedmoments}
Let $V\Subset U$ be a coordinate ball and $\nu=\chi\mu$ a probability
measure with $0\le\chi\in C_c^\infty(V)$. For every integer $p\ge1$
and every $\psi\in C^\infty(V)$, there exist constants
$C_{p,\psi,\chi},c_p,C_p,a_p>0$ such that, for every $u\ge0$,
all integers $1\le j_1\le\cdots\le j_p$ and all
$i_1,\ldots,i_p\in\{1,\ldots,k\}$, we have
{\[
 \Big|\int\psi\prod_{h=1}^p g_\lambda^{(u)}(X_{i_h,j_h})\,d\nu
 -\int\psi\,\E_{\pi_\lambda}\prod_{h=1}^p Y_{i_h,j_h}\,d\nu\Big|
 \le C_{p,\psi,\chi}(e^{-c_pj_1+C_pu}+e^{-a_pu}).
\]}
\end{lemma}

\begin{proof}
For $1\le h\le p$, set $Y_{i_h,j_h}^{(u)}:=g_\lambda^{(u)}(f_\lambda^{j_h}(y_{i_h}))$.
{Apply Proposition \ref{prop:transfer} on $V$ with zero earlier times
(i.e., $P=\Psi=\psi\chi$ and $b=0$), and with the $p$ tests
$\phi_h(\lambda,y)=g_\lambda^{(u)}(y_{i_h})$ at times $j_h$.}
By invariance of $\pi_\lambda$ and \eqref{eq:trunc-holder}, we have
{\begin{equation}\label{eq:truncated-transfer}
 \Big|\int\psi\prod_{h=1}^p g_\lambda^{(u)}(X_{i_h,j_h})\,d\nu
 -\int\psi\E_{\pi_\lambda}\prod_{h=1}^p Y_{i_h,j_h}^{(u)}\,d\nu\Big|
 \le C_{p,\psi,\chi}e^{-c_pj_1+C_pu}.
\end{equation}}
By the telescopic identity
\[
 \prod_{h=1}^p Y_{i_h,j_h}^{(u)}-\prod_{h=1}^p Y_{i_h,j_h}
 =\sum_{r=1}^p (Y_{i_r,j_r}^{(u)}-Y_{i_r,j_r})
             \prod_{h<r}Y_{i_h,j_h}^{(u)}\prod_{h>r}Y_{i_h,j_h},
\]
{H\"older's inequality, and \eqref{eq:trunc}, for every $\lambda\in\supp\nu$ we have
\begin{equation}\label{eq:truncated-equilibrium}
 \Big|\E_{\pi_\lambda}\prod_{h=1}^p Y_{i_h,j_h}^{(u)}
 -\E_{\pi_\lambda}\prod_{h=1}^p Y_{i_h,j_h}\Big|\le C_pe^{-a_pu}.
\end{equation}
Integrating \eqref{eq:truncated-equilibrium} against $|\psi|\,d\nu$ and
combining with \eqref{eq:truncated-transfer}, we obtain the desired inequality.}
\end{proof}

\begin{proof}[Proof of Proposition \ref{prop:wip}]
\step{Step 1. Moments of the equilibrium sums.}
For every compact set $K\Subset U$, we first prove that, uniformly in
$\lambda\in K$, all $1\le i\le k$ and integers $j\ge0$, $l\ge1$, we have
\begin{equation}\label{eq:fourth-equilibrium}
 \E_{\pi_\lambda}\Big|\sum_{h=j}^{j+l-1}Y_{i,h}\Big|^4\le Cl^2.
\end{equation}
More generally, by multilinearity of cumulants and Lemma \ref{lem:cumulants},
the absolute value of a joint cumulant of order $p\ge2$ of sums over
subintervals of an interval of length $l$ (with arbitrary coordinate indices)
is at most
\[
 p!C_p l\sum_{r_1,\ldots,r_{p-1}\ge0}
             e^{-c_p\max(r_1,\ldots,r_{p-1})}\le C'_pl.
\]
Indeed, after ordering the times, there are at most $l$ choices
for the first time and the other times are determined by the gaps
$r_1,\ldots,r_{p-1}$. The series is finite since the number of gap
tuples with maximum $r$ is at most $(r+1)^{p-1}$.
For $H=\sum_{h=j}^{j+l-1}Y_{i,h}$, the variance and fourth cumulant
are therefore $O(l)$, and, since $H$ is centered, we have
\[
 \E_{\pi_\lambda}H^4=\operatorname{cum}_{\pi_\lambda}(H,H,H,H)
                  +3(\E_{\pi_\lambda}H^2)^2\le Cl^2.
\]
This proves \eqref{eq:fourth-equilibrium}.

Fix times $s_1,\ldots,s_l\in[0,T]$ and vectors $v_1,\ldots,v_l\in\R^k$.
Set $J_N:=N^{-1/2}\sum_{j=1}^l\sum_{i=1}^k v_{j,i} H_{i,\lfloor Ns_j\rfloor}$.
By \eqref{eq:cov}, we have
\[
 \E_{\pi_\lambda}J_N^2\to\sigma^2(\lambda)
       \sum_{a,b=1}^l\langle v_a,v_b\rangle\min(s_a,s_b).
\]
For $p\ge3$, the estimate on joint cumulants above gives
$|\operatorname{cum}_{\pi_\lambda}(J_N,\ldots,J_N)|\le C_pN^{1-p/2}$.
Since the moments are polynomials in the cumulants, all the moments
of $J_N$ converge to those of
$\sigma(\lambda)\sum_{j=1}^l\langle v_j,W(s_j)\rangle$,
uniformly for $\lambda\in K$. The difference between
$W_{N,i}^{\rm eq}(s)$ and $H_{i,\lfloor Ns\rfloor}/\sqrt N$ has
$L^p(\pi_\lambda)$ norm at most $C_pN^{-1/2}$ by \eqref{eq:trunc} and the invariance of $\pi_\lambda$. Thus the same moment convergence
holds for all linear combinations of the values of $W_N^{\rm eq}$.

\step{Step 2. Joint finite-dimensional convergence.}
First assume that $\nu=\chi\mu$ is as in Lemma \ref{lem:truncatedmoments}.
For every integer $N\ge1$, set $u_N:=\log^2(N+2)$ and
$b_N:=\lceil u_N^2\rceil$. For every fixed $p\ge1$ and $A>0$, we have
\begin{equation}\label{eq:wip-scales}
 e^{-c_pb_N+C_pu_N}+e^{-a_pu_N}=O_{p,A}(N^{-A})
 \qquad\text{and}\qquad b_N(1+u_N)/\sqrt N\to0.
\end{equation}
Define $\widehat W_N$ and $\widehat W_N^{\rm eq}$ by linear interpolation
of the values
\[
 \widehat W_{N,i}(j/N):=\frac1{\sqrt N}\sum_{b_N\le h<j}g_\lambda^{(u_N)}(X_{i,h})
 \quad\text{and}\quad
 \widehat W_{N,i}^{\rm eq}(j/N):=\frac1{\sqrt N}\sum_{b_N\le h<j}Y_{i,h}.
\]
We prove that the joint finite-dimensional distributions of
$(\lambda,\widehat W_N)$ converge to those of $(\lambda,\sigma(\lambda)W)$.

Fix $p\ge1$, $s_1,\ldots,s_p\in[0,T]$, $i_1,\ldots,i_p\in\{1,\ldots,k\}$
and $\psi\in C^\infty(V)$. Expanding the products of the $p$ normalized
sums gives at most $\lceil NT\rceil^p$ terms, with interpolation
coefficients of absolute value at most one. Every product has all
its observation times at least $b_N$. By Lemma \ref{lem:truncatedmoments}
and \eqref{eq:wip-scales}, for every $A>0$ we obtain
{\[
 \Big|\int\psi\prod_{r=1}^p\widehat W_{N,i_r}(s_r)\,d\nu
 -\int\psi\E_{\pi_\lambda}\prod_{r=1}^p\widehat W_{N,i_r}^{\rm eq}(s_r)\,d\nu\Big|
 \le C_{p,T,A,\psi,\chi}N^{p/2-A}.
\]}
Moreover, by the uniform $L^p$ bounds for $g_\lambda$ and the triangle
inequality, we have, uniformly for $\lambda\in\supp\nu$,
\[
 \|\widehat W_{N,i}^{\rm eq}(s)-W_{N,i}^{\rm eq}(s)\|_{L^p(\pi_\lambda)}
 \le C_p b_N/\sqrt N\to0.
\]
By H\"older's inequality and the moment bounds in Step 1, replacing
$\widehat W_N^{\rm eq}$ by $W_N^{\rm eq}$ in the preceding integral
changes it by $o(1)$. Taking $A>p/2$ and using Step 1 and the
moment identities for products obtained by polarization, we obtain
\begin{equation}\label{eq:weightedmoments}
 \int\psi\prod_{r=1}^p\widehat W_{N,i_r}(s_r)\,d\nu
 \to\int\psi\,\sigma^p(\lambda)\E\prod_{r=1}^p W_{i_r}(s_r)\,d\nu.
\end{equation}

For $\xi\in\R^{2m}$ and $v_1,\ldots,v_l\in\R^k$, consider the scalar
random variable
$\langle\xi,\lambda\rangle+\sum_{j=1}^l\langle v_j,\widehat W_N(s_j)\rangle$ (in real parameter coordinates). Applying \eqref{eq:weightedmoments}
with powers of $\langle\xi,\lambda\rangle$ as the weight $\psi$, we
obtain convergence of all its moments to those of
$\langle\xi,\lambda\rangle+\sigma(\lambda)\sum_{j=1}^l\langle v_j,W(s_j)\rangle$.
Since $\nu$ is compactly supported and $\sigma$ is continuous, the
conditional Gaussian means and variances are bounded. The limit
thus has finite exponential moments of all orders and is determined
by its moments. {By the method of moments and the Cram\'er--Wold theorem
(see for instance \cite[Theorems 29.4, 30.1 and 30.2]{Bil95}), we obtain the desired
joint finite-dimensional convergence.}

\step{Step 3. Tightness.}
We prove that for every $s,t\in[0,T]$ we have
\begin{equation}\label{eq:wip-tight}
 \E_\nu|\widehat W_N(t)-\widehat W_N(s)|^4\le C_T|t-s|^2.
\end{equation}
For $j\ge b_N$, $l\ge1$ and $j+l\le\lceil NT\rceil$, set
$H:=\sum_{h=j}^{j+l-1}g_\lambda^{(u_N)}(X_{i,h})$.
Expanding the fourth powers, by Lemma \ref{lem:truncatedmoments}
and \eqref{eq:wip-scales} with $p=4$, $A=3$, and $\psi=1$, we have
\[
 \Bigg|\E_\nu H^4-\int\E_{\pi_\lambda}\Big|\sum_{h=j}^{j+l-1}Y_{i,h}\Big|^4\,d\nu\Bigg|
 \le Cl^4N^{-3}.
\]
By \eqref{eq:fourth-equilibrium}, we obtain
$\E_\nu H^4\le C(l^2+l^4N^{-3})\le C_Tl^2$, since $l\le\lceil NT\rceil$.
The same bound holds for blocks containing initial zeros, by applying
the estimate to the retained terms. Dividing by $N^2$ and summing over
the $k$ coordinates gives \eqref{eq:wip-tight} for times of the form $j/N$. If $s,t$ belong to the same interval $[j/N,(j+1)/N]$, then by linearity we have
\[
 \E_\nu|\widehat W_N(t)-\widehat W_N(s)|^4
 \le CN^{-2}(N|t-s|)^4\le C|t-s|^2.
\]
For arbitrary $s<t$, split $[s,t]$ at the first and last times of the form $j/N$ that it contains, if any. The triangle inequality
in $L^4(\nu)$ gives \eqref{eq:wip-tight}, up to a constant.

{Since $\widehat W_N(0)=0$, by the Kolmogorov tightness criterion
(see for instance \cite[Theorem 12.3]{Bil68}), the sequence $(\widehat W_N)$ is tight
in $C([0,T],\R^k)$.} The marginal law of
$\lambda$ is fixed, so the pairs $(\lambda,\widehat W_N)$ are tight.
By Step 2, every subsequential limit has the law of
$(\lambda,\sigma(\lambda)W)$.

\step{Step 4. Conclusion.}
By Lemma \ref{lem:tails} and finiteness of the initial logarithms, for
$\nu$-almost every $\lambda$ and every sufficiently large $N$ we have
\[
 \ell_\lambda(X_{i,h})\ge-u_N,\qquad
 1\le i\le k,\ 0\le h<\lceil NT\rceil.
\]
Indeed, for large $h$ the lower bound is $-B\log(h+2)$, whereas
$u_N=\log^2(N+2)$. Hence the replacement of $g_\lambda$ by
$g_\lambda^{(u_N)}$ changes only the centering constants in the sums.
By \eqref{eq:trunc} and the uniform upper bound for $\ell_\lambda$,
we have $|L-L^{(u_N)}|\le Ce^{-a_1u_N}$ and
$\|g^{(u_N)}\|_{C^0(\supp\nu\times\PP^1)}\le C(1+u_N)$.
Consequently, for almost every $\lambda$ and all sufficiently large $N$,
we have
\[
 \|W_N-\widehat W_N\|_{C^0([0,T])}
 \le C_T\Big(\sqrt N e^{-a_1u_N}+\frac{b_N(1+u_N)}{\sqrt N}\Big)\to0.
\]
This proves the {assertion} for $\nu=\chi\mu$.

If $\nu=h\mu$ with $0\le h\in C_c^\infty(U)$, a partition of unity
on $\supp h$ subordinate to relatively compact coordinate balls
expresses $\nu$ as a finite convex combination of probability measures
of the form $\chi\mu$. Thus the convergence holds for such $\nu$.

For a general compactly supported probability measure $\nu\ll\mu$,
write $h=d\nu/d\mu$ and choose non-negative $h_l\in C_c^\infty(U)$ with
$\int h_l\,d\mu=1$ and $\|h_l-h\|_{L^1(\mu)}\to0$. For every bounded
continuous function $\Phi$ on $U\times C([0,T],\R^k)$, we have
\[
 \Big|\int\Phi(\lambda,W_N)\,(h-h_l)\,d\mu\Big|
 \le\|\Phi\|_\infty\|h-h_l\|_{L^1(\mu)}.
\]
The same bound holds with $\Phi(\lambda,W_N)$ replaced by
$\E[\Phi(\lambda,\sigma(\lambda)W)]$. Applying the convergence for
$h_l\mu$ and then letting $l\to\infty$ concludes the proof.
\end{proof}

\subsection{Proof of Theorem \ref*{th:mass}~(b)}
We combine the invariance principle of Proposition \ref{prop:wip}
with the mass formula of Proposition \ref{prop:passage} by
inverting the partial sum processes at their first passage times.
To ensure the continuity of the paths of $Z_t$, we use the following elementary fact on the mass of ball boundaries, which is probably well-known. We include a proof for completeness.

\begin{lemma}
\label{lem:spheres}
Let $\eta$ be a locally finite positive Borel measure on an open set
$U\subset\CC^m$ giving zero mass to every Borel pluripolar set. For $\eta$-almost
every $x\in U$ and every $r>0$, we have
$
 \eta(\partial B(x,r)\cap U)=0.
$
\end{lemma}

\begin{proof}
{For $x\in U$ and $r\ge0$, set
\[
 S(x,r):=\{z\in U:|z-x|=r\}
 \qquad\text{and}\qquad E_x:=\{y\in U:\eta(S(x,|y-x|))>0\}.
\]
By measurability of integrals
of Borel functions, $\{(x,y):y\in E_x\}$ is Borel. Each $E_x$ is a
countable union of boundaries of balls by $\sigma$-finiteness.

For $\eta^{\otimes(m+1)}$-almost every $(x_0,\ldots,x_m)$, the vectors
$x_j-x_0$, $1\le j\le m$, form a complex basis, since proper complex
affine subspaces are pluripolar. Subtracting the equation of the first ball boundary from the others shows that any intersection of ball boundaries with these centers
lies in a totally real affine $m$-plane, given by $\operatorname{Re}(Az)=c$
with $A$ invertible and $c\in\R^m$. In complex affine coordinates
identifying that plane with $\R^m$, the equation of the first ball boundary is a real
quadratic equation with positive definite quadratic part. Its complexification
defines a proper analytic subset containing the intersection. Hence
$\eta(\bigcap_{j=0}^m E_{x_j})=0$ for almost every such tuple.

By Tonelli's theorem, we have
\[
 \int_U[\eta\{x:y\in E_x\}]^{m+1}\,d\eta(y)
 =\int_{U^{m+1}}\eta\Big(\bigcap_{j=0}^m E_{x_j}\Big)\,d\eta^{\otimes(m+1)}=0.
\]
Applying Tonelli's theorem again, we obtain $\eta(E_x)=0$ for $\eta$-almost
every $x$. This gives the assertion.}
\end{proof}

\begin{proof}[Proof of Theorem \ref{th:mass}~\textup{(b)}]
Fix $0<a<b<\infty$ and a compactly supported probability law
$\nu\ll\mu$ on $U$. Write $L=L(\lambda)$ and recall that {we set}
\[
 Z_t(s){:=}\frac{\log\mu(B(\lambda,e^{-ts}))+tsD(\lambda)}{\sqrt t},
 \qquad a\le s\le b.
\]

\step{Step 1. Continuity and measurability of $Z_t$.}
For every sufficiently large $t$ and every $\lambda\in\supp\nu$, the
ball $B(\lambda,e^{-ta})$ is relatively compact in $U$. Since
$\supp\nu\subset\supp\mu$, the masses of $B(\lambda,e^{-ts})$,
$a\le s\le b$, are finite and positive. As $\mu$ gives zero mass to
pluripolar sets, Lemma \ref{lem:spheres} gives a Borel set of full
$\nu$-measure on which $r\mapsto\mu(B(\lambda,r))$ is continuous for
$B(\lambda,r)\Subset U$. Thus $Z_t$ has continuous paths on this set
for all sufficiently large $t$. We set $Z_t=0$ on its complement.
For each $s\in[a,b]$, the map $\lambda\mapsto\mu(B(\lambda,e^{-ts}))$
is measurable by measurability of integrals of Borel functions.
Since the evaluations at a countable dense set generate the Borel
$\sigma$-algebra of $C([a,b])$, $Z_t$ is a random element of this space.

\step{Step 2. Expression of $Z_t$ at the first passage times.}
For $t\ge1$, set $N:=\lfloor t\rfloor$ and fix $T>2b/\log d$.
We use the processes $W_N$ on $[0,T]$ defined in Section \ref{sec:invariance}.
We prove that, for $\nu$-almost every $\lambda$ and all sufficiently large $t$,
we have, uniformly for $s\in[a,b]$,
\begin{equation}\label{eq:mass-at-passage}
 Z_t(s)=\frac{\log d}{L}\sqrt{\frac Nt}
        \sum_{i=1}^k W_{N,i}\big(\tau_i(ts)/N\big)
        +O_\lambda\big(t^{-1/2}\log t\big).
\end{equation}
By monotonicity of the first passage times and \eqref{eq:times},
for almost every $\lambda$ we have, for every $s\in[a,b]$,
\[
 \frac{\tau_i(ts)}N\le\frac{\tau_i(tb)}N\to\frac bL
 \le\frac{2b}{\log d}<T.
\]
In particular, $\tau_i(ts)/N\in[0,T]$ for all sufficiently large $t$.
By Proposition \ref{prop:passage} and \eqref{eq:dimension-function}, we have uniformly
for $s\in[a,b]$
\[
 Z_t(s)=-(\log d)\sum_{i=1}^k
 \frac{\tau_i(ts)-ts/L}{\sqrt t}
 +O_\lambda\big(t^{-1/2}\log t\big).
\]
{By \eqref{eq:marked-process} and the second inequality in \eqref{eq:times},
we have}
\[
 \sqrt N\,W_{N,i}(\tau_i(ts)/N)
 =S_{i,\tau_i(ts)}-L\tau_i(ts)=ts-L\tau_i(ts)+O(1).
\]
Substituting the expression for $L\tau_i(ts)-ts$ into $Z_t(s)$ gives
\eqref{eq:mass-at-passage}.

\step{Step 3. Replacement of the first passage times.}
We prove that, as $t\to\infty$, we have
\begin{equation}\label{eq:mass-deterministic-time}
 \Big\|Z_t-\frac{\log d}{L}\sqrt{\frac Nt}
        \sum_{i=1}^k W_{N,i}(\cdot/L)\Big\|_\infty
 \to 0\qquad\text{in probability}.
\end{equation}
By \eqref{eq:times}, for almost every $\lambda$ we have
\[
 \sup_{a\le s\le b}\Big|\frac{\tau_i(ts)}t-\frac{s}{L}\Big|
 \le b\sup_{u\ge at}\Big|\frac{\tau_i(u)}u-\frac1L\Big|\to0.
\]
Since $N/t\to1$, we obtain
\[
 \Delta_t:=\max_{1\le i\le k}\sup_{a\le s\le b}
       |\tau_i(ts)/N-s/L|\to0\qquad\text{almost surely}.
\]
The functions $s\mapsto\tau_i(ts)$ are left-continuous, so the supremum
in the definition of $\Delta_t$ can be taken over the rational points
of $[a,b]$ and the endpoints. Hence $\Delta_t$ is measurable.

For $w\in C([0,T],\R^k)$ and $\delta\ge0$, denote by $\omega(w,\delta)$
its modulus of continuity, that is,
\[
 \omega(w,\delta):=\sup_{\substack{u,v\in[0,T]\\|u-v|\le\delta}}
                         |w(u)-w(v)|.
\]
By Proposition \ref{prop:wip}, {the sequence} $(W_N)$ is tight in $C([0,T],\R^k)$.
For every $\epsilon>0$, we therefore have
\[
 \lim_{\delta\to 0}\limsup_{N\to\infty}
      \nu\{\omega(W_N,\delta)>\epsilon\}=0.
\]
For every $\delta>0$, we have
\[
 \nu\{\omega(W_N,\Delta_t)>\epsilon\}
 \le\nu\{\Delta_t>\delta\}+\nu\{\omega(W_N,\delta)>\epsilon\}.
\]
Letting first $t\to\infty$ and then $\delta\to0$, we obtain
$\omega(W_N,\Delta_t)\to0$ in probability. On the full measure set
where \eqref{eq:mass-at-passage} holds for all sufficiently large $t$,
we have
\[
 \sup_{a\le s\le b}|W_{N,i}(\tau_i(ts)/N)-W_{N,i}(s/L)|
 \le\omega(W_N,\Delta_t).
\]
Combining this with \eqref{eq:mass-at-passage} and using
$L\ge\frac12\log d$ gives \eqref{eq:mass-deterministic-time}.

\step{Step 4. Conclusion.}
Since $L$ is continuous and $L\ge\frac12\log d$, the map
\[
 (\lambda,w)\mapsto\Big(\lambda,\frac{\log d}{L(\lambda)}
                  \sum_{i=1}^k w_i(\cdot/L(\lambda))\Big)
\]
is continuous from $U\times C([0,T],\R^k)$ to $U\times C([a,b])$.
By Proposition \ref{prop:wip}, \eqref{eq:mass-deterministic-time}, and
$N/t\to1$, we obtain
\[
 (\lambda,Z_t)\mathrel{\to}
 \Big(\lambda,\frac{\log d}{L(\lambda)}\sigma(\lambda)
                  \sum_{i=1}^k W_i(\cdot/L(\lambda))\Big) \quad\text{in law.}
\]
{By scaling and independence of the coordinates of $W$, conditionally on
$\lambda$ we have
\[
 \sum_{i=1}^k W_i(\cdot/L(\lambda))\mathrel{=}
 \sqrt{k/L(\lambda)}\,\mathcal B\qquad\text{in law,}
\]
where $\mathcal B$ is a standard Brownian motion independent of $\lambda$.
Thus the limit has law
\[
 \Big(\lambda,\frac{\sqrt{k}\log d\,\sigma(\lambda)}
 {L(\lambda)^{3/2}}\,\mathcal B\Big),
\]
which gives \eqref{eq:massclt}. This concludes the proof.}
\end{proof}

\subsection{Oscillations of ball masses}
Recall that, for $0<a<b<\infty$, we set
\[
 Z_n(s)=\frac{\log\mu(B(\lambda,e^{-ns}))+nsD(\lambda)}{\sqrt n},
 \qquad a\le s\le b.
\]
Using Theorem \ref{th:mass}~\textup{(b)} for different laws $\nu\ll\mu$,
we obtain the following almost sure result. In Section \ref{sec:rigidity}
we will use it to study densities of activity measures with respect to the Hausdorff measure.

\begin{proposition}\label{prop:osc}
For $\mu$-almost every $\lambda$ with $\sigma(\lambda)>0$ and every
$0<a<b<\infty$, the sequence $(Z_n)$ is dense in $C([a,b])$ with respect to the uniform norm. In particular,
we have
\[
 \liminf_{r\to 0}\frac{\mu(B(\lambda,r))}{r^{D(\lambda)}}=0,
 \qquad\text{and}\qquad
 \limsup_{r\to 0}\frac{\mu(B(\lambda,r))}{r^{D(\lambda)}}=\infty.
\]
\end{proposition}

\begin{proof}
Once Theorem \ref{th:mass}~\textup{(b)} and the full support of Wiener measure are available, the proof is a standard argument, which we include for completeness.

Fix $0<a<b<\infty$ and a non-empty open set $O\subset C([a,b])$.
Suppose that there is a compact set $K\subset\{\sigma>0\}$ of positive $\mu$-measure such that $Z_n\in O$ for only finitely many $n$ for every $\lambda\in K$. Setting $\nu:=\mu|_K/\mu(K)$, by the dominated convergence theorem we have $\nu\{Z_n\in O\}\to0$. On the other hand, Theorem \ref{th:mass} \textup{(b)} and the Portmanteau theorem \cite[Theorem 2.1]{Bil68} give
\[
 \liminf_{n\to\infty}\nu\{Z_n\in O\}
 \ge\int_K\mathbb P\big(c(\lambda)\mathcal B\in O\big)\,d\nu(\lambda)>0,
\]
where $c(\lambda):=\sqrt{k}(\log d)\sigma(\lambda)/L(\lambda)^{3/2}$. The last inequality follows from the full support of the law of Brownian motion on $C([a,b])$ for $a>0$. This gives a contradiction.

By separability of $C([a,b])$, the sequence $(Z_n)$ is thus dense in $C([a,b])$ for $\mu$-almost every $\lambda$ with $\sigma(\lambda)>0$. Applying this to the intervals $[1/j,j]$, $j\ge2$, and restricting continuous functions to $[a,b]$ gives the first assertion simultaneously for all $0<a<b<\infty$.

For the second assertion, take $[a,b]=[1/2,2]$ and subsequences for which $Z_n(1)\to1$ and $Z_n(1)\to-1$, respectively. By definition of $Z_n$, we have
\[
 \log\frac{\mu(B(\lambda,e^{-n}))}{e^{-nD(\lambda)}}=\sqrt n\,Z_n(1).
\]
Along the two subsequences, the right hand side tends to $+\infty$ and $-\infty$, respectively. This proves the second assertion.
\end{proof}

\section{Hausdorff densities and applications}\label{sec:rigidity}
In this section, we use the oscillations of ball masses established in Proposition
\ref{prop:osc} to prove the rigidity result of Theorem \ref{th:rigidity}
and to study bifurcation measures in moduli spaces and the harmonic measure
in the unicritical family. We then relate the local masses of the harmonic measure of the Mandelbrot set to the escape times of parameters near its boundary,
and give an example of a rigid Latt\`es class at which the pointwise
and local Hausdorff dimensions of the bifurcation measure differ.

\subsection{Hausdorff densities and zero variance}\label{sec:zero-variance}
\leavevmode We first recall a standard fact from geometric measure theory,
which allows us to apply Theorem \ref{th:rigidity} to measures
admitting a density with respect to a Hausdorff measure.

\begin{lemma}\label{lem:hausdorff-density}
Let $\nu$ be a locally finite positive Borel measure on
an open subset of $\mathbb R^N$ and let $\alpha>0$.
Suppose that $\nu|_E=h\,\mathcal H^\alpha|_E$ for some
Borel set $E$ and some non-negative measurable function $h$.
Then
\[
 0<\limsup_{r\to0}\frac{\nu(B(x,r))}{r^\alpha}<\infty
\]
for $\nu$-almost every $x\in E$.
\end{lemma}

\begin{proof}
Take a compact exhaustion $(K_j)$ of the open set
and Borel subsets $E_j$ of $E\cap K_j\cap\{1/j\le h\le j\}$ of full
$\mathcal H^\alpha$-measure therein. These sets have finite
$\mathcal H^\alpha$-measure and cover $E$ up to a $\nu$-null set.
By the density theorem for Hausdorff measure \cite[Theorem 6.2 (1)]{Mat95}
and the bounds on $h$ on $E_j$, for $\nu$-almost every $x\in E_j$
we have
\[
 0<\limsup_{r\to0}\frac{\nu(B(x,r)\cap E_j)}{r^\alpha}<\infty.
\]
By the differentiation theorem for measures \cite[Corollary 2.14 (1)]{Mat95}, for $\nu$-almost every
$x\in E_j$ we also have
$\nu(B(x,r)\cap E_j)/\nu(B(x,r))\to1$ as $r\to0$.
This concludes the proof.
\end{proof}

\begin{proof}[Proof of Theorem \ref{th:rigidity}]
{\step{Step 1. Zero variance.}}
We prove that \eqref{eq:upperdensity} implies $D(\lambda)=\alpha$ and
$\sigma(\lambda)=0$ for $\mu$-almost every $\lambda\in E$. Recall that we set
$D(\lambda)=2(m-k)+k\log d/L(\lambda)$. By Theorem \ref{th:mass}~\textup{(a)},
for $\mu$-almost every $\lambda\in E$, we have
\[
 \frac{\mu(B(\lambda,r))}{r^\alpha}=r^{D(\lambda)-\alpha+o(1)}
 \qquad\text{as }r\to0.
\]
If $D(\lambda)>\alpha$, the ratio tends to zero, while if
$D(\lambda)<\alpha$, it tends to infinity. Thus \eqref{eq:upperdensity}
forces $D(\lambda)=\alpha$. If in addition $\sigma(\lambda)>0$, then
Proposition \ref{prop:osc} gives
$\limsup_{r\to0}\mu(B(\lambda,r))/r^\alpha=\infty$, contradicting
\eqref{eq:upperdensity}. Hence $\sigma(\lambda)=0$ for $\mu$-almost
every $\lambda\in E$.

{\step{Step 2. Classification of the family.}}
{By \cite{Zdu90,Zdu14}, for $\mu$-almost every $\lambda\in E$ the map
$f_\lambda$ is exceptional. Recall that $L(\lambda)=\frac12\log d$ for
Latt\`es maps and $L(\lambda)=\log d$ for the power and signed Chebyshev
maps (see, for instance, \cite[p.~259]{Zdu14}). Thus we have}
\[
 \alpha=D(\lambda)=
 \begin{cases}
  2m &\text{if $f_\lambda$ is a Latt\`es map,}\\
  2m-k &\text{if $f_\lambda$ is conjugate to $z^{\pm d}$ or $\pm T_d$.}
 \end{cases}
\]
{Recall that the flexible Latt\`es locus is algebraic and the rigid
Latt\`es classes are countable (see \cite[Section 5]{Mil06}).}
If $\alpha=2m$, then the inverse images under $\lambda\mapsto[f_\lambda]$
of the flexible Latt\`es locus and of the individual rigid Latt\`es
classes form a countable collection of analytic subsets of $\Lambda$
covering $E$ up to a $\mu$-null set. If $\alpha=2m-k$, the same holds
for the inverse images of the individual power and signed Chebyshev
classes. Since $\mu$ vanishes on proper analytic subsets of $\Lambda$,
one of these inverse images must equal $\Lambda$. This proves
\textup{(i)} or shows that all maps in the family belong to the same
conjugacy class as in \textup{(ii)}.

In the latter case, let $g$ be a representative of this class. The
map $M\mapsto M\circ g\circ M^{-1}$ identifies the quotient
$\mathrm{PGL}_2(\CC)/\operatorname{Aut}(g)$ with the conjugacy orbit of
$g$. Since $\operatorname{Aut}(g)$ is finite, the projection from
$\mathrm{PGL}_2(\CC)$ to this orbit is a finite unramified covering.
Pulling it back by $\lambda\mapsto f_\lambda$ gives a holomorphic
family of conjugacies on a finite cover of $\Lambda$. This concludes
the proof.
\end{proof}

\subsection{Moduli spaces and the unicritical family}\label{sec:unicritical}
We apply Theorem \ref{th:mass} and Proposition \ref{prop:osc} to
bifurcation measures in moduli spaces and to the harmonic measure in
the unicritical family.

\medskip\noindent{\textbf{Moduli spaces.}}\enspace
We first note that the asymptotic variance is invariant under M\"obius
conjugacy and hence defines a function on $\mathcal M_d$. Indeed, if
$\tilde f=M\circ f\circ M^{-1}$, the chain rule gives{, for $m_f$-almost every $z$ and every $n\ge1$,}
\[
 \log|(\tilde f^n)'(M(z))|_{\rm sph}-\log|(f^n)'(z)|_{\rm sph}
 =\log|M'(f^n(z))|_{\rm sph}-\log|M'(z)|_{\rm sph}.
\]
The right hand side is uniformly bounded in $n$ and $z$. Since
$m_{\tilde f}=M_*m_f$ and $L(\tilde f)=L(f)$, the difference between
the normalized centered sums tends to zero in $L^2(m_f)$, giving
$\sigma(\tilde f)=\sigma(f)$.

By \cite{Zdu90,Zdu14}, the locus where $\sigma=0$ is contained in the
union of the flexible Latt\`es locus and countably many exceptional
classes. These sets have zero $\mu_{\rm bif}$-measure and zero
$\mu_{\rm poly}$-measure in the respective moduli spaces. By
\eqref{eq:moduli-trace}, the measures on the slices constructed in
Section \ref{sec:moduliproof} are positive constant multiples of the
trace measures for the marked critical values. Applying Proposition
\ref{prop:osc} on these slices, for $\mu_{\rm bif}$-almost every
$[f]\in\mathcal M_d$ and $D([f]):=(2d-2)\log d/L(f)$ we obtain
\[
 \liminf_{r\to0}\frac{\mu_{\rm bif}(B([f],r))}{r^{D([f])}}=0
 \quad\text{and}\quad
 \limsup_{r\to0}\frac{\mu_{\rm bif}(B([f],r))}{r^{D([f])}}=\infty.
\]
Similarly, for $\mu_{\rm poly}$-almost every $[f]\in\mathcal P_d$, we have
\[
 \liminf_{r\to0}\frac{\mu_{\rm poly}(B([f],r))}{r^{d-1}}=0
 \quad\text{and}\quad
 \limsup_{r\to0}\frac{\mu_{\rm poly}(B([f],r))}{r^{d-1}}=\infty,
\]
even though $\mu_{\rm poly}$ is exact-dimensional. These properties
are invariant under multiplication of the measure by a positive constant
and under locally bi-Lipschitz changes of coordinates, by comparison
of balls with radii $Cr$ and $r/C$ for a fixed constant $C\ge1$.

\medskip\noindent{\textbf{The unicritical family.}}\enspace
{Consider the family $f_c(z)=z^d+c$ and let $\eta$ be the harmonic measure
on the boundary of the connectedness locus, with pole at infinity. We mark
the critical value $a(c):=c$. Recall that $T_a=\eta$ (see, for instance,
\cite[p.~984]{DF08}).}

Since $m=k=1$ and $L(c)=\log d$ on $\supp\eta$, by Theorem
\ref{th:mass}~\textup{(a)} we have $\dim_{\rm loc}\eta(c)=1$ for
$\eta$-almost every $c$. Fix $0<a<b<\infty$. By Theorem
\ref{th:mass}~\textup{(b)}, under $\eta$ we have, as $t\to\infty$,
\[
 \left(c,s\mapsto\frac{\log\eta(B(c,e^{-ts}))+ts}{\sqrt t}\right)
 \mathrel{\to}\left(c,\frac{\sigma(c)}{\sqrt{\log d}}\mathcal B\right)
 \quad\text{in law, in }\CC\times C([a,b]),
\]
where $\mathcal B$ is a standard Brownian motion independent of $c$.

The unicritical family contains no Latt\`es maps and meets each
power or signed Chebyshev class at only finitely many parameters.
For non-zero parameters, any conjugacy between two such maps is affine
and sends the finite critical point $0$ to itself. It is of the form
$z\mapsto az$ with $a^{d-1}=1$. Since $\eta$ has no atoms,
by \cite{Zdu90,Zdu14}, we have $\sigma(c)>0$ for $\eta$-almost every $c$.

By Proposition \ref{prop:osc}, for $\eta$-almost every $c$ and every
$0<a<b<\infty$, every function in $C([a,b])$ is a uniform subsequential
limit of $s\mapsto(\log\eta(B(c,e^{-ns}))+ns)/\sqrt n$.
Choosing $a<1<b$ and taking arbitrary constant functions as limits,
we obtain
\[
 \liminf_{r\to0}\frac{\log(\eta(B(c,r))/r)}{\sqrt{\log(1/r)}}=-\infty
 \quad\text{and}\quad
 \limsup_{r\to0}\frac{\log(\eta(B(c,r))/r)}{\sqrt{\log(1/r)}}=+\infty.
\]

{\begin{remark}\label{rem:unicritical-comparison}
In the unicritical family, the lower and upper limits of $\eta(B(c,r))/r$ were already known
to be zero and infinity for $\eta$-almost every $c$. Indeed, such
parameters are twist points by \cite[Corollary 4.1]{GS11}, and the two limits follow from
\cite[Corollary 3]{Cho04} and \cite{Pom86}, respectively.
To work in a bounded domain, one can first apply a M\"obius map
sending a point of the interior of the connectedness locus to infinity.
This map is locally bi-Lipschitz along the boundary.

The limiting normalized derivative $V_1$ in Theorem \ref{th:typical}~\textup{(b)}
also has a geometric interpretation. For $\eta$-almost
every $c$, the chain rule gives, in affine coordinates,
\[
 V_1=\sum_{n\ge0}\frac1{(f_c^n)'(c)}.
\]
The non-vanishing of this sum under the summability condition was established in
\cite[Corollary 1(b)]{Lev02}.
By \cite[Theorem 3]{GS23}, this sum is the reciprocal of the derivative
at $c$ of the similarity map
from the dynamical plane to parameter space.
\end{remark}}

\subsection{Escape times and the area of the \texorpdfstring{{boundary of the Mandelbrot set}}{boundary of the Mandelbrot set}}\label{sec:escape}
We consider the quadratic family $f_c(z)=z^2+c$ and denote by $M$
the Mandelbrot set and by $\eta$ the harmonic measure on $\partial M$
with pole at infinity. We relate the local dimensions and fluctuations
of $\eta$ to the first escape times of nearby critical orbits.

We denote by $|E|$ the planar Lebesgue measure of a set $E\subset\CC$.
Graczyk and \'Swi\k{a}tek \cite[Theorem 4]{GS11} proved that
$\eta$-almost every $c$ is a Lebesgue density point of $\CC\setminus M$.
More precisely, for $\eta$-almost every $c$ and every $\epsilon>0$,
$|M\cap B(c,r)|=o(r^{2+\alpha(c)/2-\epsilon})$, where
$\alpha(c):=2-\dim_H J(f_c)>0$ \cite[Theorem 2]{GS23}.

For $c\in\partial M$ and $0<r<1$, define the earliest escape time
in $B(c,r)$ by
\[
 N_c(r):=\min\{n\ge0: |f_u^n(u)|>4\ \text{for some }u\in B(c,r)\}.
\]
Since $B(c,r)$ meets $\CC\setminus M$, $N_c(r)$ is finite.
For each fixed $r$, the function $c\mapsto N_c(r)$ is Borel measurable:
for every $n\ge0$, the set $\{c\in\partial M:N_c(r)\le n\}$ is
relatively open in $\partial M$.

Let $G_M$ be the Green function of $\CC\setminus M$ with pole at
infinity, extended by zero on $M$, and set $H_c(r):=\sup_{B(c,r)}G_M$.
{We recall the following classical estimates.

\begin{lemma}\label{lem:escapecompare}
There exist constants $C>0$ and $R>1$ such that, for every $c\in\partial M$
and every $0<r<1$, we have
\begin{equation}\label{eq:escapecompare}
 (\log 2)\,\eta(B(c,r/2))\le H_c(r)\le C\eta(B(c,Rr)),
 \qquad\text{and}\qquad H_c(r)\asymp 2^{-N_c(r)},
\end{equation}
where the comparison constants are uniform in $c$ and $r$.
\end{lemma}

\begin{proof}
Set $n:=N_c(r)$. For every $u\in B(c,r)$ we have $|u|\le3$ and
$|f_u^n(u)|\le19$, with $|f_u^n(u)|>4$ for at least one such $u$.
Since $G_M(u)=2^{-n}G_{f_u}(f_u^n(u))$ and $G_{f_u}$ is uniformly bounded
on $\{|u|\le3,\ |z|\le19\}$ and uniformly positive on
$\{|u|\le3,\ 4\le|z|\le19\}$, we obtain $H_c(r)\asymp 2^{-n}$.

The lower bound follows from Jensen's formula, since $G_M(c)=0$ and
$\Delta G_M=2\pi\eta$. For the upper bound, classical harmonic
measure estimates (see, for instance, \cite[Introduction, after Lemma 0.2]{Mak99}) give
$G_M(z)\le C\eta(B(z,C'\operatorname{dist}(z,M)))$ for $z\notin M$,
$|z|\le3$. Indeed, if $\varphi\colon \mathbb D\to\widehat{\CC}\setminus M$
is a Riemann map with $\varphi(0)=\infty$, then
$G_M(z)=-\log|\varphi^{-1}(z)|\asymp 1-|\varphi^{-1}(z)|$ in this region.
For $z\in B(c,r)\setminus M$, the distance to $M$ is at most $r$;
taking $R>1+C'$ and the supremum over $z$ gives the desired bound.
\end{proof}}

Denote the lower and upper limits of
$\log\eta(B(c,r))/\log r$ as $r\to0$ by
$\underline{\dim}_{\rm loc}\eta(c)$ and
$\overline{\dim}_{\rm loc}\eta(c)$, respectively.
We also recall the notation $\tau_1(t)$ from
\eqref{eq:passage-times} and observe that, in this family,
\[
 \tau_1(t)=\min\{n\ge0: |(f_c^n)'(c)|_{\rm sph}\ge e^t\}
\]
for $\eta$-almost every $c$.

We first express the local dimensions of $\eta$ in terms of escape
times at every boundary point, and then compare the behavior at typical
points with respect to the planar area and the harmonic measure.

\begin{proposition}
\label{prop:area}
{The following hold.}

\noindent\textup{(a)}\enspace For every $c\in\partial M$ we have
\[
 {\underline{\dim}_{\rm loc}\eta(c)
   =(\log 2)\liminf_{t\to\infty}\frac{N_c(e^{-t})}{t}
 \quad\text{and}\quad
 \overline{\dim}_{\rm loc}\eta(c)
   =(\log 2)\limsup_{t\to\infty}\frac{N_c(e^{-t})}{t}.}
\]

\noindent\textup{(b)}\enspace
The set $E_\infty:=\{c\in\partial M:\dim_{\rm loc}\eta(c)=+\infty\}$
contains every Lebesgue density point of $M$ on $\partial M$ and
satisfies $|E_\infty|=|\partial M|$.

\noindent\textup{(c)}\enspace For $\eta$-almost every $c$, we have
\begin{equation}\label{eq:escape-passage}
 N_c(e^{-t})=\tau_1(t)+O_c(\log t)
 \quad\text{and}\quad
 \frac{N_c(e^{-t})}{t}\to\frac1{\log 2}
 \qquad\text{as }t\to\infty.
\end{equation}
\end{proposition}

\begin{proof}
\step{Part (a).}
{Set $A_c(t):=-\log\eta(B(c,e^{-t}))$ and let $R$ be as in Lemma
\ref{lem:escapecompare}. By this lemma, we have
\[
 A_c(t-\log R)-C\le(\log 2)N_c(e^{-t})\le A_c(t+\log 2)+C.
\]}
Dividing by $t$ and taking lower and upper limits gives the two local
dimension formulas, since a fixed shift in the argument of $A_c$
does not change the lower or upper limit of $A_c(t)/t$.
In particular, $c\in E_\infty$ if and only if $N_c(e^{-t})/t\to+\infty$.
By monotonicity of $t\mapsto N_c(e^{-t})$, it suffices to take integer $t$, so $E_\infty$ is Borel.

\step{Part (b).}
Fix a Lebesgue density point $c$ of $M$ on $\partial M$. For every
$x\in B(c,r)$, by the submean inequality and the fact that $G_M=0$ on $M$,
we have
\[
 G_M(x)\le\frac1{\pi r^2}\int_{B(x,r)\setminus M}G_M\,dA
 \le\frac{|B(c,2r)\setminus M|}{\pi r^2}H_c(2r).
\]
Taking the supremum over $x\in B(c,r)$ gives the same upper bound
for $H_c(r)$.
For each $p>0$ the area ratio is at most $2^{-p-1}$ for all
sufficiently small $r$. Iterating gives $H_c(r)=O_{c,p}(r^{p+1})$,
so $\eta(B(c,r/2))=O_{c,p}(r^{p+1})$ by \eqref{eq:escapecompare}.
Since $p$ is arbitrary, $c\in E_\infty$. {Almost every point of $\partial M$ with respect to the planar Lebesgue measure
is a density point of $\partial M$, and hence of $M$.} We conclude that $|E_\infty|=|\partial M|$.

\step{Part (c).}
We first prove that, for $\eta$-almost every $c$, as $t\to\infty$ we have
\begin{equation}\label{eq:escapemass}
 (\log 2)N_c(e^{-t})=-\log\eta(B(c,e^{-t}))+O_c(\log t).
\end{equation}
{Apply Lemma \ref{lem:ratio} with $K=\partial M$, $\mu=\eta$,
$\zeta_{j,1}=\eta$, $r_j=e^{-j-1}/2$ and $R_j=Re^{-j}$. For
$\eta$-almost every $c$ and every sufficiently large integer $j$,
we have $\eta(B(c,Re^{-j}))\le (2Re)^2j^2\eta(B(c,e^{-j-1}/2))$.
By monotonicity of $r\mapsto\eta(B(c,r))$, for $j\le t<j+1$ and $r=e^{-t}$ we obtain
$\eta(B(c,Rr))\le Ct^2\eta(B(c,r/2))$.} By \eqref{eq:escapecompare},
we have
\[
 C^{-1}t^{-2}\eta(B(c,r))\le H_c(r)\le Ct^2\eta(B(c,r)).
\]
Taking logarithms and using $H_c(r)\asymp 2^{-N_c(r)}$ proves
\eqref{eq:escapemass}.
By Proposition \ref{prop:passage} with $m=k=1$, we have
$-\log\eta(B(c,e^{-t}))=(\log 2)\tau_1(t)+O_c(\log t)$.
Combining this equality with \eqref{eq:escapemass} and using
\eqref{eq:times} with $L=\log 2$, we obtain \eqref{eq:escape-passage}, which concludes the proof.
\end{proof}

{The following corollary describes the fluctuations of the escape times.

\begin{corollary}\label{cor:escapefluctuations}
For $\eta$-almost every $c$ and every $0<a<b<\infty$, every function
in $C([a,b])$ is a uniform subsequential limit of the sequence of functions
\[
 E_{c,n}(s):=\frac{(\log 2)N_c(e^{-ns})-ns}{\sqrt n},
 \qquad a\le s\le b.
\]
Moreover, if $c$ is distributed according to $\eta$, then
\[
 \frac{(\log 2)N_c(e^{-t})-t}{\sqrt t}
 \to\frac{\sigma(c)}{\sqrt{\log 2}}\,G
 \qquad\text{in law as }t\to\infty,
\]
where $G$ is a standard Gaussian random variable independent of $c$.
\end{corollary}

\begin{proof}
Define $E_{c,t}$ for real $t>0$ as above, and recall that $D(c)=1$ on
$\partial M$. By \eqref{eq:escapemass}, for $\eta$-almost every $c$ we have
\[
 \|E_{c,t}+Z_t\|_{\infty,[a,b]}=O_{c,a,b}((\log t)/\sqrt t),
\]
where $Z_t$ is the process of Theorem \ref{th:mass}~\textup{(b)} for
$\eta$. The only possible exceptional parameters
in the quadratic family are $0$ and $-2$. Since $\eta$ has no atoms,
by \cite{Zdu90,Zdu14}, we have $\sigma(c)>0$ for $\eta$-almost every $c$.
The first assertion now follows from Proposition \ref{prop:osc} and the
preceding estimate, simultaneously for all $0<a<b<\infty$.
Taking $a<1<b$, we also obtain $E_{c,t}(1)+Z_t(1)\to0$ for
$\eta$-almost every $c$. The second assertion follows from
Theorem \ref{th:mass}~\textup{(b)} and the symmetry of centered Gaussian laws.
\end{proof}}

\subsection{Pointwise dimension at a rigid Latt\`es map}\label{sec:rigidexample}
{We give an example showing that the density condition
\eqref{eq:upperdensity} at a single parameter does not suffice for the
rigidity conclusion of Theorem \ref{th:rigidity}. In degree two, on a
local parametrization of $\mathcal M_2$ with both critical points marked,
we have $m=k=2$ and, by \eqref{eq:criticaldecomp},
{$\mu=T_{c_1}\wedge T_{c_2}=\mu_{\rm bif}/2$.}
The example below satisfies the density condition at a single parameter
with $\alpha=2$, but the family is not isotrivial, as it parametrizes
an open subset of $\mathcal M_2$. It also illustrates the difference
between the pointwise dimension at a rigid Latt\`es class and the
Hausdorff dimension of the restriction of the bifurcation measure to
any neighborhood of that class. {In this example, the lower bound
in \cite[Corollary 7.4]{Ga12} is attained.}}

\begin{proposition}\label{prop:rigiddensity}
There is a rigid quadratic Latt\`es map $f$ for which, in suitable
local coordinates centered at $[f]\in\mathcal M_2$, we have
\[
 0<\lim_{\rho\to0}\frac{\mu_{\rm bif}(B([f],\rho))}{\rho^2}<\infty.
\]
In particular, $\dim_{\rm loc}\mu_{\rm bif}([f])=2$, whereas
$\dim_H(\mu_{\rm bif}|_U)=4$ for every open neighborhood $U$ of $[f]$.
\end{proposition}

\begin{proof}
\step{Step 1. Choice of the Latt\`es map and local coordinates.}
For $\lambda=(A,B)$, set
\[
 F_\lambda(z):=A(z+1/z)+B
 \qquad\text{and}\qquad f:=F_{\lambda_0},\quad \lambda_0=(-1/2,\sqrt2).
\]
The map $f$ is a rigid Latt\`es map without symmetries, see
\cite[(B-5)]{Mil04}. The map $\lambda\mapsto[F_\lambda]$ provides local
coordinates on $\mathcal M_2$ near $[f]$, by the mixed normal form
\cite[Appendix C]{Mil93}.
The critical orbits of $f$ are given by
\[
 \pm1\mapsto\sqrt2\mp1\mapsto0\mapsto\infty\mapsto\infty.
\]
Choose a holomorphically varying linearizing coordinate $\phi_\lambda$
at $\infty$ with $\phi_\lambda(z)=1/z+O(1/z^2)$ and
$\phi_\lambda\circ F_\lambda=A^{-1}\phi_\lambda$ near $\infty$.
By the transversality results of van Strien \cite{vS00} and Epstein
\cite[Proposition 1]{BE09}, the map
\begin{equation}\label{eq:rigid-coordinates}
 u(\lambda):=\bigl(\phi_\lambda(F_\lambda^3(1)),
                  \phi_\lambda(F_\lambda^3(-1))\bigr)
\end{equation}
provides local coordinates centered at $[f]$.

\step{Step 2. Convergence of the rescaled measures.}
On a sufficiently small fixed bidisk in $\CC^2$, set
$R_n(w):=u^{-1}((-2)^{-n}w)$, where $w=(w_+,w_-)$, and
$\Phi(w):=(\phi_{\lambda_0}^{-1}(w_+),\phi_{\lambda_0}^{-1}(w_-))$.
Denote by $T_\pm$ the activity currents of the marked critical points
$\pm1$ in the family $F_\lambda$. By \cite[Proposition 3.2]{Ga23}, we have
\begin{equation}\label{eq:rigid-rescale}
 2^{2(n+3)}R_n^*(T_+\wedge T_-)\to \nu:=\Phi^*(m_f\otimes m_f)
 \qquad\text{as }n\to\infty
\end{equation}
in the weak sense of measures on the bidisk.

\step{Step 3. Computation of the density at $[f]$.}
Since the multiplier at $\infty$ is $-2$, the quotient map from the
elliptic curve has ramification index two there, see
\cite[Corollary 3.9]{Mil06}. In the linearizing coordinate
$\phi_{\lambda_0}$ this quotient is locally a quadratic monomial in a
flat coordinate, by the linearization identity. As $m_f$ is the image
of normalized Haar measure under the quotient map \cite[\S7]{Mil06},
its expression in this coordinate is a constant multiple of $dA(w)/|w|$,
where $dA$ denotes the planar Lebesgue measure. Hence near $0$ we have
\[
 d\nu(w)=C\,\frac{dA(w_+)\,dA(w_-)}{|w_+w_-|}.
\]
In particular, for every sufficiently small $s>0$, we have
$\nu(B(0,s))=C_0s^2$ and $\nu(\partial B(0,s))=0$ for some constant $C_0>0$.
Denote by $M_u(s)$ the $\mu_{\rm bif}$-mass of the ball of radius $s$
in the coordinates $u$ of \eqref{eq:rigid-coordinates}. By
\eqref{eq:criticaldecomp}, we have $\mu_{\rm bif}=2T_+\wedge T_-$, so
\eqref{eq:rigid-rescale} gives
\begin{equation}\label{eq:rigid-massconvergence}
 2^{2n}M_u(2^{-n}s)\to \frac{C_0}{32}s^2
 \qquad\text{as }n\to\infty.
\end{equation}
For small $\delta>0$, the convergence in \eqref{eq:rigid-massconvergence}
is uniform on $[\delta,2\delta]$, since the functions on the left are
non-decreasing in $s$ and the limit is continuous. Writing any sufficiently
small $\rho>0$ as $\rho=2^{-n}s$ with $\delta\le s\le2\delta$, we obtain
\[
 \lim_{\rho\to0}\frac{M_u(\rho)}{\rho^2}=\frac{C_0}{32}.
\]
This proves the density assertion and gives
$\dim_{\rm loc}\mu_{\rm bif}([f])=2$. Finally, by Corollary
\ref{cor:subvariety}~\textup{(c)} applied with $X=\mathcal M_2$, we have
$\dim_H(\mu_{\rm bif}|_U)=4$ for every open neighborhood $U$ of $[f]$.
\end{proof}

\end{document}